\documentclass[11pt,a4paper]{article}
\usepackage{xcolor}
\usepackage[T1]{fontenc}
\usepackage{lmodern,amsmath,amssymb,amsthm,mathtools}
\usepackage[margin=27mm]{geometry}
\usepackage{longtable}
\usepackage[hidelinks]{hyperref}
\newtheorem{theorem}{Theorem}[section]
\newtheorem{lemma}[theorem]{Lemma}
\newtheorem{proposition}[theorem]{Proposition}
\newtheorem{corollary}[theorem]{Corollary}
\theoremstyle{definition}\newtheorem{definition}[theorem]{Definition}
\theoremstyle{remark}\newtheorem*{remark}{Remark}
\newcommand{\R}{\mathbb R}
\newcommand{\eps}{\varepsilon}
\newcommand{\G}{\Gamma_0}
\newcommand{\B}{\mathcal B}
\newcommand{\M}{\mathcal M}
\newcommand{\dist}{\operatorname{dist}}
\newcommand{\osc}{\operatorname{osc}}
\newcommand{\av}{\mathop{\rlap{\hspace{.15em}--}\!\int}\nolimits}

\title{On the branching set in the two-phase Bernoulli problem}
\author{Susanna Terracini\\[2pt]
 \small Department of Mathematics ``G.~Peano'', University of Turin\\
 \small\texttt{susanna.terracini@unito.it}}\date{17 December 2026}
\newcommand{\diagramlabel}[3]{\put(#1,#2){\makebox(0,0){\small #3}}}
\begin{document}
\maketitle
\begin{abstract}
Let $u$ be a local minimizer of the two-phase Bernoulli energy with constant weights. Near a point of frequency $3/2$, the branch points form a $C^{1,1/2}$ submanifold of dimension $n-2$. On the separated side, the gap between the two free boundaries equals a positive, continuously varying coefficient times the $3/2$ power of the distance to the branching set, to leading order. A partial hodograph transformation puts the two traces on a fixed plane. We estimate the decay of the error of approximation by $3/2$-homogeneous profiles, and then use derivatives tangent to the branching set to obtain the exponent $1/2$.


\end{abstract}

\section{Introduction}\label{sec:intro}
Let $\mathcal U\subset\R^n$ be open, with $n\ge2$, and fix positive constants $\lambda_+,\lambda_-$. The energy of a function $u$ on $\mathcal U$ is
\[
 J(u;\mathcal U)=\int_{\mathcal U}|\nabla u|^2\,dx+
 \lambda_+^2|\mathcal U\cap\{u>0\}|+\lambda_-^2|\mathcal U\cap\{u<0\}|,
\]
where $|A|$ denotes Lebesgue measure. We call $u$ a local minimizer if $J(u;\mathcal U')\le J(v;\mathcal U')$ for every $\mathcal U'\Subset \mathcal U$ and every competitor $v$ with $v-u\in H^1_0(\mathcal U')$. Let us write $\Omega^\pm=\{\pm u>0\}$ and $F^\pm=\partial\Omega^\pm$ in $\mathcal U$. The functions $u^\pm$ are the restrictions of $u$ to these phases, so $u^-$ has negative sign. We use $B_r(x)$ for the Euclidean ball with centre $x$ and radius $r$, and $B_r=B_r(0)$.

The variational theory of this functional goes back to Alt, Caffarelli and Friedman \cite{ACF}. De Philippis, Spolaor and Velichkov were the first to prove that, near every point where the two phases meet, the two free boundaries are locally $C^{1,\beta}$ graphs for some $\beta>0$ \cite[Theorem~1.1]{DSV}. We write $f_-\le f_+$ for their heights over a common plane. Where the inequality is strict there is an open region on which $u=0$. We wish to describe the boundary, in the plane of the graphs, of the set where $f_-<f_+$. Even when each graph has a tangent plane, this gives no immediate information about the shape of the set where the two graphs start to separate.

In dimension two, De Philippis, Spolaor and Velichkov obtained precise expansions at branch points for a class of symmetric solutions \cite{DSVqc}. Ferreri, Spolaor and Velichkov proved that the full branching set is locally finite for constant Bernoulli weights \cite{FSV}. In arbitrary dimension they obtained an upper bound of $n-2$ for its Hausdorff dimension under an analytic separation condition \cite{FSV24}. For a one-sided version of the problem, in which the two phases cannot cross, they also proved that the branching set is locally finite in dimension two \cite{FSV2m}; see \cite{FV} for the regularity theory of this problem. Branch points do occur in the interior of the domain: David, Engelstein, Smit Vega Garcia and Toro constructed planar minimizers whose free boundaries contain them \cite{DEST}. For almost-minimizers, they showed that every compact set in $\R^{n-1}$ without interior points is the branching set of some almost-minimizer, so that minimality is essential for any structure result. For minimizers they conjectured that, on each compact subset of the domain, the branching set is locally contained in finitely many Lipschitz submanifolds of dimension $n-2$ \cite[Conjecture~1.4]{DEST}. Here we study the branching set near points of frequency $3/2$, without imposing symmetry or prescribing a surface that separates the phases. In dimension $n\geq3$ the question is how the nearby branch points fit together. We show that they form a single local graph and determine how the opening between the phases varies along it. In particular, near points of frequency $3/2$ the conjecture of David, Engelstein, Smit Vega Garcia and Toro holds, with a single $C^{1,1/2}$ submanifold in place of finitely many Lipschitz ones.

Andersson, Shahgholian and Weiss have recently developed a different, variational approach to these questions \cite{ASW}. Assuming that a minimizer is close, at one scale, to the $3/2$-homogeneous model, they prove that the branching set is a $C^{1,\alpha}$ submanifold of codimension two for every $\alpha<1/2$. Our method seems to be more direct. It is based on a partial hodograph transformation, an Almgren frequency formula with the classification of blow-ups, Campanato-type estimates for the excess, a linearization of the domain variation formula, and Liouville-type theorems for the limiting problems. Differentiating the Euler--Lagrange equation along the branching set, we then reach the endpoint exponent $1/2$.

We use the local description of the two phases established by De Philippis, Spolaor and Velichkov near a two-phase point. We first state it as the list (H) below, and then explain how each item follows from their work.

\noindent\textbf{(H) Local properties of minimizers.} After a translation, a rotation and a dilation, the minimizer $u$ has the following properties in the ball $B_{3/4}$.
\begin{enumerate}
\renewcommand{\labelenumi}{(H.\arabic{enumi})}
\item The free boundaries $F^\pm$ in $B_{3/4}$ are graphs $x_n=f_\pm(x')$ of class $C^{1,\alpha_0}$, where $0<\alpha_0<1/2$. The positive phase is above the upper graph and the negative phase below the lower graph.
\item The restrictions $u^\pm$ are $C^{1,\alpha_0}$ up to these graphs and $\partial_n u^\pm\ge c_{\rm H}>0$.
\item On the boundary of a single phase, $|\nabla u^\pm|=\lambda_\pm$. On the common boundary the quantities $|\nabla u^\pm|^2-\lambda_\pm^2$ agree and are nonnegative.
\end{enumerate}
When considering a family of minimizers, we fix a common exponent and uniform bounds in (H.1) and (H.2) at the chosen scale.

Each item follows from \cite{DSV}. Their Theorem~1.1 gives the graphs in (H.1) after a rotation and a dilation, and their free boundary conditions give (H.3) \cite[Section~2.3, Lemma~2.5]{DSV}. For (H.2), we observe that each restriction of $u$ is harmonic in its phase and vanishes on the corresponding graph. Boundary Schauder estimates therefore give $C^{1,\alpha_0}$ regularity up to the graph, with $\alpha_0$ chosen smaller than both $\beta$ and $1/2$. We orient the $x_n$ axis along the normal to the common tangent plane, pointing into the positive phase. With our signed convention for $u^-$, both derivatives $\partial_n u^\pm$ at the point are positive and are at least $\lambda_\pm$, respectively. By continuity they have a positive lower bound $c_{\rm H}$ in a smaller neighbourhood, which fixes the scale in (H). For quantitative regularity estimates when the minimizer is close to a two-plane solution, see Fioravanti, Terracini and Tortone \cite[Theorem~6.1 and Section~6.8]{FTT}.

\begin{definition}\label{twophase}
A point of $F^+\cap F^-$ is a \emph{two-phase point}. At each such point $q$, condition (H.3) gives a common value $\mu(q)=|\nabla u^+(q)|^2-\lambda_+^2=|\nabla u^-(q)|^2-\lambda_-^2$. We write $\G$ for the set of two-phase points where $\mu(q)=0$. A \emph{branch point} is a two-phase point in the closure of $\mathrm{int}\{u=0\}$. The set of branch points is denoted by $\B$.
\end{definition}
The two identities $|\nabla u^\pm(q)|=\lambda_\pm$ defining $\G$ are closed conditions, because $\nabla u^\pm$ is continuous up to the graphs by (H.2). To see why $\B\subset\G$, let $q\in\B$ and choose points $q_j^\pm$ on the respective single-phase boundaries with $q_j^\pm\to q$. Then
\[
 |\nabla u^\pm(q)|=\lim_{j\to\infty}|\nabla u^\pm(q_j^\pm)|=\lambda_\pm.
\]

\subsection{The branching set and the opening of the gap}\label{ssec:branching}
We fix a two-phase point $q$ and take it as the origin. Since $f_+-f_-$ has a minimum at $q$, the two boundary graphs have the same tangent plane there. We rotate the coordinates so that this plane is horizontal and $\boldsymbol e_n$ points into the positive phase. We write $x=(x',x_n)$, with $x'$ the horizontal coordinate and $x_n$ the signed height. We keep $x'$ fixed and use the value of $u$ to locate a point on the vertical line through $x'$.

\begin{definition}[Partial hodograph and deviation at $q$]\label{hodograph}
In the positive phase set $t=u(x',x_n)/\lambda_+$, and in the negative phase set $t=u(x',x_n)/\lambda_-$. Thus $t>0$ in the first phase and $t<0$ in the second. The change $(x',x_n)\mapsto(x',t)$ is called a \emph{partial hodograph transformation} because it replaces only the last coordinate. By (H.2), $u$ is strictly increasing with $x_n$ on each phase. For $x'$ and $|t|$ small, the inverse therefore gives a unique height $X^{(q)}(x',t)$ on the corresponding side, determined by
\[
 u\bigl(x',X^{(q)}(x',t)\bigr)=
 \begin{cases}\lambda_+ t,&t>0,\\ \lambda_- t,&t<0.\end{cases}
\]
For the flat solution $u=\lambda_+x_n$ above the tangent plane and $u=\lambda_-x_n$ below it, this height equals $t$. We call the difference
\[
 \varphi^{(q)}(x',t)=X^{(q)}(x',t)-t
\]
the \emph{hodograph deviation}. It is the signed vertical displacement of the given level from its height for the flat solution.
\end{definition}

We omit the superscript $(q)$ when the coordinates are fixed. In the new coordinates let $\Pi=\{t=0\}$ and $Q_r=B'_r\times(-r,r)$, where $B'_r$ is the radius-$r$ ball in $\Pi$ centred at the origin. We write $Q_r^+$ and $Q_r^-$ for the portions with $t>0$ and $t<0$. The inverse has two traces on $\Pi$. At fixed $x'$, the positive levels approach the upper boundary as $t\downarrow0$, and the negative levels approach the lower boundary as $t\uparrow0$. Hence
\[
 \varphi(x',0^+)=f_+(x'),\qquad \varphi(x',0^-)=f_-(x').
\]
For any pair $v$ with traces on $\Pi$ we write $[v](x')=v(x',0^+)-v(x',0^-)$ for their difference. We call either boundary graph a \emph{sheet}. The difference $[\varphi](x')=f_+(x')-f_-(x')$ is the vertical distance between the sheets at $x'$, which we call the \emph{gap}. Points of $\Pi$ where the gap vanishes form the contact set. Its complement in $\Pi$ is the separated set. We identify a contact point on the graphs with its projection when the coordinates are specified. We put $w^\pm=\lambda_\pm^2$, and write $w$ for the function equal to $w^\pm$ in $Q_r^\pm$. We also set $\Lambda=w^++w^-$. Integrals over sets that meet both half-spaces are written as sums over the two sides. We write $\varphi^\pm$ for the restrictions of $\varphi$ to the half-spaces $\{\pm t>0\}$, and similarly $v^\pm$ for the two components of any pair $v$. For a pair $v$ and a ball $B$ centred on $\Pi$ we write $B^\pm=B\cap\{\pm t>0\}$ and $\partial^\pm B=\partial B\cap\{\pm t>0\}$, and we use integrals such as $\sum_\pm\int_{B^\pm}w^\pm|\nabla v^\pm|^2$ and $\sum_\pm\int_{\partial^\pm B}w^\pm(v^\pm)^2$. When the domain is omitted, the integral on the side $\pm$ extends over the half-space $\{\pm t>0\}$.
\begin{figure}[!ht]
\centering\setlength{\unitlength}{1bp}
\begin{picture}(396,205)
\put(0,0){\pdfliteral{
q 0.47 G .7 w [3 2] 0 d 10 151 m 186 151 l 214 151 m 389 151 l S Q
q .08 .33 .49 RG 1.6 w 10 143 m 44 138 65 142 86 151 c 109 161 124 169 143 171 c 161 173 173 174 186 177 c S Q
q .08 .33 .49 RG 1.6 w 214 143 m 248 138 269 142 290 151 c 313 161 328 169 347 171 c 365 173 377 174 390 177 c S Q
q .14 .16 .18 RG 1 w 143 151 m 143 171 l 347 151 m 347 171 l S Q
q .14 .16 .18 rg 143 171 m 140.6 166 l 145.4 166 l h f 347 171 m 344.6 166 l 349.4 166 l h f Q
q .63 G .5 w 10 112 m 390 112 l S Q
}}
\diagramlabel{96}{198}{Level $u=\lambda_+ t_0$, $t_0>0$}
\diagramlabel{300}{198}{Graph of $x'\mapsto\varphi(x',t_0)$}
\diagramlabel{44}{162}{$x_n=t_0$}
\diagramlabel{251}{162}{$\varphi=0$}
\diagramlabel{142}{139}{$x'_0$}
\diagramlabel{346}{139}{$x'_0$}
\diagramlabel{143}{124}{$X(x'_0,t_0)-t_0$}
\diagramlabel{347}{124}{$\varphi(x'_0,t_0)$}

\put(0,0){\pdfliteral{
q 0.13 0.17 0.21 RG 2 w [] 0 d 10 46 m 50 42 57 42 72 42 c S Q
q 0.03 0.33 0.49 RG 1.8 w [] 0 d 72 42 m 90 42 123 52 171 72 c S Q
q 0.6 0.24 0.12 RG 1.8 w [] 0 d 72 42 m 90 42 123 36 171 21 c S Q
q 0.49 0.52 0.54 RG 0.7 w [2 2] 0 d 135 31 m 135 58 l S Q
q 0.08 0.13 0.17 rg 74 42 m 74 43.10457 73.10457 44 72 44 c 70.89543 44 70 43.10457 70 42 c 70 40.89543 70.89543 40 72 40 c 73.10457 40 74 40.89543 74 42 c h f Q
q 0.08 0.13 0.17 rg 137 58 m 137 59.10457 136.10457 60 135 60 c 133.89543 60 133 59.10457 133 58 c 133 56.89543 133.89543 56 135 56 c 136.10457 56 137 56.89543 137 58 c h f Q
q 0.08 0.13 0.17 rg 137 31 m 137 32.10457 136.10457 33 135 33 c 133.89543 33 133 32.10457 133 31 c 133 29.89543 133.89543 29 135 29 c 136.10457 29 137 29.89543 137 31 c h f Q
q 0.08 0.13 0.17 rg 335 44 m 335 45.10457 334.10457 46 333 46 c 331.89543 46 331 45.10457 331 44 c 331 42.89543 331.89543 42 333 42 c 334.10457 42 335 42.89543 335 44 c h f Q
q 0.13 0.17 0.21 RG 1 w [] 0 d 181 45 m 205 45 l S Q
q 0.13 0.17 0.21 rg 205 45 m 200.56502538610357 47.308895877707414 l 200.56502538610357 42.691104122292586 l h f Q
q 0.14 0.19 0.23 RG 1 w [] 0 d 217 44 m 387 44 l S Q
q 0.03 0.33 0.49 RG 1 w [] 0 d 333 73 m 333 49 l S Q
q 0.03 0.33 0.49 rg 333 49 m 335.3088958777074 53.43497461389642 l 330.6911041222926 53.43497461389642 l h f Q
q 0.6 0.24 0.12 RG 1 w [] 0 d 333 14 m 333 39 l S Q
q 0.6 0.24 0.12 rg 333 39 m 330.6911041222926 34.56502538610358 l 335.3088958777074 34.56502538610358 l h f Q
}}
\diagramlabel{88}{93}{Physical coordinates}
\diagramlabel{302}{93}{Hodograph coordinates}
\diagramlabel{73}{30}{$q$}
\diagramlabel{136}{73}{$f_+$}
\diagramlabel{135}{17}{$f_-$}
\diagramlabel{375}{32}{$t=0$}
\diagramlabel{272}{66}{$t>0$}
\diagramlabel{272}{22}{$t<0$}
\end{picture}
\caption{In the upper panel a positive level $t_0$ is fixed and a vertical section is shown. Subtracting the constant height $t_0$ from the level curve $x_n=X(x',t_0)$ gives the graph of $\varphi(\cdot,t_0)$ on the right. The arrows mark the same signed displacement at $x'_0$. Below, the two boundary points at a common horizontal coordinate have the same image on $t=0$. Their heights are recovered as the traces $\varphi(x',0^+)=f_+(x')$ and $\varphi(x',0^-)=f_-(x')$.}\label{fig:hodograph}
\end{figure}
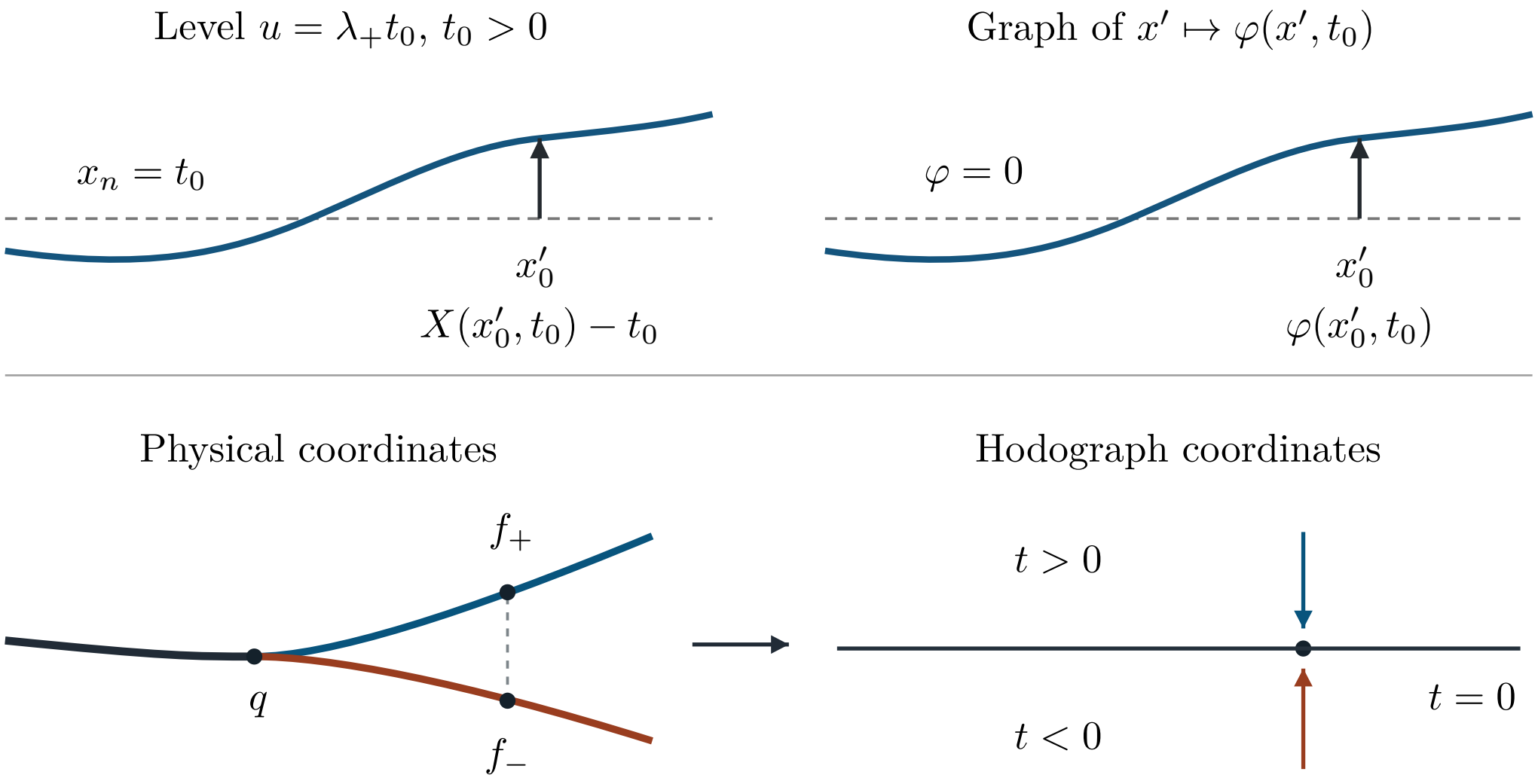

The leading term in these coordinates is a function of two variables: the signed tangential distance to a plane of dimension $n-2$, and the level parameter $t$.
\begin{definition}\label{profile}
For $\kappa>0$ and $t\ge0$ write $U_\kappa(z,t)=\operatorname{Re}(z+it)^\kappa$, using arguments in $[0,\pi]$; it is homogeneous of degree $\kappa$. We set
\[
 \Phi(z,t)=
 \begin{cases}(w^-/\Lambda)U_{3/2}(z,t),&t>0,\\
 -(w^+/\Lambda)U_{3/2}(z,-t),&t<0.
 \end{cases}
\]
For a unit vector $\boldsymbol e\in\Pi$, $p\in\Pi$ and $c>0$, the function
$P_{c,\boldsymbol e,p}(x',t)=c\Phi((x'-p)\cdot \boldsymbol e,t)$ is a \emph{profile}. The difference between the two traces of $P_{c,\boldsymbol e,p}$ is $c((x'-p)\cdot \boldsymbol e)_+^{3/2}$. The boundary in $\Pi$ of the half-space where this difference is positive is the $(n-2)$-dimensional plane $E=\{x'\in\Pi:(x'-p)\cdot \boldsymbol e=0\}$. We call $E$ the \emph{edge of the profile}. In dimension two it is a point, and in dimension three it is a line. We write $P_0=\Phi(x_{n-1},t)$ and $E_0$ for its edge.
\end{definition}

We first state the result when one such profile approximates the deviation at a single scale. By a dilation we take this scale to be one.
\begin{definition}\label{flat}
Let $c_0=1/\|P_0\|_{L^\infty(Q_1)}$. In the coordinates of (H), a local minimizer belongs to $\mathcal C(\delta,\eta)$ if $0\in\G$, its deviation at zero is defined on $Q_2$, and, after a tangential rotation,
\[
 \|\nabla\varphi\|_{L^\infty(Q_2)}\le\delta,\qquad
 \|\varphi/\eps-c_0P_0\|_{L^\infty(Q_1)}\le\eta,\qquad
 \eps=\|\varphi\|_{L^\infty(Q_1)}>0.
\]

\end{definition}

\begin{theorem}[Regularity of the branching set]\label{main}
Let $0<\alpha<1/2$ with $\alpha\le\alpha_0$, where $\alpha_0$ is the exponent in (H.1). There exist $\bar\delta,\bar\eta>0$ such that if $u\in\mathcal C(\bar\delta,\bar\eta)$, then in a neighbourhood of the origin the branch points coincide with the two-phase points where $|\nabla u^+|=\lambda_+$ and $|\nabla u^-|=\lambda_-$ and form a $C^{1,\alpha}$ submanifold of $F^+$ of dimension $n-2$. At every branch point of this neighbourhood there are an amplitude $c(q)>0$ and a unit vector $\boldsymbol e(q)$ in the tangent coordinates at $q$ such that
\[
 \varphi^{(q)}(x',t)=c(q)\Phi(x'\cdot \boldsymbol e(q),t)+O(|(x',t)|^{3/2+\alpha}).
\]
Let $\boldsymbol e^\sharp(q)$ denote the unit vector whose components in the orthonormal frame at $q$ are $(\boldsymbol e(q),0)$. It lies in the common tangent plane $T_qF^+=T_qF^-$, is perpendicular to $T_q\B$, and points towards the side where the two graphs separate. Both $c(q)$ and $\boldsymbol e^\sharp(q)$ are $\alpha$-Hölder continuous along $\B$, with the vectors compared in the original coordinates. Moreover, the branching set is a $C^{1,1/2}$ submanifold and $\boldsymbol e^\sharp$ is $1/2$-Hölder continuous along it. On the separated side the gap is asymptotic to a positive multiple of the distance to the branching set raised to the power $3/2$, as specified in Corollary~\ref{gap}. Each sheet fails to be $C^{1,\beta}$ near each such point for every $\beta>1/2$.
\end{theorem}

There is also a way to recognize these points without first choosing the direction of a profile. It uses the order of vanishing of the deviation, measured by the following quotient.
\begin{definition}\label{frequency}
In coordinates at $q\in\G$ set
\[
 D(r)=\sum_\pm\int_{B_r^\pm}w^\pm|\nabla\varphi^\pm|^2,\quad H(r)=\sum_\pm\int_{\partial^\pm B_r}w^\pm(\varphi^\pm)^2,\quad
 h(r)=\big(H(r)/r^{n-1}\big)^{1/2}.
\]
The \emph{frequency} is $N(r)=rD(r)/H(r)$ wherever $H(r)>0$. We use subscripts $q$ when several centres occur. We write $\omega(r)=\sup_{B_r\setminus\Pi}|\nabla\varphi|$ and $\sigma(r)=\int_0^r\omega(s)\,ds/s$.
\end{definition}

We shall show after Proposition~\ref{freq} that if $H_q(r)>0$ for all sufficiently small $r$, then the limit $N_q(0^+)=\lim_{r\downarrow0}N_q(r)$ exists and is either finite or equal to $+\infty$.

\begin{corollary}[Points of frequency below two]\label{criterion}
For a local minimizer $u$, the set
\[
 \mathcal R=\{q\in\G:N_q(0+)<2\}
\]
is relatively open in $\G$, the set of contact points where $|\nabla u^\pm|=\lambda_\pm$ on both sides. It is locally a $C^{1,1/2}$ submanifold of $F^+$ of dimension $n-2$. At every point of $\mathcal R$ the frequency is $3/2$, and in a neighbourhood of each such point $\mathcal R$ coincides with the branching set. The condition $N_q(0+)<2$ includes the requirement that $H_q(r)>0$ for all sufficiently small $r$.
\end{corollary}

\subsection{Approximation at smaller radii}\label{ssec:approx}
The proof of Theorem~\ref{main} amounts to showing that an approximation at one radius improves as the radius decreases. We write $a(q,r)=h_q(r)/r^{3/2}$ for the amplitude measured at radius $r$. It is independent of $r$ for a profile centred on its edge.
To estimate the error at radius $r$, we compare the deviation with all profiles of degree $3/2$. We allow their amplitudes, directions and edges to vary. We also allow an affine function on each side of the plane, since the tangent planes at two centres may differ. We fix $0<\gamma<1/2$. For a ball $B$ centred on $\Pi$ abbreviate
\[
 |v|_{\gamma,B}=[v]_{C^{0,\gamma}(\overline{B^+})}
                      +[v]_{C^{0,\gamma}(\overline{B^-})}.
\]
This measures differences of values on the same side. It is unchanged by adding different constants on the two sides.
\begin{definition}\label{excess}
Let $\M$ consist of the pairs $m=\ell+P_{c,\boldsymbol e,p}$ with $\ell^\pm$ affine. We call $m$ a \emph{comparison pair}. Its two components are $m^\pm=\ell^\pm+P_{c,\boldsymbol e,p}^\pm$. When we speak of the edge of $m$, we mean the plane $E$ of its profile. The \emph{excess at $q$ and radius $r$} is the dimensionless error
\[
 \mathcal E(q,r)=\frac{r^{\gamma-3/2}}{a(q,r)}
 \inf_{m\in\M}|\varphi^{(q)}-m|_{\gamma,B_r}.
\]
A comparison pair is called nearly optimal if its error is at most twice the infimum (or arbitrarily close to zero if the infimum vanishes). We fix its two constants by matching the values at the centre.
\end{definition}
\begin{figure}[!ht]
\centering\setlength{\unitlength}{1bp}
\begin{picture}(385,159)
\put(0,0){\pdfliteral{
q 155 83 m 155 112.271105 131.271105 136 102 136 c 72.728895 136 49 112.271105 49 83 c 49 53.728894999999994 72.728895 30 102 30 c 131.271105 30 155 53.728894999999994 155 83 c h W n
q 0.08 0.1 0.13 RG 1.65 w [] 0 d 114.218 29.470 m 113.771 30.362 l 113.333 31.254 l 112.902 32.146 l 112.479 33.039 l 112.064 33.931 l 111.657 34.823 l 111.259 35.715 l 110.868 36.607 l 110.485 37.499 l 110.110 38.392 l 109.743 39.284 l 109.384 40.176 l 109.033 41.068 l 108.690 41.960 l 108.355 42.852 l 108.028 43.745 l 107.708 44.637 l 107.397 45.529 l 107.094 46.421 l 106.799 47.313 l 106.512 48.206 l 106.232 49.098 l 105.961 49.990 l 105.698 50.882 l 105.443 51.774 l 105.195 52.666 l 104.956 53.558 l 104.725 54.451 l 104.501 55.343 l 104.286 56.235 l 104.079 57.127 l 103.879 58.019 l 103.688 58.912 l 103.505 59.804 l 103.330 60.696 l 103.162 61.588 l 103.003 62.480 l 102.852 63.372 l 102.709 64.264 l 102.574 65.157 l 102.448 66.049 l 102.329 66.941 l 102.219 67.833 l 102.116 68.725 l 102.022 69.618 l 101.937 70.510 l 101.859 71.402 l 101.791 72.294 l 101.731 73.186 l 101.680 74.078 l 101.637 74.971 l 101.605 75.863 l 101.583 76.755 l 101.571 77.647 l 101.573 78.539 l 101.590 79.431 l 101.628 80.323 l 101.696 81.216 l 101.811 82.108 l 102.000 83.000 l 102.275 83.892 l 102.624 84.784 l 103.020 85.677 l 103.446 86.569 l 103.893 87.461 l 104.355 88.353 l 104.830 89.245 l 105.316 90.137 l 105.813 91.029 l 106.319 91.922 l 106.834 92.814 l 107.358 93.706 l 107.891 94.598 l 108.432 95.490 l 108.981 96.382 l 109.539 97.275 l 110.105 98.167 l 110.680 99.059 l 111.262 99.951 l 111.853 100.843 l 112.452 101.736 l 113.059 102.628 l 113.674 103.520 l 114.297 104.412 l 114.928 105.304 l 115.567 106.196 l 116.214 107.089 l 116.869 107.981 l 117.533 108.873 l 118.204 109.765 l 118.883 110.657 l 119.570 111.549 l 120.266 112.442 l 120.969 113.334 l 121.680 114.226 l 122.399 115.118 l 123.126 116.010 l 123.862 116.902 l 124.605 117.794 l 125.356 118.687 l 126.115 119.579 l 126.882 120.471 l 127.657 121.363 l 128.440 122.255 l 129.231 123.147 l 130.030 124.040 l 130.837 124.932 l 131.652 125.824 l 132.475 126.716 l 133.306 127.608 l 134.145 128.500 l 134.992 129.393 l 135.847 130.285 l 136.709 131.177 l 137.580 132.069 l 138.459 132.961 l 139.346 133.853 l 140.240 134.746 l 141.143 135.638 l 142.053 136.530 l S Q
q 0.03 0.33 0.49 RG 1.3 w [] 0 d 97.220 30.000 m 124.780 136.000 l S Q
q 0.5 0.54 0.56 RG 1 w [] 0 d 108.625 83 m 108.625 86.658888125 105.658888125 89.625 102 89.625 c 98.341111875 89.625 95.375 86.658888125 95.375 83 c 95.375 79.341111875 98.341111875 76.375 102 76.375 c 105.658888125 76.375 108.625 79.341111875 108.625 83 c h S Q
q 108.625 83 m 108.625 86.658888125 105.658888125 89.625 102 89.625 c 98.341111875 89.625 95.375 86.658888125 95.375 83 c 95.375 79.341111875 98.341111875 76.375 102 76.375 c 105.658888125 76.375 108.625 79.341111875 108.625 83 c h W n
q 0.67 0.23 0.10 RG 1.35 w [1 .65] 0 d 89.450 30.000 m 115.950 136.000 l S Q
Q
Q
q 0.5 0.54 0.56 RG 0.7 w [] 0 d 155 83 m 155 112.271105 131.271105 136 102 136 c 72.728895 136 49 112.271105 49 83 c 49 53.728894999999994 72.728895 30 102 30 c 131.271105 30 155 53.728894999999994 155 83 c h S Q
q 0.08 0.1 0.13 rg 103.9 83 m 103.9 84.0493415 103.0493415 84.9 102 84.9 c 100.9506585 84.9 100.1 84.0493415 100.1 83 c 100.1 81.9506585 100.9506585 81.1 102 81.1 c 103.0493415 81.1 103.9 81.9506585 103.9 83 c h f Q
q 338 83 m 338 112.271105 314.271105 136 285 136 c 255.728895 136 232 112.271105 232 83 c 232 53.728894999999994 255.728895 30 285 30 c 314.271105 30 338 53.728894999999994 338 83 c h W n
q 0.08 0.1 0.13 RG 1.65 w [] 0 d 281.740 29.470 m 281.718 30.362 l 281.698 31.254 l 281.679 32.146 l 281.661 33.039 l 281.645 33.931 l 281.630 34.823 l 281.617 35.715 l 281.605 36.607 l 281.594 37.499 l 281.585 38.392 l 281.578 39.284 l 281.572 40.176 l 281.568 41.068 l 281.565 41.960 l 281.564 42.852 l 281.564 43.745 l 281.567 44.637 l 281.571 45.529 l 281.577 46.421 l 281.584 47.313 l 281.594 48.206 l 281.606 49.098 l 281.620 49.990 l 281.635 50.882 l 281.653 51.774 l 281.674 52.666 l 281.696 53.558 l 281.721 54.451 l 281.749 55.343 l 281.779 56.235 l 281.812 57.127 l 281.847 58.019 l 281.886 58.912 l 281.928 59.804 l 281.974 60.696 l 282.022 61.588 l 282.075 62.480 l 282.131 63.372 l 282.192 64.264 l 282.257 65.157 l 282.326 66.049 l 282.401 66.941 l 282.480 67.833 l 282.565 68.725 l 282.656 69.618 l 282.754 70.510 l 282.858 71.402 l 282.969 72.294 l 283.087 73.186 l 283.213 74.078 l 283.348 74.971 l 283.492 75.863 l 283.644 76.755 l 283.806 77.647 l 283.979 78.539 l 284.161 79.431 l 284.354 80.323 l 284.558 81.216 l 284.774 82.108 l 285.000 83.000 l 285.238 83.892 l 285.486 84.784 l 285.746 85.677 l 286.017 86.569 l 286.298 87.461 l 286.590 88.353 l 286.892 89.245 l 287.203 90.137 l 287.523 91.029 l 287.853 91.922 l 288.190 92.814 l 288.536 93.706 l 288.889 94.598 l 289.249 95.490 l 289.615 96.382 l 289.988 97.275 l 290.367 98.167 l 290.751 99.059 l 291.141 99.951 l 291.535 100.843 l 291.934 101.736 l 292.338 102.628 l 292.745 103.520 l 293.157 104.412 l 293.572 105.304 l 293.990 106.196 l 294.412 107.089 l 294.837 107.981 l 295.266 108.873 l 295.697 109.765 l 296.130 110.657 l 296.567 111.549 l 297.006 112.442 l 297.447 113.334 l 297.891 114.226 l 298.337 115.118 l 298.785 116.010 l 299.235 116.902 l 299.687 117.794 l 300.142 118.687 l 300.598 119.579 l 301.056 120.471 l 301.516 121.363 l 301.977 122.255 l 302.440 123.147 l 302.905 124.040 l 303.372 124.932 l 303.840 125.824 l 304.310 126.716 l 304.782 127.608 l 305.255 128.500 l 305.729 129.393 l 306.205 130.285 l 306.682 131.177 l 307.161 132.069 l 307.641 132.961 l 308.123 133.853 l 308.606 134.746 l 309.090 135.638 l 309.576 136.530 l S Q
q 0.67 0.23 0.10 RG 1.35 w [4 2] 0 d 277.350 30.000 m 303.850 136.000 l S Q
Q
q 0.5 0.54 0.56 RG 0.7 w [] 0 d 338 83 m 338 112.271105 314.271105 136 285 136 c 255.728895 136 232 112.271105 232 83 c 232 53.728894999999994 255.728895 30 285 30 c 314.271105 30 338 53.728894999999994 338 83 c h S Q
q 0.08 0.1 0.13 rg 286.9 83 m 286.9 84.0493415 286.0493415 84.9 285 84.9 c 283.9506585 84.9 283.1 84.0493415 283.1 83 c 283.1 81.9506585 283.9506585 81.1 285 81.1 c 286.0493415 81.1 286.9 81.9506585 286.9 83 c h f Q
q 0.54 0.59 0.62 RG 0.55 w [] 0 d 100.321 89.409 m 271.569 134.270 l S Q
q 0.54 0.59 0.62 RG 0.55 w [] 0 d 100.321 76.591 m 271.569 31.730 l S Q
q 0.08 0.1 0.13 RG 1.5 w [] 0 d 21 12 m 38 12 l S Q
q 0.03 0.33 0.49 RG 1.5 w [] 0 d 146 12 m 163 12 l S Q
q 0.67 0.23 0.10 RG 1.5 w [4 2] 0 d 261 12 m 278 12 l S Q
}}
\diagramlabel{94}{84}{$q$}
\diagramlabel{102}{150}{$B_r(q)$}
\diagramlabel{277}{84}{$q$}
\diagramlabel{285}{150}{$B_{r/8}(q)$}
\diagramlabel{195}{83}{$\times 8$}
\diagramlabel{76}{12}{$\mathcal R$ (projected)}
\diagramlabel{194}{12}{profile at $r$}
\diagramlabel{314}{12}{profile at $r/8$}
\end{picture}
\caption{The projected regular branching set in dimension three. The small disk centred at $q$ in the left panel is enlarged eightfold on the right. The black curve is the same in both views. The blue line is the boundary between contact and separation for the profile chosen at radius $r$. At radius $r/8$ a new position and direction are chosen, giving the dashed line.}\label{fig:excess}
\end{figure}
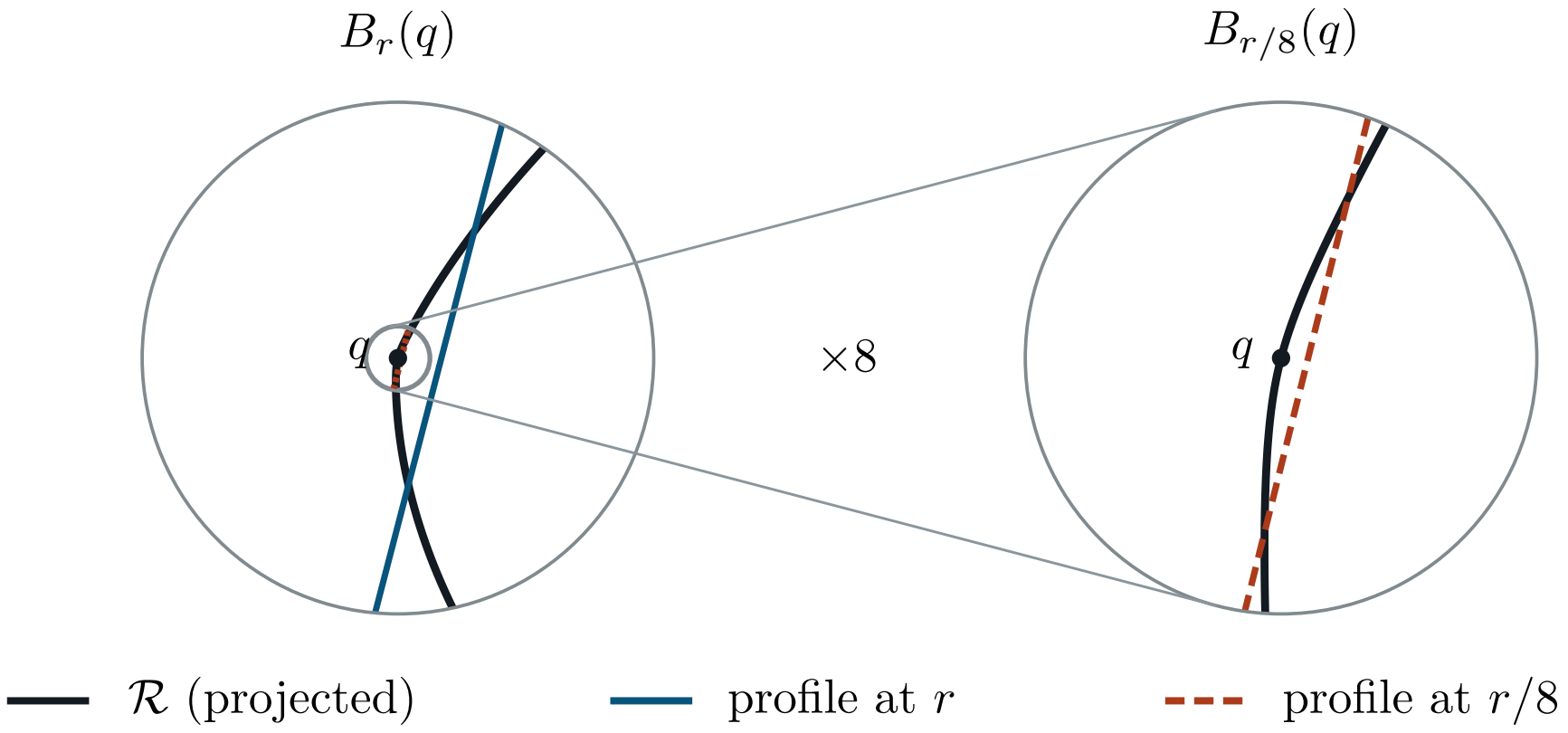

\begin{theorem}[Decay of the excess]\label{decay}
Let $0<\gamma,\alpha<1/2$. For sufficiently small $\delta,\eta$ and every $u\in\mathcal C(\delta,\eta)$,
\[
 \mathcal E(q,r)\le C\big(r/d(q)\big)^\alpha,\qquad
 q\in\G\cap B'_{1/2},\quad 0<r\le d(q)/8,
 \qquad d(q)=\dist(q,\partial B'_{1/2}).
\]
\end{theorem}

The limiting problem helps explain the geometric conclusion. For the thin obstacle problem, Athanasopoulos, Caffarelli and Salsa proved that near a point of frequency $3/2$ the free boundary is a $C^{1,\alpha}$ surface of dimension $n-2$ \cite{ACS}. A related result holds for stationary two-valued graphs. Krummel and Wickramasekera proved that near a branch point with a tangent function of degree $3/2$ the branch set is an analytic submanifold of dimension $n-2$ \cite{KW}. For the Bernoulli problem we need an estimate for the original pair that holds uniformly as the centre varies. Theorem~\ref{decay} supplies that estimate.

The next theorem explains how this estimate determines both the limiting profile at a point and the tangent plane to the branching set.
\begin{theorem}[From approximation to regularity]\label{geometry}
Suppose $0<\alpha\le\alpha_0$, $\alpha<1/2$, and let $u\in\mathcal C(\delta,\eta)$, with $\delta,\eta$ in Definition~\ref{flat} sufficiently small. Assume $\mathcal E(q,r)\le C_{\mathcal E} r^\alpha$ for $q\in\G\cap B'_{1/4}$, $0<r\le r_0\le1/32$, with $C_{\mathcal E}r_0^\alpha$ sufficiently small. There are an amplitude $c(q)>0$ and a direction $\boldsymbol e(q)$ in the tangent coordinates such that
\begin{equation}\label{expansion}
 |\varphi^{(q)}(x)-c(q)\Phi(x'\cdot \boldsymbol e(q),t)|
 \le C\,C_{\mathcal E} c(q)|x|^{3/2+\alpha}\qquad (|x|\le r_0).
\end{equation}
For each nearly optimal comparison pair at radius $r$, its amplitude is $c(q)(1+O(C_{\mathcal E}r^\alpha))$, and $a(q,r)\asymp c(q)$. Its direction differs from $\boldsymbol e(q)$ by $O(C_{\mathcal E}r^\alpha)$, its edge lies at distance $O(C_{\mathcal E}r^{1+\alpha})$ from the centre, and the gradients of its affine parts are $O(C_{\mathcal E}c(q)r^{1/2+\alpha})$. In a neighbourhood of each $q_0\in\G\cap B'_{1/8}$ the sets $\G$ and $\B$ agree and form a $C^{1,\alpha}$ submanifold of $F^+$ of dimension $n-2$. The amplitude $c(q)$ and the unit vector $\boldsymbol e^\sharp(q)$ defined in Theorem~\ref{main} are $\alpha$-Hölder there.
\end{theorem}

We can now express the opening in the original coordinates. In the following statement $q_0$ is as in Theorem~\ref{geometry}, and $\theta_{qq_0}$ denotes the slope of the common tangent plane at $q$ in the coordinates at $q_0$.
\begin{corollary}[Opening of the gap]\label{gap}
In the coordinates at $q_0$, let $x'$ be a separated point close to zero, put $\bar x^+=(x',f_+(x'))$, and let $q$ be a nearest point of $\G$ to $\bar x^+$. With $\rho=|\bar x^+-q|$,
\[
 f_+(x')-f_-(x')=c^\sharp(q)\rho^{3/2}(1+O(\rho^\alpha)),\qquad
 c^\sharp(q)=\sqrt{1+|\theta_{qq_0}|^2}\,c(q).
\]
The coefficient is positive and $\alpha$-Hölder. Neither sheet is $C^{1,\beta}$ in any neighbourhood of $q_0$ for $\beta>1/2$.
\end{corollary}

\begin{remark}[Optimal regularity of the two sheets near $\mathcal R$]\label{rem:optimal}
Near each $q_0\in\mathcal R$ both sheets are $C^{1,1/2}$. To see this, we work in a neighbourhood where $\G=\mathcal R$. The amplitude in \eqref{expansion} is locally bounded. Thus in the tangent coordinates at every $q\in\mathcal R$ in a smaller neighbourhood,
\[
 \sup_{B_r^\pm}|\varphi^{(q)}|\le Cr^{3/2}
\]
with a common constant and a common upper bound on $r$. We use this estimate first at points of $\mathcal R$ and then on balls away from $\mathcal R$.

Let us write $\boldsymbol\nu(q)$ for the common upward unit normal at $q\in\mathcal R$. We compare the tangent planes at $q$ and $p$ by approximating the same sheet on a common disk. We set $r=|q-p|$ and write $q=(q',q_n)$ and $p=(p',p_n)$ in the frame at $q_0$. As in Corollary~\ref{gap}, the slopes of the tangent planes at $q$ and $p$ in this frame are $\theta_{qq_0}$ and $\theta_{pq_0}$, so the tangent planes are the graphs of
\[
 L_q(x')=q_n+\theta_{qq_0}\cdot(x'-q'),\qquad
 L_p(x')=p_n+\theta_{pq_0}\cdot(x'-p').
\]
If $x'\in B'_{2r}(q')$, the point $\bar x=(x',f_+(x'))$ satisfies $|\bar x-q|+|\bar x-p|\le Cr$ by the Lipschitz bound on $f_+$. Applying the trace estimate in the frame at $q$ gives
\[
 |f_+(x')-L_q(x')|
 =\sqrt{1+|\theta_{qq_0}|^2}\,|(\bar x-q)\cdot\boldsymbol\nu(q)|
 \le Cr^{3/2},
\]
and the same bound holds with $p$ in place of $q$. Thus $|L_q-L_p|\le 2Cr^{3/2}$ on $B'_{2r}(q')$. For each coordinate direction $\boldsymbol e_i$ in the fixed horizontal frame,
\[
 r(\theta_{qq_0}-\theta_{pq_0})\cdot \boldsymbol e_i
 =(L_q-L_p)(q'+r\boldsymbol e_i)-(L_q-L_p)(q').
\]
Both values on the right are bounded by $2Cr^{3/2}$. After division by $r$ this yields $|\theta_{qq_0}-\theta_{pq_0}|\le Cr^{1/2}$. The formula for the unit normals gives
\[
 |\boldsymbol\nu(q)-\boldsymbol\nu(p)|
 =\left|\frac{(-\theta_{qq_0},1)}{\sqrt{1+|\theta_{qq_0}|^2}}
       -\frac{(-\theta_{pq_0},1)}{\sqrt{1+|\theta_{pq_0}|^2}}\right|
 \le C|\theta_{qq_0}-\theta_{pq_0}|\le Cr^{1/2}.
\]

Now let $\bar x$ be a point on either sheet at distance $\rho>0$ from $\mathcal R$, and let $q\in\mathcal R$ be a nearest point. We project $\bar x$ onto $\Pi$ in the frame at $q$. The sheets have uniformly bounded slopes, so the distance from this projection to the projected set $\mathcal R$ is comparable to $\rho$. A ball centred at the projection with radius a sufficiently small fixed multiple of $\rho$ is therefore disjoint from $\G$ on $\Pi$ and lies in $B_{C\rho}(0)$. On this ball the growth estimate gives $|\varphi^{(q)}|\le C\rho^{3/2}$. Lemma~\ref{single}, with $\beta=1/2$, gives on the concentric ball of half the radius
\[
 \|\nabla\varphi^{(q)}\|_\infty\le C\rho^{1/2},
 \qquad [\nabla\varphi^{(q)}]_{C^{0,1/2}}\le C
\]
on each side. The small-gradient hypothesis of the lemma follows from (H.2) after shrinking the neighbourhood, since $\nabla\varphi^{(q)}(0^\pm)=0$. Taking traces gives the same local modulus for the normal to each sheet and bounds its difference from $\boldsymbol\nu(q)$ by $C\rho^{1/2}$.

Let $\bar x_1,\bar x_2$ lie on the same sheet, set $\varrho=|\bar x_1-\bar x_2|$ and $\rho_i=\dist(\bar x_i,\mathcal R)$, and assume $\rho_1\ge\rho_2$. We denote the normal on the sheet by $\boldsymbol\nu_F$. If $\varrho\le \epsilon_0\rho_1$ for a sufficiently small fixed $\epsilon_0>0$, the local estimate at $\bar x_1$ gives $|\boldsymbol\nu_F(\bar x_1)-\boldsymbol\nu_F(\bar x_2)|\le C\varrho^{1/2}$. If $\varrho>\epsilon_0\rho_1$, we take nearest points $q_i\in\mathcal R$, with $q_i=\bar x_i$ when $\rho_i=0$. Then
\[
 |q_1-q_2|\le \rho_1+\varrho+\rho_2\le (1+2/\epsilon_0)\varrho,
\]
and the estimates on and off $\mathcal R$ give
\[
 |\boldsymbol\nu_F(\bar x_1)-\boldsymbol\nu_F(\bar x_2)|
 \le C\bigl(\rho_1^{1/2}+|q_1-q_2|^{1/2}+\rho_2^{1/2}\bigr)
 \le C' \varrho^{1/2}.
\]
Corollary~\ref{gap} shows that the exponent is sharp.

This conclusion concerns the normals to the sheets. For the direction $\boldsymbol e^\sharp$ within their common tangent plane, the proof of Theorem~\ref{decay} uses $3/2+\alpha<2$: at quadratic growth the reflected harmonic component can contain a polynomial of degree two. Section~\ref{sec:endpoint} obtains the exponent $1/2$ for the tangent plane to the branching set by differentiating along that set. The remainder in \eqref{expansion} and the modulus for $c(q)$ retain their stated exponents.
\end{remark}

\subsection{Structure of the paper}

Section~\ref{sec:fixed} expresses the Bernoulli energy in partial hodograph coordinates and derives the two first variation identities for $\varphi$. Section~\ref{sec:order} uses these identities to estimate the Almgren frequency and identifies the homogeneous limits of frequency below two as profiles of degree $3/2$ at points of $\G$.

Section~\ref{sec:centres} relates the coordinates at two nearby points. This allows both the centre and the radius to vary when taking limits of the rescaled deviations. Section~\ref{sec:profiles} estimates how the amplitude, direction and position of a comparison profile change when two approximations are close on the same ball.

Section~\ref{sec:geometry} first assumes decay of the excess and deduces the local graph representation of the branching set and the expansion for the opening between the sheets. Section~\ref{sec:decay} proves this decay: after subtracting a comparison profile, we use the domain variation to determine the boundary conditions for the limiting error and classify the solutions of the resulting problem. Section~\ref{sec:mainproof} combines these estimates to prove the main theorem and shows how a frequency bound at one radius gives a neighbourhood of regular branch points.

Section~\ref{sec:endpoint} differentiates along the regular branching set and compares tangent directions at nearby points to obtain $C^{1,1/2}$ regularity. Section~\ref{sec:questions} discusses higher-order expansions, variable Bernoulli weights and points of frequency at least two. Appendix~\ref{sec:notation} lists the main symbols, with the place where each of them is defined.

\section{A variational problem on a fixed plane}\label{sec:fixed}
In this section we rewrite the minimality of $u$ in the hodograph coordinates of Definition~\ref{hodograph}. Proposition~\ref{exact} shows that the deviation minimizes an energy on the two fixed half-spaces $\{\pm t>0\}$, under the constraint $[\varphi]\ge0$ on the plane $\Pi$. We then derive the conditions satisfied by the deviation on $\Pi$, and two integral identities, \eqref{first} and \eqref{second}, which are the starting point of the frequency estimates in Section~\ref{sec:order}.

We first express the derivatives of $u$ through those of the deviation. By definition of the height $X=X^{(q)}$, we have $u(x',X(x',t))=\lambda_\pm t$ on the two sides, with $\partial_tX=1+\varphi_t$ and $\nabla'X=\nabla'\varphi$. We differentiate this identity with respect to $t$ and to $x'$, and evaluate the derivatives of $u$ at the point $(x',X(x',t))$:
\begin{equation}\label{grad}
1+\varphi_t=\lambda_\pm/\partial_nu,\qquad \nabla'\varphi=-\nabla'u/\partial_nu.
\end{equation}
In particular, if $q\in\G$, the deviation and its gradient vanish on both sides at the origin. Indeed $\varphi(0,0^\pm)=f_\pm(0)=0$, because the origin lies on both sheets; $\nabla'u^\pm(0)=0$, because the common tangent plane at the origin is horizontal; and $\partial_nu^\pm(0)=|\nabla u^\pm(0)|=\lambda_\pm$, because $\mu(q)=0$. Then \eqref{grad} gives $\nabla'\varphi=0$ and $\varphi_t=0$ at the origin.

We call $Q_r$ a \emph{cylinder of definition} if the height $X^{(q)}(x',t)$ is defined for $x'\in\overline{B'_r}$ and $0<|t|\le r$, and if the region of physical space between the levels $t=-r$ and $t=r$,
\[
 \mathcal U_\varphi=\bigl\{(x',x_n):\ x'\in B'_r,\ X^{(q)}(x',-r)<x_n<X^{(q)}(x',r)\bigr\},
\]
is compactly contained in $\mathcal U$. In such a cylinder we compare the deviation with the following competitors. A pair $v=(v^+,v^-)$ of Lipschitz functions on $\overline{Q_r^+}$ and $\overline{Q_r^-}$ is \emph{admissible} if $v=\varphi$ in a neighbourhood of $\partial Q_r$, if $[v]\ge0$ on $B'_r$, and if $1+\partial_tv^\pm\ge c$ on $Q_r^\pm$ for some constant $c>0$. The last condition means that, for each $x'$, the map $t\mapsto t+v^\pm(x',t)$ has a Lipschitz inverse on each side.

\begin{proposition}\label{exact}
Let $F(p)=|p|^2/(1+p_n)$ for $p_n>-1$, and let $Q_r$ be a cylinder of definition. Here $p=(p',p_n)\in\R^n$ is the variable of the density; the letter $p$ also denotes points elsewhere in the paper, but the density $F$ and its derivatives are always evaluated at a gradient, so there is no risk of confusion. Then
\begin{equation}\label{exactenergy}
J(u;\mathcal U_\varphi)=\sum_\pm\int_{Q_r^\pm}w^\pm F(\nabla\varphi^\pm)+2\sum_\pm w^\pm|Q_r^\pm|,
\end{equation}
and $\varphi$ minimizes $\sum_\pm\int_{Q_r^\pm}w^\pm F(\nabla v^\pm)$ among admissible pairs $v$.
\end{proposition}
\begin{proof}
The proof has two steps. First we compute the energy of $u$ in the new variables, which gives \eqref{exactenergy}. Then we associate with each admissible pair a competitor for $u$, whose energy is given by the same formula.

\smallskip\noindent\emph{Step 1) The energy in the new variables.}
On each side we change variables by $x_n=t+\varphi(x',t)$. The Jacobian is $1+\varphi_t$. The identities in \eqref{grad} give
\[
 \partial_nu=\frac{\lambda_\pm}{1+\varphi_t},
 \qquad
 \nabla'u=-\frac{\lambda_\pm\nabla'\varphi}{1+\varphi_t}.
\]
Since $w=\lambda_\pm^2$ on the two sides, the energy density in the new variables is
\begin{equation}\label{heightdensity}
 (|\nabla u|^2+w)(1+\varphi_t)
 =w\left(\frac{1+|\nabla'\varphi|^2}{1+\varphi_t}+1+\varphi_t\right)
 =w\bigl(2+F(\nabla\varphi)\bigr).
\end{equation}
The region between the two traces, where $u=0$, gives no contribution to $J(u;\mathcal U_\varphi)$, because there $\nabla u=0$ and neither phase is present. Integrating \eqref{heightdensity} over $Q_r^\pm$ gives \eqref{exactenergy}.

\smallskip\noindent\emph{Step 2) Competitors.}
Let $v$ be an admissible pair. On each side the map $t\mapsto t+v^\pm(x',t)$ is increasing, and we define $\widetilde u$ by $\widetilde u(x',t+v^\pm(x',t))=\lambda_\pm t$. Between the two traces of $v$, which are ordered because $[v]\ge0$, we set $\widetilde u=0$. The function $\widetilde u$ is Lipschitz, and it coincides with $u$ near $\partial\mathcal U_\varphi$, because $v=\varphi$ near $\partial Q_r$. Moreover the levels of $\widetilde u$ have heights $t+v^\pm(x',t)$, so Step~1 applies to $\widetilde u$ with $v$ in place of $\varphi$. Since $u$ is a local minimizer and $\mathcal U_\varphi$ is compactly contained in $\mathcal U$, we conclude that
\[
 0\le J(\widetilde u;\mathcal U_\varphi)-J(u;\mathcal U_\varphi)
 =\sum_\pm\int_{Q_r^\pm} w^\pm\bigl(F(\nabla v^\pm)-F(\nabla\varphi^\pm)\bigr).
\]
\end{proof}

We now derive the conditions satisfied by the deviation on $\Pi$; they express the Euler--Lagrange equation of the problem in Proposition~\ref{exact}. Let us write
\[
 \boldsymbol J^\pm=w^\pm DF(\nabla\varphi^\pm),\qquad J^\pm_n=\boldsymbol J^\pm\cdot\boldsymbol e_n,
\]
for the flux on each side and its normal component. Variations supported in the open half-cylinders $Q_r^\pm$ are admissible for both signs, so $\operatorname{div}\boldsymbol J^\pm=0$ weakly in $Q_r^\pm$. To obtain the conditions on $\Pi$, let $\zeta=(\zeta^+,\zeta^-)$ be a pair of smooth functions on $\overline{Q_r^\pm}$ vanishing near the lateral boundary and near $t=\pm r$, and let $\varphi_s=\varphi+s\zeta$. For $|s|$ small the condition $1+\partial_t\varphi_s^\pm>0$ holds, so the admissibility of $\varphi_s$ depends only on the sign of $[\varphi_s]=[\varphi]+s[\zeta]$. We integrate by parts on each half, using $\operatorname{div}\boldsymbol J^\pm=0$ and the fact that the outward normal on $\Pi$ is $-\boldsymbol e_n$ for the upper half and $\boldsymbol e_n$ for the lower half. The derivative of the energy at $s=0$ is therefore
\begin{equation}\label{bcderivative}
 \sum_\pm\int_{\Pi}\! (\mp J^\pm_n)\,\zeta^\pm
 =\int_{\Pi}(-J^+_n\zeta^++J^-_n\zeta^-).
\end{equation}
We use three kinds of variations.
\begin{enumerate}
\renewcommand{\labelenumi}{(\roman{enumi})}
\item If $\zeta^+=\zeta^-$ on $\Pi$, then $[\varphi_s]=[\varphi]$ for both signs of $s$, and \eqref{bcderivative} vanishes. Since the common trace of $\zeta^\pm$ is arbitrary, $J^+_n=J^-_n$ on $\Pi$. We denote this common normal flux by $-\mu$.
\item If $[\zeta]\ge0$, then $[\varphi_s]\ge0$ for $s\ge0$, so the derivative from the right is nonnegative: by \eqref{bcderivative} and (i), $\int_\Pi\mu[\zeta]\ge0$. Since $[\zeta]$ is an arbitrary nonnegative function, $\mu\ge0$.
\item On a compact subset of the separated set $\{[\varphi]>0\}$, we have $[\varphi_s]>0$ for both signs of $s$ small and every $\zeta$, so $\mu=0$ there.
\end{enumerate}
Thus
\begin{equation}\label{bc}
 w^+F_{p_n}(\nabla\varphi^+)=w^-F_{p_n}(\nabla\varphi^-)=-\mu,
 \qquad \mu\ge0,\quad \mu[\varphi]=0
 \quad\text{on }\Pi .
\end{equation}
These conditions agree with (H.3). Indeed $F_{p_n}(p)=1-(1+|p'|^2)/(1+p_n)^2$, and by \eqref{grad} this gives $w^\pm F_{p_n}(\nabla\varphi^\pm)=\lambda_\pm^2-|\nabla u^\pm|^2$ at the corresponding points of the sheets. On the contact set the traces correspond to two-phase points, and (H.3) shows that $\mu$ is the common value $|\nabla u^\pm|^2-\lambda_\pm^2$ of Definition~\ref{twophase}; this is why we use the same letter. On the separated set the traces correspond to single-phase points, where $|\nabla u^\pm|=\lambda_\pm$, in agreement with $\mu=0$.

Finally we derive two integral identities that will be used in Section~\ref{sec:order} to estimate the frequency. They come from two variations that are admissible for both signs of the parameter, so that the derivative of the energy vanishes for each of them. Let $Q_{r_0}$ be a cylinder of definition, and let $\chi:[0,\infty)\to[0,1]$ be smooth, constant near $0$ and supported in $[0,r_0)$; below $\chi$ and its derivative $\chi'$ are evaluated at $|x|$. The two variations are the following.
\begin{enumerate}
\renewcommand{\labelenumi}{(\alph{enumi})}
\item The multiplication $\varphi_s=(1+s\chi(|x|))\varphi$. On $\Pi$ we have $[\varphi_s]=(1+s\chi(|x'|))[\varphi]\ge0$ for $|s|<1$.
\item The domain variation $\varphi_s=\varphi\circ\Psi_s^{-1}$, where $\Psi_s(x)=x+s\boldsymbol X(x)$ and $\boldsymbol X(x)=\chi(|x|)x$. For $|s|$ small, $\Psi_s$ is a diffeomorphism that maps $\Pi$ and each half-space onto themselves. On $\Pi$ the two traces are therefore composed with the same map $\Psi_s^{-1}$, and they keep their order.
\end{enumerate}
In both cases $1+\partial_t\varphi_s^\pm>0$ for $|s|$ small. For (a) we have $\nabla\varphi_s=\nabla\varphi+s(\chi\nabla\varphi+\chi'\varphi\,\hat{\boldsymbol x})$, where $\hat{\boldsymbol x}=x/|x|$. For (b) we use the first variation of an integral under a change of variables,
\[
 \frac{d}{ds}\Big|_{s=0}\int F\bigl(\nabla(\varphi\circ\Psi_s^{-1})\bigr)
 =\int\bigl(F\operatorname{div}\boldsymbol X-DF\cdot(D\boldsymbol X)^T\nabla\varphi\bigr),
\]
together with $\operatorname{div}\boldsymbol X=n\chi+|x|\chi'$ and $(D\boldsymbol X)^T\nabla\varphi=\chi\nabla\varphi+|x|\chi'(\partial_r\varphi)\,\hat{\boldsymbol x}$, where $\partial_r\varphi=\hat{\boldsymbol x}\cdot\nabla\varphi$ is the radial derivative. Since the derivatives at $s=0$ vanish, we obtain
\[
 \begin{aligned}
 0&=\sum_\pm\int w^\pm\bigl(\chi\,DF\cdot\nabla\varphi^\pm
                         +\chi'\varphi^\pm\,DF\cdot\hat{\boldsymbol x}\bigr),\\
 0&=\sum_\pm\int w^\pm\bigl(\chi(nF-DF\cdot\nabla\varphi^\pm)
                         +|x|\chi'(F-(DF\cdot\hat{\boldsymbol x})\partial_r\varphi^\pm)\bigr).
 \end{aligned}
\]
Now let $0<r<r_0$, and let $\chi$ increase to the indicator function of $[0,r)$, so that $\chi'$ converges to minus the unit mass at $r$. Passing to the limit, we obtain for almost every $r$
\begin{align}
\sum_\pm\int_{B_r^\pm}w^\pm DF\cdot\nabla\varphi^\pm&=\sum_\pm\int_{\partial^\pm B_r}w^\pm\varphi^\pm\,DF\cdot\hat{\boldsymbol x},\label{first}\\
n\sum_\pm\int_{B_r^\pm}w^\pm F-\sum_\pm\int_{B_r^\pm}w^\pm DF\cdot\nabla\varphi^\pm
 &=r\sum_\pm\int_{\partial^\pm B_r}w^\pm\{F-(DF\cdot\hat{\boldsymbol x})\partial_r\varphi^\pm\}.\label{second}
\end{align}
In these identities and in the two displayed above, $F$ and $DF$ are evaluated at $\nabla\varphi^\pm$ on the side $\pm$.

\section{The order of vanishing}\label{sec:order}
Chang-Lara and Savin used a truncated frequency to study how a one-phase Bernoulli free boundary meets a fixed boundary \cite[Section~4]{CLS}. For the same problem with analytic fixed boundary, Ferreri, Spolaor and Velichkov proved that a corrected Almgren frequency is monotone \cite[Theorem~6.1]{FSV24}. Here we estimate the frequency of the pair $(\varphi^+,\varphi^-)$ obtained by applying the partial hodograph transformation in both phases.

The section is organized as follows. Proposition~\ref{freq} shows that the frequency $N(r)$ of Definition~\ref{frequency} is almost monotone, so that its limit $N(0+)$ exists, and it controls the growth of the height $H(r)$. To identify $N(0+)$ we rescale the deviation. The rescaled deviations converge to minimizers of a quadratic problem (Lemma~\ref{compact}), the limits are homogeneous of degree $N(0+)$ (Corollary~\ref{blow}), and the homogeneous minimizers of degree between one and two are the profiles of degree $3/2$ (Proposition~\ref{class}). The last subsection contains two local estimates for the deviation, which are used in the following sections.

For a homogeneous solution of degree $\kappa$ of the quadratic problem below, $N(r)=\kappa$ for every $r$. For the deviation of a minimizer of the Bernoulli problem $N$ is not monotone, but Proposition~\ref{freq} gives a lower bound for $N'(r)$ whose error is integrable near $q$, because $\omega(r)\le Cr^{\alpha_0}$ by (H.2).

\begin{proposition}\label{freq}
Let $q\in\G$, let $Q_{r_0}$ be a cylinder of definition at $q$, and let $c_1>0$ be sufficiently small.
\begin{enumerate}
\renewcommand{\labelenumi}{(\alph{enumi})}
\item If $H>0$ and $\omega(1+N)\le c_1$ on $(0,r_0]$, then almost everywhere on $(0,r_0)$
\[
 N'\ge-C\omega(1+N)^3/r.
\]
In particular $(1+N)^{-2}-2C\sigma$ is nonincreasing on $(0,r_0]$.
\item The assumptions of (a) follow from the following conditions at the single radius $r_0$:
\[
 H(r_0)>0,\qquad \omega(r_0)M\le c_1/2,\qquad 4CM^2\sigma(r_0)\le1,\qquad\text{where }M=1+N(r_0).
\]
Under these conditions $N(0+)$ exists and, for $0<s<r\le r_0$,
\begin{align}
N(0+)-C(1+N(0+))^3\sigma(r)&\le N(r)\le N(r_0)+CM^3\sigma(r_0),\label{Nbound}\\
\left|\log\frac{H(r)}{H(s)}-\int_s^r\frac{n-1+2N(t)}t\,dt\right|
&\le CM^2\{\omega(r)+\sigma(r)\}.\label{Hbound}
\end{align}
\end{enumerate}
\end{proposition}
\begin{proof}
We split the proof into five steps. In Step~1 we compare the identities \eqref{first} and \eqref{second} with their versions for the quadratic density $|p|^2$, and we estimate the errors. In Step~2 we use them to compute $N'/N$. In Step~3 we bound $N'$ from below, distinguishing two cases. Step~4 integrates the bound and proves (a) and \eqref{Nbound}; Step~5 proves \eqref{Hbound} and completes the proof of (b).

\smallskip\noindent\emph{Step 1) The identities of Section~\ref{sec:fixed} and their errors.}
Let us write
\[
 \mathcal P=\sum_\pm\int_{\partial^\pm B_r}w^\pm\varphi^\pm\partial_r\varphi^\pm,\qquad
 \mathcal X=\sum_\pm\int_{\partial^\pm B_r}w^\pm(\partial_r\varphi^\pm)^2 .
\]
For the quadratic density $F(p)=|p|^2$ we have $DF(p)=2p$, and the identities \eqref{first} and \eqref{second} read $D=\mathcal P$ and $rD'=(n-2)D+2r\mathcal X$. For the density of the Bernoulli problem we write
\[
 F(p)=\frac{|p|^2}{1+p_n}=|p|^2+K(p),\qquad
 |K(p)|\le C|p|^3,\quad |DK(p)|\le C|p|^2\quad (|p|\le1/4).
\]
Substituting this decomposition into \eqref{first} and \eqref{second}, we obtain
\[
 D=\mathcal P+e,\qquad rD'=(n-2)D+2r\mathcal X+f,
\]
where the errors are, with the arguments of $K$ and $DK$ equal to $\nabla\varphi^\pm$ on the side $\pm$,
\[
 \begin{aligned}
 2e&=\sum_\pm\int_{\partial^\pm B_r}w^\pm\varphi^\pm\, DK\cdot\hat{\boldsymbol x}-\sum_\pm\int_{B_r^\pm}w^\pm DK\cdot\nabla\varphi^\pm,\\
 f&=\sum_\pm\int_{B_r^\pm}w^\pm(nK-DK\cdot\nabla\varphi^\pm)
     -r\sum_\pm\int_{\partial^\pm B_r}w^\pm\bigl(K-(DK\cdot\hat{\boldsymbol x})\partial_r\varphi^\pm\bigr).
 \end{aligned}
\]
To estimate them we use $|\nabla\varphi|\le\omega(r)$ on $B_r$ and $|\varphi|\le r\omega(r)$ on $B_r$, which holds because $\varphi$ vanishes at the origin (Section~\ref{sec:fixed}). The bounds on $K$ and $DK$ then give $|K(\nabla\varphi)|+|DK(\nabla\varphi)\cdot\nabla\varphi|\le C\omega|\nabla\varphi|^2$ and $|\varphi\,DK(\nabla\varphi)|\le Cr\omega|\nabla\varphi|^2$, so that, since $D'(r)=\sum_\pm\int_{\partial^\pm B_r}w^\pm|\nabla\varphi^\pm|^2$,
\begin{equation}\label{freqerrors}
 |e|+|f|\le C\omega(D+rD').
\end{equation}
Inserting this bound in the identity for $rD'$, and using $C\omega\le1/2$, which holds for $c_1$ small, we obtain $rD'\le C(D+r\mathcal X)$. Hence
\[
 |e|+|f|\le C\omega(D+r\mathcal X).
\]

\smallskip\noindent\emph{Step 2) The derivative of the frequency.}
Differentiating the surface integral $H(r)$ gives $H'=\frac{n-1}rH+2\mathcal P$. Since $N=rD/H$, we have $N'/N=1/r+D'/D-H'/H$, and the identity for $rD'$ gives
\begin{equation}\label{freqderivation}
 H'=\frac{n-1}{r}H+2\mathcal P,\qquad
 \frac{N'}{N}=\frac1r+\frac{D'}D-\frac{H'}H
            =\frac{2\mathcal X}D-\frac{2\mathcal P}H+\frac f{rD}.
\end{equation}
For the quadratic density $\mathcal P=D$, and by the Cauchy--Schwarz inequality $\mathcal P^2\le H\mathcal X$ the first two terms give $N'\ge0$. For the Bernoulli density we must control the difference between $\mathcal P$ and $D$ and the error $f$.

\smallskip\noindent\emph{Step 3) A lower bound for $N'$.}
We distinguish two cases, according to the size of $r\mathcal X$ compared with $2(1+N)D$. When $r\mathcal X$ is large, the positive term $2\mathcal X/D$ in \eqref{freqderivation} dominates the negative ones. When $r\mathcal X$ is small, the errors $e$ and $f$ are small compared with $D$, and the argument for the quadratic density applies up to small errors.

\emph{First case: $r\mathcal X\ge2(1+N)D$.} By Step~1, $\mathcal P\le D+C\omega(D+r\mathcal X)$ and $f\ge-C\omega(D+r\mathcal X)$. We insert these bounds in \eqref{freqderivation}, using $H=rD/N$:
\[
 \frac{N'}N
 \ge \bigl(2-C\omega(1+N)\bigr)\frac{\mathcal X}D
      -\frac{2N+C\omega(1+N)}r
 \ge \frac{\mathcal X}D-\frac{2(1+N)}r\ge0 .
\]
The second inequality holds when $C\omega(1+N)\le1$, that is, for $c_1$ sufficiently small, and the last one is the assumption of this case.

\emph{Second case: $r\mathcal X<2(1+N)D$.} Then Step~1 gives $|\mathcal P-D|+|f|\le\epsilon D$ with $\epsilon=C\omega(1+N)\le1/2$, after choosing $C$ large enough. By the Cauchy--Schwarz inequality $\mathcal P^2\le H\mathcal X$, and $|\mathcal P|\le(1+\epsilon)D$, so
\[
 \frac{2\mathcal X}D-\frac{2\mathcal P}H
 \ge \frac{2\mathcal P(\mathcal P-D)}{HD}
 \ge -2(1+\epsilon)\epsilon\frac Nr .
\]
Using also $|f|/(rD)\le\epsilon/r$ in \eqref{freqderivation}, we obtain
\[
 N'\ge -C\frac{\omega}{r}N(1+N)^2
 \ge -C\frac{\omega}{r}(1+N)^3.
\]
This bound holds also in the first case, where $N'\ge0$.

\smallskip\noindent\emph{Step 4) Integration of the bound.}
Since $\sigma'=\omega/r$, the bound of Step~3 gives
\[
 \big((1+N)^{-2}\big)'=-2(1+N)^{-3}N'\le 2C\omega/r=2C\sigma',
\]
so $(1+N)^{-2}-2C\sigma$ is nonincreasing. This proves (a).

To prove (b), let $I$ be the largest interval $(s_*,r_0]$ on which $H>0$ and $\omega(1+N)\le c_1$; it is not empty by the conditions at $r_0$ and by continuity. On $I$ the monotonicity gives
\[
 (1+N(r))^{-2}\ge M^{-2}-2C\sigma(r_0)\ge (2M^2)^{-1},
\]
where the last inequality is the assumption $4CM^2\sigma(r_0)\le1$. Thus $1+N\le\sqrt2M$ on $I$, and, since $\omega$ is nondecreasing, $\omega(1+N)\le\sqrt2M\omega(r_0)\le c_1/\sqrt2<c_1$ there. In Step~5 we show that $H$ stays bounded away from zero on $I$. By continuity, both conditions defining $I$ then hold on a larger interval unless $s_*=0$, so $I=(0,r_0]$.

On $I=(0,r_0]$ the quantity $(1+N)^{-2}-2C\sigma$ is monotone and bounded, and $\sigma(r)\to0$ as $r\to0$. Hence $(1+N)^{-2}$ has a positive limit at zero, and $N(0+)$ exists. Integrating the monotonicity between $s$ and $r$, and letting $s\to0$, we obtain $(1+N(r))^{-2}\le(1+N(0+))^{-2}+2C\sigma(r)$, which gives the lower bound in \eqref{Nbound}. Integrating between $r$ and $r_0$ gives $(1+N(r))^{-2}\ge M^{-2}-2C\sigma(r_0)$, which gives the upper bound.

\smallskip\noindent\emph{Step 5) The height bound.}
We now estimate $H$ by integrating the identity for $H'$ in \eqref{freqderivation}. The error in this identity is controlled by $e$, which involves $D'$; to integrate it we need an averaged bound on $D'$. Let us set $Y(t)=t^2D'(t)/H(t)$. The Cauchy--Schwarz inequality and $\mathcal X\le D'$ give $|t\mathcal P/H|\le\sqrt Y$. Differentiating $N=tD/H$ and using the expression of $H'$ in \eqref{freqderivation}, we obtain
\[
 Y=tN'+(n-2)N+2Nt\mathcal P/H
 \le tN'+(n-2)N+\tfrac12Y+2N^2 .
\]
Since $N\le\sqrt2M$, this gives $Y\le 2tN'+CM^2$, and for $b/2\le a<b$,
\[
 \int_a^bY(t)\,\frac{dt}{t}
 \le 2\bigl(N(b)-N(a)\bigr)+CM^2\log(b/a)
 \le C'M^2.
\]
Next we use $\mathcal P=D-e$ in the identity for $H'$, together with $N/t=D/H$ and \eqref{freqerrors}:
\[
 \left|\frac{H'}H-\frac{n-1+2N}t\right|
 =\frac{2|e|}{H}\le C\omega(t)\frac{N+Y}{t}.
\]
We integrate this inequality on $[s,r]$. To do so, we split the interval into dyadic pieces, namely the intervals $[2^{-j-1}r,2^{-j}r]$ with $j\ge0$. On the $j$-th interval $\omega(t)\le\omega(2^{-j}r)$, because $\omega$ is nondecreasing, and the integral of $(N+Y)/t$ is at most $CM^2$ by the previous bound. Since moreover $\omega(2^{-j}r)\le\omega(t)$ for $t\in[2^{-j}r,2^{-j+1}r]$, the sum of the bounds is at most
\[
 CM^2\sum_{j\ge0}\omega(2^{-j}r)
 \le CM^2\left(\omega(r)+\frac{\sigma(r)}{\log2}\right),
\]
which proves \eqref{Hbound} on $I$. In particular, if $s_*>0$, then \eqref{Hbound} with $r=r_0$ keeps $H(s)$ bounded away from zero as $s\downarrow s_*$, and by continuity $H(s_*)>0$. This is the bound used in Step~4 to show that $s_*=0$.
\end{proof}

\begin{remark}
We fix $q\in\G$ and suppose that $H_q(r)>0$ for all sufficiently small $r$. Then $N_q(r)$ has a limit as $r\downarrow0$, either finite or equal to $+\infty$. To see this, suppose first that $\liminf_{r\downarrow0}N_q(r)<\infty$. We choose $r_j\downarrow0$ and $M<\infty$ such that $1+N_q(r_j)\le M$. At $q$ both gradients of the deviation vanish, so (H.2) gives $\omega_q(r)\le Cr^{\alpha_0}$ and hence $\sigma_q(r)\to0$. For any sufficiently large $j$ we therefore have $\omega_q(r_j)M\le c_1/2$ and $4CM^2\sigma_q(r_j)\le1$. Applying part (b) of Proposition~\ref{freq} at this single radius gives a finite limit. The only remaining possibility is $\liminf_{r\downarrow0}N_q(r)=+\infty$, in which case $N_q(r)\to+\infty$.

When the limit is below two, Corollary~\ref{blow} identifies it as $3/2$, and Corollary~\ref{criterion} gives the local description of the branching set. This conclusion requires control of the frequency only at the point under consideration.
\end{remark}

\subsection{The quadratic problem}\label{ssec:quadratic}
Since $F(p)=|p|^2+O(|p|^3)$, the rescaled deviations will converge to minimizers of the energy with quadratic density, under the same trace constraint. We call a pair $v=(v^+,v^-)$, locally of class $H^1$ on the two sides of $\Pi$ in an open set $\mathcal V$, a \emph{local minimizer of the quadratic problem} in $\mathcal V$ if $[v]\ge0$ on $\Pi\cap\mathcal V$ and
\[
 \sum_\pm\int w^\pm|\nabla v^\pm|^2\le\sum_\pm\int w^\pm|\nabla z^\pm|^2
\]
for every pair $z$ with $[z]\ge0$ that coincides with $v$ outside a compact subset of $\mathcal V$. To study these minimizers we bring the two components into the upper half-space and take a weighted sum and a difference, as follows. For $t>0$ let $U(x',t)=v(x',t)$, $V(x',t)=v(x',-t)$, and put
\[
 S=w^+U+w^-V,\qquad T=U-V.
\]
The inverse formulas are $U=(S+w^-T)/\Lambda$ and $V=(S-w^+T)/\Lambda$. Substituting them, the energy splits into a part depending only on $S$ and a part depending only on $T$:
\[
 w^+|\nabla U|^2+w^-|\nabla V|^2=
 (|\nabla S|^2+w^+w^-|\nabla T|^2)/\Lambda,
\]
and the same identity holds for the squares of the functions. The constraint reads $T(x',0)=[v](x')\ge0$, so it involves $T$ alone. Therefore $v$ is a local minimizer if and only if $S$ and $T$ minimize their Dirichlet integrals in the upper half-space, $S$ without constraint and $T$ under the constraint of nonnegative trace. Thus $S$ is harmonic with zero normal derivative on $\Pi$, and it extends evenly to a harmonic function. The function $T$ solves the \emph{Signorini problem}: it is harmonic in the upper half-space, its trace on $\Pi$ is nonnegative, and its inward normal derivative $\partial_tT$ is nonpositive on $\Pi$ and vanishes where the trace is positive.

The profiles of Definition~\ref{profile} have $S=0$ and $T=U_{3/2}$, up to the amplitude: indeed $\Phi$ has components $(w^-/\Lambda)U_{3/2}$ and $-(w^+/\Lambda)U_{3/2}(\cdot,-t)$, so $w^+U+w^-V=0$ and $U-V=U_{3/2}$. The classification below shows that they are the only homogeneous minimizers of degree between one and two.

\begin{proposition}\label{class}
A nonzero homogeneous local minimizer of the quadratic problem in all of $\R^n$, of degree $\kappa>1$, has $\kappa=3/2$ or $\kappa\ge2$. In the first case it is a profile with edge through the origin.
\end{proposition}
\begin{proof}
Let us assume that $\kappa\in(1,2)$ and show that $\kappa=3/2$ and that the minimizer is a profile. We treat $S$ and $T$ separately. The even reflection of $S$ is an entire harmonic function, homogeneous of degree $\kappa$. Since a nonzero homogeneous harmonic function on $\R^n$ is a polynomial, and therefore has integer degree, $S=0$.

For $T$, the set of points of $\Pi\setminus\{0\}$ where the trace is positive is a cone, by homogeneity. We distinguish three cases.
\begin{enumerate}
\renewcommand{\labelenumi}{(\roman{enumi})}
\item If the trace of $T$ vanishes on all of $\Pi$, the odd reflection of $T$ is an entire homogeneous harmonic function of degree $\kappa$, and $T=0$ by the same argument.
\item If the trace is positive on $\Pi\setminus\{0\}$, the Signorini conditions give $\partial_tT=0$ there, and the even reflection of $T$ is harmonic in $\R^n\setminus\{0\}$. It has locally finite energy, and a point has zero capacity in dimension $n\ge2$, so it is harmonic in $\R^n$; again $T=0$.
\item In the remaining case the positive set of the trace is neither empty nor all of $\Pi\setminus\{0\}$, and the origin lies on its boundary. The classification of homogeneous solutions of the Signorini problem with degree in $(1,2)$ \cite{ACS,PSU} gives, after a rotation in $\Pi$,
\end{enumerate}
\[
 \kappa=\frac32,\qquad T(x',t)=cU_{3/2}(x'\cdot \boldsymbol e,t),\qquad c>0 .
\]
Since $v$ is nonzero, (iii) must occur. Substituting $S=0$ in the inverse formulas $U=(S+w^-T)/\Lambda$ and $V=(S-w^+T)/\Lambda$ gives the profile with amplitude $c$ and direction $\boldsymbol e$.
\end{proof}

\begin{lemma}\label{compact}
Let $\varphi_j$ be hodograph deviations on a fixed cylinder of definition $Q_{r_0}$, with $\|\nabla\varphi_j\|_{L^\infty(Q_{r_0})}\to0$, and let $\eps_j>0$. Suppose that the pairs $v_j=\varphi_j/\eps_j$ are bounded in $L^2$ on compact subsets of $\overline{Q_{r_0}^\pm}\cap Q_{r_0}$, that is, up to the plane on either side. Then a subsequence of $v_j$ converges strongly in $H^1$ on the smaller half-cylinders $Q_r^\pm$, $r<r_0$, to a local minimizer of the quadratic problem in $Q_{r_0}$.
\end{lemma}
\begin{proof}
The proof has four steps. First we bound $\nabla v_j$ in $L^2$ and extract a weakly convergent subsequence. Then we compare $v_j$ with competitors of the form $v_j+s\chi(z-v_j)$, which gives an upper bound for the energy of $v_j$ in terms of the weak limit $v$ and the competitor $z$. In Step~3 we extend this bound to $z=v$, which gives the strong convergence. In Step~4 we deduce that $v$ is a minimizer.

The quantity that appears in the first variation is
\[
 \boldsymbol b_j=\frac{DF(\nabla\varphi_j)}{2\eps_j}.
\]
Since $DF(p)=2p+O(|p|^2)$, it is close to $\nabla v_j$:
\[
 |\boldsymbol b_j-\nabla v_j|\le C\|\nabla\varphi_j\|_\infty|\nabla v_j|.
\]
Throughout the proof $\chi$ denotes a smooth cutoff with $0\le\chi\le1$ and compact support in $Q_{r_0}$.

\smallskip\noindent\emph{Step 1) An $H^1$ bound and a weak limit.}
The family
\[
 \varphi_{j,s}=(1-s\chi^2)\varphi_j
\]
is admissible for $|s|$ small: its jump is $(1-s\chi^2)[\varphi_j]\ge0$, and $1+\partial_t\varphi_{j,s}$ stays positive because $\partial_t\varphi_{j,s}$ depends continuously on $s$ in $L^\infty$. Since both signs of $s$ are allowed, the derivative of the energy at $s=0$ vanishes. Dividing it by $2\eps_j^2$, we obtain
\[
 \sum_\pm\int w^\pm\chi^2 \boldsymbol b_j^\pm\cdot\nabla v_j^\pm
 =-2\sum_\pm\int w^\pm\chi v_j^\pm \boldsymbol b_j^\pm\cdot\nabla\chi .
\]
By the bound on $\boldsymbol b_j-\nabla v_j$, for large $j$ the left-hand side is at least $\frac12\sum_\pm\int w^\pm\chi^2|\nabla v_j^\pm|^2$, and by Young's inequality the right-hand side is at most $\frac14\sum_\pm\int w^\pm\chi^2|\nabla v_j^\pm|^2+C\sum_\pm\int w^\pm (v_j^\pm)^2|\nabla\chi|^2$. Hence $\nabla v_j$ is bounded in $L^2$ on compact subsets, and after passing to a subsequence
\[
 v_j\rightharpoonup v\ \text{in }H^1,\qquad
 v_j\to v\ \text{in }L^2,\qquad [v]\ge0
\]
on the half-cylinders $Q_r^\pm$, $r<r_0$. The last assertion holds because the traces converge strongly in $L^2$.

\smallskip\noindent\emph{Step 2) Comparison with a competitor.}
Let $z$ be a Lipschitz pair with $[z]\ge0$. For $0\le s\le1$ we set
\[
 \psi_j=\chi(z-v_j),\qquad v_{j,s}=v_j+s\psi_j,\qquad
 \varphi_{j,s}=\eps_jv_{j,s}.
\]
These pairs are admissible for $s>0$ small. On the plane the jump is a convex combination of two nonnegative functions:
\[
 [v_{j,s}]=(1-s\chi)[v_j]+s\chi[z]\ge0 .
\]
Moreover, if we put $m_j=\operatorname*{ess\,inf}(1+\partial_t\varphi_j)>0$ on the support of $\chi$, then for $s\eps_j\|\partial_t\psi_j\|_\infty\le m_j/2$
\[
 1+\partial_t\varphi_{j,s}
 =1+\partial_t\varphi_j+s\eps_j\partial_t\psi_j\ge m_j/2.
\]
Since $\varphi_j$ is a minimizer, $s^{-1}\sum_\pm\int w^\pm\bigl(F(\nabla\varphi_{j,s}^\pm)-F(\nabla\varphi_j^\pm)\bigr)\ge0$ for these $s>0$. We let $s\downarrow0$, divide by $2\eps_j^2$, and expand $\nabla\psi_j=\chi(\nabla z-\nabla v_j)+(z-v_j)\nabla\chi$:
\[
 \sum_\pm\int w^\pm\chi\, \boldsymbol b_j^\pm\cdot\nabla v_j^\pm
 \le\sum_\pm\int w^\pm \boldsymbol b_j^\pm\cdot\bigl(\chi\nabla z^\pm+(z^\pm-v_j^\pm)\nabla\chi\bigr).
\]
We now let $j\to\infty$. Since $\boldsymbol b_j-\nabla v_j\to0$ in $L^2$ on compact subsets, $\boldsymbol b_j$ converges weakly to $\nabla v$, while $(z-v_j)\nabla\chi$ converges strongly. On the left-hand side we replace $\boldsymbol b_j$ with $\nabla v_j$ up to an error that tends to zero. Thus
\begin{equation}\label{compactlimsup}
 \limsup_j\sum_\pm\int w^\pm\chi|\nabla v_j^\pm|^2
 \le \sum_\pm\int w^\pm\nabla v^\pm\cdot\bigl(\chi\nabla z^\pm+(z^\pm-v^\pm)\nabla\chi\bigr).
\end{equation}

\smallskip\noindent\emph{Step 3) Strong convergence.}
We want to take $z=v$ in \eqref{compactlimsup}, but $v$ is only of class $H^1$. Since the right-hand side of \eqref{compactlimsup} is continuous with respect to $z$ in $H^1$, it suffices to approximate every $H^1$ pair with nonnegative jump by Lipschitz pairs with nonnegative jump. We do this in the variables $S,T$ of the quadratic problem, in which the constraint reads $T(x',0)\ge0$. We write $T=T_+-T_-$, with $T_\pm\ge0$ the positive and negative parts; the constraint means that $T_-$ has zero trace on $\Pi$. We extend $S$ and $T_+$ evenly and $T_-$ oddly across $\Pi$; the odd extension is of class $H^1$ because the trace of $T_-$ vanishes. Let $\rho_\delta$ be a nonnegative radial mollifier, and set, on a half-cylinder containing the support of $\chi$,
\[
 S_\delta=\rho_\delta*S^{\mathrm{even}},\qquad
 T_\delta=\rho_\delta*T_+^{\mathrm{even}}-\rho_\delta*T_-^{\mathrm{odd}}.
\]
The convolution of an odd function with a radial mollifier is odd, so it vanishes on $\Pi$, and
$T_\delta(x',0)=(\rho_\delta*T_+^{\mathrm{even}})(x',0)\ge0$. The inverse formulas
\[
 U_\delta=(S_\delta+w^-T_\delta)/\Lambda,\qquad
 V_\delta=(S_\delta-w^+T_\delta)/\Lambda
\]
give smooth functions on the closed upper half-cylinder with $U_\delta-V_\delta=T_\delta$. The pair $z_\delta$ with components $U_\delta(x',t)$ for $t>0$ and $V_\delta(x',-t)$ for $t<0$ has nonnegative jump, and it converges to $v$ in $H^1$ as $\delta\to0$. Therefore \eqref{compactlimsup} holds for $z=v$, and the last term on its right-hand side vanishes. Together with the weak lower semicontinuity of the energy, we obtain
\[
 \limsup_j\sum_\pm\int w^\pm\chi|\nabla v_j^\pm|^2
 \le\sum_\pm\int w^\pm\chi|\nabla v^\pm|^2
 \le\liminf_j\sum_\pm\int w^\pm\chi|\nabla v_j^\pm|^2 .
\]
Thus the weighted norms of $\sqrt{\chi}\nabla v_j$ converge to that of $\sqrt\chi\nabla v$. Together with the weak convergence, this gives strong convergence of $\sqrt{\chi}\nabla v_j$ in $L^2$. Taking $\chi=1$ on $Q_r$ proves the strong convergence on $Q_r^\pm$.

\smallskip\noindent\emph{Step 4) Minimality of the limit.}
Let $z$ be a pair with $[z]\ge0$ that coincides with $v$ outside a compact subset of $Q_{r_0}$. We take $\chi=1$ on a neighbourhood of that set, so that $(z-v)\nabla\chi=0$. By Step~3 the left-hand side of \eqref{compactlimsup} equals $\sum_\pm\int w^\pm\chi|\nabla v^\pm|^2$, and \eqref{compactlimsup} gives $\sum_\pm\int w^\pm\nabla v^\pm\cdot\nabla(z^\pm-v^\pm)\ge0$. Consequently
\[
 \sum_\pm\int w^\pm\bigl(|\nabla z^\pm|^2-|\nabla v^\pm|^2\bigr)
 =2\sum_\pm\int w^\pm\nabla v^\pm\cdot\nabla(z^\pm-v^\pm)+\sum_\pm\int w^\pm|\nabla(z^\pm-v^\pm)|^2\ge0,
\]
which proves minimality for the quadratic problem.
\end{proof}

\begin{corollary}\label{blow}
Let $q\in\G$ satisfy the conditions at a single radius in Proposition~\ref{freq}(b). The limits along subsequences of $\varphi(r\cdot)/h(r)$ as $r\downarrow0$ are nonzero homogeneous minimizers of degree $N(0+)\in\{3/2\}\cup[2,\infty)$. We call such a limit a \emph{blow-up at $q$}.
\end{corollary}
\begin{proof}
The proof has three steps: we show that the rescaled deviations converge to a minimizer $v$ with constant frequency; we deduce that $v$ is homogeneous; and we show that its degree is larger than one, so that Proposition~\ref{class} applies.

\smallskip\noindent\emph{Step 1) Convergence.} Let $r_j\downarrow0$ and put $v_j(x)=\varphi(r_jx)/h(r_j)$. The normalization and a change of variables give
\[
 \sum_\pm\int_{\partial^\pm B_1}w^\pm(v_j^\pm)^2=1,\qquad
 N_{v_j}(s)=N(r_js).
\]
By the height estimate \eqref{Hbound}, the $L^2$ norms of $v_j$ on fixed balls are bounded. We apply Lemma~\ref{compact} to the deviations $\varphi_j=\varphi(r_j\,\cdot)/r_j$ of the rescaled minimizers, with $\eps_j=h(r_j)/r_j$, so that $v_j=\varphi_j/\eps_j$. The gradients $\nabla\varphi_j(x)=\nabla\varphi(r_jx)$ tend to zero uniformly on bounded sets. Strong $H^1$ convergence on larger half-balls and the continuity of the trace map give $\sum_\pm\int_{\partial^\pm B_1}w^\pm(v^\pm)^2=1$ for the limit $v$; in particular $v\ne0$. By the same convergence, $D$ and $H$ for $v_j$ converge to those of $v$ at every radius $s$, and the height estimate keeps the limiting height positive. Hence
\[
 N_v(s)=\lim_{j\to\infty}N(r_js)=N(0+)=:\kappa .
\]
\smallskip\noindent\emph{Step 2) Homogeneity.}
For the quadratic problem $\mathcal P=D$ and $e=f=0$ in Step~1 of the proof of Proposition~\ref{freq}, so \eqref{freqderivation} gives $N_v'/N_v=2(\mathcal X/D-D/H)$. Since $N_v$ is constant and $D/H=\kappa/s$, we obtain
\[
 \sum_\pm\int_{\partial^\pm B_s}w^\pm\left(\partial_r v^\pm-\frac{\kappa}{s}v^\pm\right)^2
 =\mathcal X-\frac{D^2}{H}=0
 \qquad\text{for a.e.\ }s.
\]
Thus $\partial_rv=(\kappa/|x|)v$, that is, $s\mapsto s^{-\kappa}v(s\hat{\boldsymbol x})$ is constant along almost every ray, and $v$ is homogeneous of degree $\kappa$.

\smallskip\noindent\emph{Step 3) The degree is larger than one.}
By (H.2) and since the gradient of the deviation vanishes at the centre, $|\varphi(x)|\le C|x|^{1+\alpha_0}$, so $h(r)\le Cr^{1+\alpha_0}$. We argue by contradiction, and suppose that $\kappa\le1$. Then $N(s)\le1+\alpha_0/2$ for $s$ sufficiently small, and \eqref{Hbound} gives $h(r)\ge c r^{1+\alpha_0/2}$ at small radii, which is incompatible with the upper bound. Thus $\kappa>1$, and Proposition~\ref{class} applies to $v$.
\end{proof}

\subsection{Two local estimates}\label{ssec:local}
We conclude the section with two estimates for the deviation of a minimizer near $\Pi$, which do not use the frequency. Lemma~\ref{holder} bounds the H\"older seminorm of $\varphi$ on balls that may contain branch points. Lemma~\ref{single} bounds $\nabla\varphi$ and its H\"older seminorm on balls whose section with $\Pi$ contains no point of $\G$; there the sheets coincide throughout the section or are separated throughout it. In both lemmas the obstacle may be shifted: we consider minimizers of $\sum_\pm\int w^\pm F(\nabla v^\pm)$ among admissible pairs with $[v]\ge k$ for a constant $k$, which arise after subtracting constants from a deviation. A \emph{constant pair} is a pair $\ell=(\ell^+,\ell^-)$ of constants; it is admissible for the obstacle $k$ if $\ell^+-\ell^-\ge k$.

\begin{lemma}\label{holder}
For every $0<\beta<1$ there is $C_\beta$ such that the following holds if $\|\nabla\varphi\|_\infty$ is sufficiently small. If $\varphi$ is a minimizer on $Q_1$ with $[\varphi]\ge k$, then
\[
 \sum_\pm[\varphi]_{C^{0,\beta}(\overline{B_{1/2}^\pm})}
 \le C_\beta\inf_{\ell^+-\ell^-\ge k}
 \left(\sum_\pm\int_{B_1^\pm}|\varphi-\ell^\pm|^2\right)^{1/2}.
\]
Here $[v]_{C^{0,\beta}(A)}=\sup_{x\ne y\in A}|v(x)-v(y)|/|x-y|^\beta$.
\end{lemma}
\begin{proof}
We use Campanato's characterization of H\"older continuity \cite{Ca}: it suffices to show that the mean square distance of $\varphi$ from admissible constant pairs decays like $\varrho^{2\beta}$ on balls of radius $\varrho$, at every centre and every scale. Let us write
\[
 \mathcal O_k(f,\varrho)=\inf_{\ell^+-\ell^-\ge k}
     \sum_\pm\av_{B_\varrho^\pm}|f^\pm-\ell^\pm|^2 .
\]
We prove that there is a fixed radius $\varrho_0<1/4$ such that $\mathcal O_k(\varphi,\varrho_0)\le\varrho_0^{2\beta}\mathcal O_k(\varphi,1)$; this estimate can then be applied at each smaller scale. The idea is that for the quadratic problem the same quantity decays with the better factor $C\varrho_0^2$, uniformly with respect to the level of the obstacle, and a compactness argument transfers this decay to $\varphi$.

\smallskip\noindent\emph{Step 1) Normalization.}
We subtract an optimal constant pair $\ell$ at radius one and divide by $\eps_*=\mathcal O_k(\varphi,1)^{1/2}$, when $\eps_*>0$; if $\eps_*=0$ there is nothing to prove. The normalized pair $f=(\varphi-\ell)/\eps_*$ satisfies $\mathcal O_{k'}(f,1)=1$, it minimizes the energy with the rescaled density $F_{\eps_*}(p)=F(\eps_*p)/\eps_*^2$, and its jump is at least
\[
 k'=\frac{k-(\ell^+-\ell^-)}{\eps_*}\le0 .
\]

\smallskip\noindent\emph{Step 2) The quadratic problem.}
Let $f$ be a local minimizer of the quadratic problem in $B_1$ with $[f]\ge k'$, $k'\le0$, and $\sum_\pm\int_{B_1^\pm}|f^\pm|^2\le C$. We show that $f$ is Lipschitz on $B_{3/4}$, with a bound independent of $k'$. In the variables $S,T$, the function $T-k'$ solves the Signorini problem. The even extension of $T$ is superharmonic, because $\partial_tT\le0$ on $\Pi$, so its negative part $T_-$ is subharmonic and
\[
 \sup_{B_{3/4}}T_-\le C\|T_-\|_{L^2(B_1)}.
\]
If $k'<-C\|T_-\|_{L^2(B_1)}$, then $T>k'$ on $B'_{3/4}$, the obstacle is inactive there, and $T$ extends harmonically by even reflection. Otherwise $|k'|\le C\|T_-\|_{L^2(B_1)}$, and the Lipschitz estimate for the Signorini problem applied to $T-k'$ \cite{AC,PSU} gives the bound. The even harmonic extension of $S$ is Lipschitz, with a bound in terms of its $L^2$ norm. Hence, with $\ell_{\varrho}^\pm=f^\pm(0)$, which is admissible because $[f](0)\ge k'$,
\[
 \mathcal O_{k'}(f,\varrho)
 \le\sum_\pm\av_{B_\varrho^\pm}|f^\pm-f^\pm(0)|^2
 \le C\varrho^2 .
\]

\smallskip\noindent\emph{Step 3) Compactness.}
We choose $\varrho_0$ so that $2C\varrho_0^2<\varrho_0^{2\beta}$. We argue by contradiction, and suppose that there are minimizers with gradients tending to zero whose normalized pairs $f_j$ satisfy $\mathcal O_{k'_j}(f_j,\varrho_0)>\varrho_0^{2\beta}$. We apply the argument of Lemma~\ref{compact} to $f_j$, with two changes due to the obstacle. First, the variation of Step~1 of that proof is now admissible only for $0\le s\chi^2\le1$, because $(1-s\chi^2)[f_j]\ge k'_j$ requires $1-s\chi^2\le1$ when $k'_j\le0$; the resulting one-sided inequality is the one needed for the $H^1$ bound. Second, the competitors $z$ of Step~2 must satisfy $[z]\ge k'_j$. If $k'_j\to k_\infty$ is finite, a competitor with $[z]\ge k_\infty$ becomes admissible for $k'_j$ after adding $(k'_j-k_\infty)_+$ to its upper component on the support of $\chi$. If $k'_j\to-\infty$, every bounded Lipschitz pair is admissible for $j$ large. In either case we obtain strong $L^2$ convergence on compact subsets to a local minimizer $f$ of the quadratic problem with $[f]\ge k_\infty$, or without constraint. Using the constant pair $f^\pm(0)$, adjusted as above when $k_\infty$ is finite, Step~2 gives
\[
 \limsup_j\mathcal O_{k'_j}(f_j,\varrho_0)
 \le\sum_\pm\av_{B_{\varrho_0}^\pm}|f^\pm-f^\pm(0)|^2
 \le C\varrho_0^2<\varrho_0^{2\beta},
\]
a contradiction.

\smallskip\noindent\emph{Step 4) Iteration.}
At a centre on $\Pi$ we apply the estimate of Step~3 at the radii $\varrho_0^m$, $m\ge1$. At each step the normalization multiplies the gradient by a factor, and the rescaled problem has density $F_{\eps}(p)=F(\eps p)/\eps^2$ for the corresponding $\eps$; the compactness argument applies to these densities, because the smallness assumption concerns the original gradient $\eps\nabla f=\nabla\varphi$. At centres off $\Pi$, on balls that do not meet $\Pi$, the same decay follows from the interior estimate for the uniformly elliptic equation satisfied by $\varphi$. Campanato's characterization then gives the claimed H\"older bound.
\end{proof}

\begin{lemma}\label{single}
Suppose $B_{2r}(x)\cap\Pi$ is disjoint from $\G$. For $0<\beta<1$ and sufficiently small $\|\nabla\varphi\|_\infty$,
\[
 r\|\nabla\varphi\|_{\infty,B_r^\pm}+r^{1+\beta}[\nabla\varphi]_{C^{0,\beta}(B_r^\pm)}
 \le C_\beta\inf_\ell\sup_{B_{2r}}|\varphi-\ell|.
\]
The infimum is over constant pairs $\ell$; the constants $\ell^\pm$ may be chosen separately if the section $B_{2r}(x)\cap\Pi$ lies in the separated set, and must agree if it lies in the contact set. Here the balls in the norms are centred at $x$.
\end{lemma}
\begin{proof}
The relative boundary of the separated set in $\Pi$ consists of branch points, so it lies in $\B\subset\G$. Since the section $B_{2r}(x)\cap\Pi$ is connected and does not meet $\G$, it lies entirely in the contact set or entirely in the separated set. In the first case the deviation solves a transmission problem: its trace is continuous across $\Pi$ and its normal flux is continuous across $\Pi$. In the second case each component solves a Neumann problem on $\Pi$.

The proof has three steps. We first show that the tangential derivatives $\partial_i\varphi$, $i<n$, solve a linear equation, and we estimate them. Then we estimate the normal flux. Finally we recover the normal derivative $\varphi_t$ from the flux and the tangential derivatives. We scale to radius one and write $\eps_0=\inf_\ell\sup_{B_2}|\varphi-\ell|$ for the right-hand side of the lemma.

\smallskip\noindent\emph{Step 1) Tangential derivatives.}
Let $B$ be a ball centred on $\Pi$ with $2B\subset B_2$, let $B'=B\cap\Pi$, and let us set
\[
 \Theta_i^\pm=\partial_i\varphi^\pm,\qquad A^\pm=w^\pm D^2F(\nabla\varphi^\pm),\qquad i<n.
\]
Over a disk of contact the two traces agree, and over a disk of separation the jump is positive. Hence, for a test pair $\zeta$ supported away from $\partial B$, the variations $\varphi+s\zeta$ are admissible for both signs of $s$ if, respectively,
\[
 \zeta^+=\zeta^-\ \text{on }B',\qquad\text{or}\qquad
 \zeta^+,\zeta^-\ \text{arbitrary on }B'.
\]
For such tests the derivative of the energy vanishes. We apply this to $\varphi$ and to its translate by $h\boldsymbol e_i$, $i<n$, which is again a minimizer of the same problem, since the translation preserves $\Pi$ and the type of the disk when the supports are suitably restricted. Subtracting the two identities and dividing by $h$, we obtain, for the difference quotients $\Delta_h^i f(x)=(f(x+h\boldsymbol e_i)-f(x))/h$,
\[
 \sum_\pm\int_{B^\pm} A_h^\pm\nabla\Delta_h^i\varphi^\pm
       \cdot\nabla\zeta^\pm=0,\qquad
 A_h^\pm=w^\pm\int_0^1D^2F\bigl((1-s)\nabla\varphi^\pm(x)
                         +s\nabla\varphi^\pm(x+h\boldsymbol e_i)\bigr)\,ds .
\]
The test $\zeta^\pm=\chi^2\Delta_h^i\varphi^\pm$ is admissible, because in contact the traces of $\Delta_h^i\varphi^\pm$ agree. With uniform ellipticity it gives $\|\chi\nabla\Delta_h^i\varphi\|_2\le C\||\nabla\chi|\,\Delta_h^i\varphi\|_2$. Thus the functions $\Theta_i^\pm$ belong locally to $H^1$ up to $B'$, and the limit equation is
\begin{equation}\label{tangentialweak}
 \sum_\pm\int_{B^\pm} A^\pm\nabla \Theta_i^\pm\cdot\nabla\zeta^\pm=0 .
\end{equation}
In contact, $\Theta_i^+=\Theta_i^-$ on $B'$, so $\Theta_i$ is of class $H^1$ on $B$ and \eqref{tangentialweak} is a divergence-form equation on $B$, with the matrix equal to $A^\pm$ on the two sides. In separation the tests on the two sides are independent, so $(A^\pm\nabla \Theta_i^\pm)\cdot \boldsymbol e_n=0$ weakly on $B'$ for each sign; the even reflection of each component then solves a divergence-form equation on $B$, with the reflected matrix $R_\Pi AR_\Pi$, where $R_\Pi=\operatorname{diag}(1,\ldots,1,-1)$ is the reflection across $\Pi$. In both cases the matrices are close to constants on each half-ball: $\|A^\pm-2w^\pm I\|_\infty\le C\|\nabla\varphi\|_\infty$. Moreover the Caccioppoli inequality for $\varphi-\ell$ (Step~1 of the proof of Lemma~\ref{compact}) gives $\|\Theta_i\|_{L^2}\le C\eps_0$ on smaller balls.

We now estimate the H\"older seminorm of $\Theta_i$, by the same method as in Lemma~\ref{holder}. Let us fix $\beta<\beta_1<1$. For the equation with the constant matrices $2w^\pm I$, the mean square oscillation of a solution on $B_\varrho$ is at most $C\varrho^2$ times that on $B_1$. Indeed, in the contact case the weighted sum and the difference of the reflected components, as in the quadratic problem, have zero Neumann and zero Dirichlet data on $\Pi$, respectively, and extend harmonically; in the separation case each component has zero Neumann data. The compactness argument of Lemma~\ref{holder}, now subtracting a common mean, gives decay by $\varrho_0^{2\beta_1}$ for matrices sufficiently close to $2w^\pm I$ in $L^\infty$. Applying it at centres on $\Pi$ and on interior balls, we obtain $[\Theta_i]_{C^{0,\beta_1}}\le C\eps_0$ on smaller balls. The Caccioppoli inequality applied to $\Theta_i$ minus its mean then gives
\[
 \int_{B_\varrho}|\nabla \Theta_i|^2\le C\eps_0^2 \varrho^{n-2+2\beta_1}.
\]

\smallskip\noindent\emph{Step 2) The normal flux.}
Let $J_n=wF_{p_n}(\nabla\varphi)$ be the normal component of the flux of Section~\ref{sec:fixed}, equal to $J^\pm_n$ on the two sides. In contact, the equation $\operatorname{div}(wDF(\nabla\varphi))=0$ holds in the sense of distributions on the whole ball $B$, because tests with equal traces are allowed. Since $w$ does not depend on the tangential variables, differentiating $J_n$ tangentially and using the equation for its normal derivative, we obtain in the sense of distributions
\[
 \partial_i J_n=(A\nabla \Theta_i)_n,\qquad
 \partial_tJ_n=-\sum_{i<n}(A\nabla \Theta_i)_i .
\]
Hence $J_n$ belongs to $H^1$ across the plane, and its gradient satisfies the same integral bound as $\nabla\Theta_i$. In separation the same calculation holds on each half-ball. By the Poincar\'e inequality and the characterization of H\"older continuity by mean oscillation, $[J_n]_{C^{0,\beta_1}}\le C\eps_0$.

\smallskip\noindent\emph{Step 3) The normal derivative.}
Let $x,y$ belong to the same closed half-ball, and let us write $p'=\nabla'\varphi(x)$ and $q'=\nabla'\varphi(y)$. On the range of small gradients $F_{p_np_n}\ge c>0$, because $D^2F(0)=2I$. By the mean value theorem in the last variable, and since $w$ is the same constant at $x$ and $y$,
\[
 \begin{aligned}
 c|\varphi_t(x)-\varphi_t(y)|
 &\le |F_{p_n}(p',\varphi_t(x))-F_{p_n}(p',\varphi_t(y))|\\
 &\le w^{-1}|J_n(x)-J_n(y)|+C|p'-q'|.
 \end{aligned}
\]
The estimates for $J_n$ and $\Theta_i$ of Steps~1 and~2 now give $[\varphi_t]_{C^{0,\beta_1}}\le C\eps_0$. The $L^2$ bound on the gradient and the H\"older bound also give the bound on the supremum. Finally, a covering by interior balls and by balls centred on $\Pi$ gives the estimate on $B_r(x)$, after restoring the scale.
\end{proof}

\section{Changing the point of observation}\label{sec:centres}
The frequency was defined using the normal at the centre of the ball. Two nearby points need not have parallel normals. We first record the exact relation between the corresponding coordinates. This will allow us to compare frequencies before we have any estimate for the rate at which profiles converge. Then Proposition~\ref{moving} describes the minimizers of $\mathcal C(\delta,\eta)$ when $\delta,\eta\to0$: the points of $\G$ approach the edge $E_0$, the frequency is close to $3/2$ at every point of $\G$ and every small radius, and the rescaled deviations converge to profiles. Finally, Lemma~\ref{regimes} shows where an approximation by a profile predicts contact and separation.

\subsection{Coordinates at two points}\label{ssec:coords}
Let us fix coordinates in which the deviation is $\varphi$, and a point $q\in\G$ with tangential coordinate $q'$. The common tangent plane at $q$ has slope $\theta$, and we write
\[
 \theta=\nabla'\varphi(q',0),\qquad \langle\theta\rangle=(1+|\theta|^2)^{1/2},
 \qquad M_\theta=(I+\theta\theta^T)^{1/2}.
\]
We want to express the deviation $\varphi^{(q)}$ in the coordinates at $q$ through $\varphi$. Let us write
\[
 G(z',t)=\varphi(q'+z',t)-\varphi(q',0)-\theta\cdot z'
\]
for the deviation of the level surfaces from the tangent plane at $q$, measured in the old frame. The point of the level surface $t$ above $q'+z'$ has, relative to $q$, the coordinates $(z',\,\theta\cdot z'+t+G)$. The upward unit normal at $q$ is $(-\theta,1)/\langle\theta\rangle$, so the normal component of this point in the frame at $q$ is $(t+G)/\langle\theta\rangle$. For the tangential component we use the frame obtained by rotating the old one in the plane spanned by the two normals. This rotation maps the tangent vector $(y',\theta\cdot y')$ to $M_\theta y'$, because both vectors have length $|M_\theta y'|$ and the rotation is the identity on the directions orthogonal to $\theta$. Decomposing the point into its normal and tangential parts, we find that its tangential component is $M_\theta z'+\theta(t+G)/\langle\theta\rangle$. Since both charts use the same level coordinate $t=u/\lambda_\pm$, the new tangential coordinate $Y'$ and the new deviation $\varphi^{(q)}$ satisfy
\begin{equation}\label{transport}
 G=(\langle\theta\rangle-1)t+\langle\theta\rangle\varphi^{(q)}(Y',t),\qquad
 Y'=M_\theta z'+\theta t+\theta\varphi^{(q)}(Y',t).
\end{equation}
The exact identities \eqref{transport} hold whenever the level surfaces under comparison lie in both charts. The map $\widehat Y=(Y',t)$ preserves the two half-spaces. We now estimate its distance from the identity, and the difference between $G$ and $\varphi^{(q)}$. On $B_r$ we have $\|M_\theta-I\|\le C|\theta|^2$ and, since $\varphi^{(q)}$ vanishes at the origin and has gradient at most $\delta$, $\sup_{B_{2r}}|\varphi^{(q)}|\le C\delta r$. The second identity in \eqref{transport} then gives $\|\widehat Y-\mathrm{id}\|_\infty\le C|\theta|r$. Moreover, the differential of $Y'\mapsto Y'-\theta\varphi^{(q)}(Y',t)$ is close to the identity when the slopes are small, so $\widehat Y$ and its inverse are Lipschitz with constant at most two on smaller balls. Finally, the first identity gives $G-(\langle\theta\rangle-1)t-\varphi^{(q)}(z',t)=(\langle\theta\rangle-1)\varphi^{(q)}(Y',t)+\bigl(\varphi^{(q)}(Y',t)-\varphi^{(q)}(z',t)\bigr)$. We bound the first term by $C|\theta|^2\sup|\varphi^{(q)}|$ and the second by the H\"older seminorm of $\varphi^{(q)}$, which Lemma~\ref{holder} controls by the mean square of $\varphi^{(q)}$ on a larger ball:
\[
 \begin{aligned}
 \|G-(\langle\theta\rangle-1)t-\varphi^{(q)}\|_{\infty,B_r^\pm}
 &\le C|\theta|^2\|\varphi^{(q)}\|_{\infty,B_{2r}^\pm}
       +C(|\theta|r)^\beta[\varphi^{(q)}]_{C^{0,\beta}(B_{2r}^\pm)}\\
 &\le C_\beta |\theta|^\beta
 \left(\sum_\pm\av_{B_{8r}^\pm} w^\pm|\varphi^{(q)}|^2\right)^{1/2},
 \end{aligned}
\]
where $\av_A v=|A|^{-1}\int_Av$ and the larger ball is assumed available.

\subsection{Flat minimizers}

\begin{proposition}\label{moving}
Suppose $u_j\in\mathcal C(\delta_j,\eta_j)$ with $\delta_j,\eta_j\to0$. On compact subsets of $B'_1$, limit points of $\G(u_j)$ belong to $E_0$. Both $\G(u_j)$ and $\B(u_j)$ converge to $E_0$ in Hausdorff distance on $\overline{B'_{1/2}}$. Uniformly for $q\in\G(u_j)\cap B'_{1/2}$ and $0<r\le1/8$, $N_q(r)=3/2+o(1)$. For any sequence of such centres and radii, $\varphi^{(q)}(r\cdot)/h_q(r)$ converges along a subsequence to a profile centred on its edge, strongly in $H^1$ and uniformly on compact subsets of the closed half-spaces covered by the rescaling. If $r\to0$, every compact subset is covered.

There are numbers $\vartheta_j\downarrow0$ (after taking decreasing upper bounds) for which
\begin{equation}\label{doubling}
 e^{-\vartheta_j}(s/r)^{3/2+\vartheta_j}
 \le h_q(s)/h_q(r)\le e^{\vartheta_j}(s/r)^{3/2-\vartheta_j},
 \qquad 0<s<r\le1/8 .
\end{equation}
If $q,q'\in\G(u_j)\cap B'_{1/2}$ and $|q-q'|\le r\le1/8$, then $a(q',r)\asymp a(q,r)$ with uniform constants. For $r\le1/32$ the slope $\theta_{q'q}$ at $q'$ in the coordinates at $q$ satisfies $|\theta_{q'q}|\le C h_q(4r)/r$.
\end{proposition}
\begin{proof}
We split the proof into four steps. In Step~1 we show that, at a fixed scale, the slope of the tangent plane at a point of $\G(u_j)$ is of the order of $\eps_j=\|\varphi_j\|_{L^\infty(Q_1)}$, and that the points of $\G(u_j)$ approach $E_0$; the argument rests on a lower bound for the frequency that is uniform in the centre. Step~2 proves the reverse Hausdorff inclusion. Step~3 proves that the frequency is close to $3/2$ at all small radii, which gives \eqref{doubling} and the convergence of the rescalings. Step~4 compares two centres.

\smallskip\noindent\emph{Step 1) Slopes at a fixed scale, and location of $\G(u_j)$.}
We first record a lower bound for the frequency, uniform in the centre. By (H.2) and the smallness of the gradient,
\[
 \omega_{q_j}(s)\le C\min(s^{\alpha_0},\delta_j),
 \qquad \sigma_{q_j}(1/4)\longrightarrow0.
\]
Hence, at any radius where $N_{q_j}$ is bounded, Proposition~\ref{freq}(b) applies and gives a finite limiting frequency $N_{q_j}(0+)$. Corollary~\ref{blow} gives $N_{q_j}(0+)\ge3/2$, and the lower estimate in \eqref{Nbound} gives $N_{q_j}\ge3/2-o(1)$ at that radius. In all cases, $N_{q_j}(r)\ge3/2-o(1)$ uniformly for $r\le1/4$.

Let $q_j\in\G(u_j)$ converge to a point $p$ in the interior, and let $\theta_j$ be the slope at $q_j$ in the original coordinates. The point $p$ cannot lie on the separated side of $P_0$: there the normalized gap $[\varphi_j]/\eps_j$ converges uniformly to $c_0[P_0]>0$, whereas $[\varphi_j](q_j)=0$. We claim that $|\theta_j|\le C\eps_j$. We argue by contradiction, and suppose that $|\theta_j|/\eps_j\to\infty$ along a subsequence. Let $\boldsymbol e_\theta=\lim_j\theta_j/|\theta_j|$ along a further subsequence. We invert \eqref{transport} on a fixed interior ball and divide the first identity by $|\theta_j|$. Since $G_j/|\theta_j|=-\theta_j\cdot z'/|\theta_j|+O(\eps_j/|\theta_j|)$ and $(\langle\theta_j\rangle-1)/|\theta_j|\to0$, we obtain the uniform limit
\[
 \frac{\varphi_j^{(q_j)}(x',t)}{|\theta_j|}
 \longrightarrow -\boldsymbol e_\theta\cdot x'.
\]
Lemma~\ref{compact} gives strong $H^1$ convergence on smaller balls, so the frequencies at a fixed inner radius converge to the frequency of the linear function $-\boldsymbol e_\theta\cdot x'$, which is $1$. This contradicts $N_{q_j}\ge3/2-o(1)$, and proves the claim. Thus, along a subsequence, $\theta_j/\eps_j\to\theta_*$, and in the coordinates at $q_j$ the normalized deviations converge to
\[
 c_0\bigl(P_0(p+\cdot)-P_0(p)\bigr)-\theta_*\cdot x'.
\]
The convergence is uniform on each closed side by \eqref{transport}, and strong locally in $H^1$. We now show that $p\in E_0$ and $\theta_*=0$. If $p$ lies in the interior of the contact side, the one-sided normal derivatives of $P_0$ at $p$ are nonzero, so the displayed limit has a nonzero piecewise linear leading term at the origin, and its frequency tends to one as the radius decreases. Fixing a radius at which this frequency is less than $3/2$ and using the convergence of frequencies, we contradict the lower bound above. The separated side and the interior of the contact side have now both been excluded, so $p\in E_0$. At such a point the translated profile has order $3/2$. If $\theta_*\ne0$, the sum with $-\theta_*\cdot x'$ would have a nonzero leading term of degree one, and the same argument gives a contradiction. Hence $\theta_*=0$, and the limit is $c_0P_0$, because translation along the edge leaves the profile unchanged. In particular, limit points of $\G(u_j)$ in compact subsets of $B'_1$ belong to $E_0$.

\smallskip\noindent\emph{Step 2) The reverse Hausdorff inclusion.}
We argue by contradiction, and suppose that, along a subsequence, a disk about an interior point of $E_0$ contains no branch point of $u_j$. The relative boundary of the separated set consists of branch points, so, after passing to a further subsequence, the disk is either entirely in contact or entirely separated. In contact the normalized jump vanishes on the disk, whereas the limiting profile has jump $c_0(x_{n-1})_+^{3/2}$, which is positive on part of the disk. In separation, the variations with $\zeta^-=0$ are admissible for both signs, so the first variation gives the Neumann condition $J^+_n=0$ on the disk; passing to the quadratic limit we obtain $\partial_tP_0^+=0$ on the disk. But
\[
 \partial_t P_0^+(x',0)=-\frac{3w^-}{2\Lambda}(-x_{n-1})_+^{1/2},
\]
which is nonzero on the part of the disk where $x_{n-1}<0$. Both conclusions contradict the explicit profile, since the disk meets both sides of $E_0$. Together with Step~1, this gives the two Hausdorff inclusions on the smaller ball, also at its boundary by approximation along the edge from its interior.

\smallskip\noindent\emph{Step 3) Frequency at all radii, and convergence of the rescalings.}
At a fixed interior radius, in particular at $1/8$ for centres in $B'_{1/2}$, the convergence to the profile proved in Step~1 gives $N_q(1/8)\to3/2$. The conditions of Proposition~\ref{freq}(b) hold at this radius, and \eqref{Nbound} gives $N_q(r)\le3/2+o(1)$ for $r\le1/8$. Together with the lower bound of Step~1, $N_q(r)=3/2+o(1)$ uniformly. Integrating \eqref{Hbound} with this bound on $N$ proves \eqref{doubling}. If the selected radii tend to zero, we rescale; \eqref{doubling} gives local $L^2$ bounds, Lemmas~\ref{compact} and \ref{holder} give compactness, and Proposition~\ref{class} identifies the limit, which is homogeneous of degree $3/2$ by Corollary~\ref{blow}. Radii with a positive limit are covered by the fixed-radius convergence of Step~1.

\smallskip\noindent\emph{Step 4) Comparison of two centres.}
We prove the last two assertions along sequences $q_j,q'_j$ and $r_j$; after passing to a subsequence, either $r_j\to0$ or $r_j$ stays in a compact subinterval of $(0,1/8]$. Suppose first that $r_j\to0$. We rescale at $q_j$ by $4r_j$, dividing lengths and heights by $4r_j$. By Step~3, the new deviation divided by its supremum on $Q_1$ converges to a normalized profile, and by \eqref{doubling} and Lemma~\ref{holder} its supremum before normalization is at most $Ch_{q_j}(4r_j)/r_j$. The rescaled point $q'_j$ lies in $B'_{1/4}$, so the slope bound of Step~1 applies to the rescaled sequence and gives $|\theta_{q'_jq_j}|\le Ch_{q_j}(4r_j)/r_j$. The identities \eqref{transport} now give
\[
 h_{q'}(r)\le C\sup_{B_{5r}(q)}|\varphi^{(q)}|+C|\theta_{q'q}|r
 \le C h_q(10r)\le C' h_q(r)
\]
for sufficiently small radii, where the last inequality follows from \eqref{doubling}. Interchanging the points gives the reverse bound. If instead the radii stay in a compact interval, the fixed-radius convergence of Step~1 gives $h_q(r)\asymp\eps_j$, and the slopes in the original frame are $O(\eps_j)$. This proves the comparability of the amplitudes for $r\le1/8$ and the slope estimate for $r\le1/32$. Since the sequences of centres and radii were arbitrary, all the assertions hold uniformly.
\end{proof}

We will also need to know where a given approximation predicts contact. Mere uniform convergence gives this information at a fixed positive distance from the edge. The next estimate gives the distance in terms of the approximation error.

\begin{lemma}\label{regimes}
Let $\varphi$ be centred at a point of $\G$, with sufficiently small gradient on $Q_2$. We put $\eps=\|\varphi\|_{L^\infty(Q_1)}>0$. Suppose
$m=\ell+\eps P_{c,\boldsymbol e,p}$, where $\ell$ consists of one affine function on each half-space, $C_1^{-1}\le c\le C_1$, and the edge $E$ meets $B'_{1/4}$. If
\[
 \|\varphi-m\|_{L^\infty(B_1)}\le\eps\tau,\qquad
 \max_\pm|\nabla\ell^\pm|+\sup_{B'_1}|[\ell]|\le\eps\tau
\]
with $\tau$ sufficiently small, then $\G\cap B'_{1/2}$ is within distance $C\tau^{2/3}$ of $E$. Outside this same strip in $B'_{1/4}$ the solution is separated on the positive side of $E$ and in contact on the negative side.
\end{lemma}
\begin{proof}
We prove three facts: contact points on the positive side of $E$ are close to $E$; points of $\G$ on the negative side are close to $E$; and separated points on the negative side are close to $E$. Together they give both assertions. Let $\rho$ denote the distance to $E$.

\smallskip\noindent\emph{Step 1) The positive side.} On the positive side the profile has trace jump $c\rho^{3/2}$. The approximation and the bound on $[\ell]$ give
\[
 [\varphi]\ge [m]-2\eps\tau
             \ge \eps(c\rho^{3/2}-3\tau).
\]
Thus every contact point on this side satisfies $\rho\le(3\tau/c)^{2/3}$.

On the negative side $[P_{c,\boldsymbol e,p}]=0$, so the jump gives no information, and we use the normal derivatives instead. On $\Pi$ at signed distance $-\rho$ from $E$ they are
\[
 \partial_t P_{c,\boldsymbol e,p}^+=-\frac{3w^-c}{2\Lambda}\sqrt\rho,\qquad
 \partial_t P_{c,\boldsymbol e,p}^-=-\frac{3w^+c}{2\Lambda}\sqrt\rho .
\]

\smallskip\noindent\emph{Step 2) Points of $\G$ on the negative side.}
We argue by contradiction, and suppose that along a sequence there are points $z_j\in\G$ on the negative side at distances $\rho_j$ from the edges of the profiles, with $\tau_j/\rho_j^{3/2}\to0$ and with the original smallness parameters tending to zero. We translate to $z_j$ and measure lengths in units of $\rho_j/4$. The approximation in the new variables satisfies
\[
 \left|
 \frac{\varphi_j(z_j+\rho_j x/4)-\varphi_j(z_j)}{\eps_j \rho_j^{3/2}}
 -
 \frac{m_j(z_j+\rho_j x/4)-m_j(z_j)}{\eps_j \rho_j^{3/2}}
 \right|\le 2\frac{\tau_j}{\rho_j^{3/2}}
\]
on an inner ball, with the values at $z_j$ interpreted separately on each side. The normalized affine variation is bounded by $C\tau_j/\rho_j^{1/2}$ and tends to zero. Therefore the rescaled deviations converge to a nonzero multiple of
\[
 \Phi(-1+x'\cdot \boldsymbol e/4,t/4)-\Phi(-1,0).
\]
Its normal derivatives at the origin are nonzero, by the formula above, and the corresponding scale for the physical gradient is $\eps_j\rho_j^{1/2}$. Let $\theta_j$ be the slope at $z_j$ in the old frame. We distinguish two cases, as in Step~1 of the proof of Proposition~\ref{moving}. If $|\theta_j|/(\eps_j\rho_j^{1/2})\to\infty$, the normalization by $|\theta_j|$ in the new frame yields a nonzero tangential linear function. If the ratios are bounded, \eqref{transport} shows that in the new frame the limiting profile changes only by a tangential linear summand, up to a constant normalization; its Taylor expansion at the origin has a nonzero linear term, because the normal derivatives do not vanish. In either case Lemma~\ref{compact} gives convergence of the frequencies at fixed inner radii, and the frequency of the limit tends to one as the radius decreases. Fixing a radius at which this frequency is less than $3/2$ contradicts the lower bound from Proposition~\ref{freq} and Corollary~\ref{blow}. This proves that points of $\G$ on the negative side are within distance $C\tau^{2/3}$ of $E$.

\smallskip\noindent\emph{Step 3) Separated points on the negative side.}
Suppose that a separated point lies on the negative side at distance $\rho$ from $E$. If the boundary of its separated component meets the disk $B'_{\rho/4}$ about the point, that boundary consists of branch points at distance comparable to $\rho$ from $E$, and Step~2 applies. Otherwise we set $r=\rho/16$ and derive a contradiction when $\tau\le c'\rho^{3/2}$ for a small constant $c'$. On the compact support of a test $\zeta$ over $B'_{4r}$ the jump has a positive minimum on the plane. Thus $\varphi_s^+=\varphi^++s\zeta$ and $\varphi_s^-=\varphi^-$ satisfy $[\varphi_s]=[\varphi]+s\zeta\ge0$ for either sign of $s$ sufficiently small, and the bound $1+\partial_t\varphi_s^+>0$ also persists. The first variation gives $\int_{B^+}DF(\nabla\varphi^+)\cdot\nabla\zeta=0$, that is, $\int_{B^+}2\nabla\varphi^+\cdot\nabla\zeta=-\int_{B^+}DK(\nabla\varphi^+)\cdot\nabla\zeta$, with $K$ as in the proof of Proposition~\ref{freq}. We take $\zeta=\chi$, a smooth cutoff, even in $t$, supported in $B_{2r}$ and equal to one on $B_r$; evenness gives $\partial_t\chi=0$ on $\Pi$. Since $m^+$ is harmonic, Green's formula and this identity give
\[
 \int_\Pi\partial_t m^+\chi
 =\int_{B_{2r}^+}(m^+-\varphi^+)\Delta\chi
 +\tfrac12\int_{B_{2r}^+}DK(\nabla\varphi^+)\cdot\nabla\chi.
\]
We estimate the three terms. By the formula for $\partial_tP^+$ and the bound on $\nabla\ell$, the left side has magnitude at least $c\eps\rho^{1/2}r^{n-1}$ when $c'$ is small. The first term on the right is at most $C\eps\tau r^{n-2}$. Since $|DK(p)|\le C|p|^2$, the Caccioppoli inequality on the separated sheet bounds the second term by $Cr^{n-3}(\osc_{B_{4r}^+}\varphi)^2$, and this oscillation is at most $C\eps(\rho^{1/2}r+\tau)$. Dividing by $\eps r^{n-1}$ we obtain $c\rho^{1/2}\le C\tau/\rho+C\eps(\rho+\tau^2/\rho^2)$, which is impossible for $c'$ small and $\eps$ small, the latter following from the smallness of the gradient. This proves both assertions.
\end{proof}

\section{Approximation by profiles}\label{sec:profiles}
This section contains three estimates for comparison pairs, which are used in the proof of Theorem~\ref{geometry} and in the proof of the decay of the excess. Lemma~\ref{parameters} shows that two comparison pairs that are close in the H\"older seminorm have close parameters. Lemma~\ref{locate} shows that a comparison pair with small relative error has its edge near the centre, an amplitude comparable to $a(q,r)$ and small affine terms. Lemma~\ref{moveerror} estimates how the error of the best comparison pair changes when the centre of the coordinates is moved.

We first explain why the excess $\mathcal E(q,r)$ is defined using the normal at $q$. We consider coordinates in which the graph has slope $\theta$ at that point. The gradient of the deviation is $p=(\theta,\langle\theta\rangle-1)$, where $\langle\theta\rangle=\sqrt{1+|\theta|^2}$ as in Section~\ref{sec:centres}. The quadratic part there has matrix
\[
 \tfrac12D^2F(p)=
 \begin{pmatrix}\langle\theta\rangle^{-1}I&-\langle\theta\rangle^{-2}\theta\\-\langle\theta\rangle^{-2}\theta^T&\langle\theta\rangle^{-1}\end{pmatrix}.
\]
A mixed derivative of a profile directed along $\boldsymbol e$ consequently enters with coefficient proportional to $\theta\cdot \boldsymbol e$. This term has the same scaling as its other second derivatives, however small the observation radius. In the coordinates at $q$ the slope vanishes, and this term is absent.

\begin{lemma}\label{parameters}
Suppose $m_i=\ell_i+P_{c_i,\boldsymbol e_i,p_i}$ have edges $E_i$ meeting $B'_{s/2}(y)$ and $|m_1-m_2|_{\gamma,B_s(y)}\le\tau c_1s^{3/2-\gamma}$. For sufficiently small $\tau$,
\[
 |c_2/c_1-1|+|\boldsymbol e_2-\boldsymbol e_1|+s^{-1}|p_2-p_1|
 +(c_1s^{1/2})^{-1}\max_\pm|\nabla(\ell_2^\pm-\ell_1^\pm)|\le C\tau,
\]
where $p_i$ is the orthogonal projection of $y$ on $E_i$. The Hausdorff distance of the two edges in this ball is at most $C\tau s$.
\end{lemma}
\begin{proof}
We translate by $y$, rescale lengths by $s$ and divide values by $c_1s^{3/2}$; in the normalized setting $y=0$ and $s=c_1=1$. The proof has two steps. First we show by compactness that the normalized parameters are close when $\tau$ is small. Then we use the differential of the parametrization, which is injective, to obtain a bound proportional to $\tau$.

\smallskip\noindent\emph{Step 1) Closeness of the parameters.}
The affine parts $\ell_i$ are not controlled a priori. We therefore first compare the profiles in the quotient seminorm $\inf_{\ell\ \mathrm{affine}}|\cdot-\ell|_{\gamma,B_1}$, and recover the slopes of the affine parts at the end of this step. If $P$ has unit amplitude and its edge meets $\overline{B'_{1/2}}$, compactness of the offset and direction parameters gives
\[
 c_\flat\le \inf_{\ell\ \mathrm{affine}}|P-\ell|_{\gamma,B_1}\le C_\flat
\]
for constants $c_\flat>0$ and $C_\flat<\infty$. The lower bound holds because no member of this compact family is affine. The triangle inequality in the quotient therefore bounds $c_2$ above and, for small $\tau$, away from zero. We now argue by contradiction, and suppose that the parameters stay separated along a sequence with $\tau\to0$. The profile parameters then have convergent subsequences, and the difference of the affine slopes is bounded by the triangle inequality and the bounded profile seminorms. Passing to the limit gives two profiles whose difference is affine on each side.

Their edges must coincide because the second derivatives of each profile are unbounded at its edge. With $z$ denoting the signed distance to the common edge, as in Definition~\ref{profile}, the second derivative of the trace jump in the direction normal to the edge is, for $z>0$,
\[
 \frac{d^2}{dz^2}\bigl(c\,z_+^{3/2}\bigr)
 =\frac{3c}{4}z^{-1/2},
\]
while it vanishes for $z<0$. Equality modulo affine functions thus fixes the orientation and the amplitude. The affine slopes also agree in the limit, contradicting the assumed separation of parameters.

\smallskip\noindent\emph{Step 2) A linear bound.}
We parametrize the normalized comparison pairs near a given one by a vector $\vartheta$ of local parameters (amplitude, signed offset of the edge, $n-2$ orientation parameters, and the slopes of the affine parts), and we write $m(\vartheta)$ for the corresponding pair, omitting additive constants. In coordinates where the edge is $E_0$, the derivatives with respect to amplitude, signed offset and orientation parameters correspond, in the variable $T$ of Section~\ref{sec:order}, to
\[
 U_{3/2},\qquad U_{1/2},\qquad x_iU_{1/2}\quad(1\le i\le n-2),
\]
with $S=0$. These functions and the independent affine slopes are linearly independent modulo constants, by their degrees and their dependence along the edge. Hence the differential $D_\vartheta m(\vartheta)$ is injective, and $|D_\vartheta m(\vartheta)[\dot\vartheta]|_{\gamma,B_1}\ge c|\dot\vartheta|$ uniformly on the compact normalized parameter set. To compare $m(\vartheta+\dot\vartheta)-m(\vartheta)$ with its linear part, we use that $D_\vartheta m$ is $1/2$-H\"older in $\vartheta$: since $U_{1/2}$ is $1/2$-H\"older, uniformly in the parameter neighbourhood,
\[
 \|D_\vartheta m(\vartheta+\dot\vartheta)-D_\vartheta m(\vartheta)\|_\infty\le C|\dot\vartheta|^{1/2},
 \qquad [D_\vartheta m(\vartheta+\dot\vartheta)-D_\vartheta m(\vartheta)]_{1/2}\le C.
\]
Interpolating between these two bounds gives the bound $C|\dot\vartheta|^{1/2-\gamma}$ in the $\gamma$ seminorm. We write $m(\vartheta+\dot\vartheta)-m(\vartheta)-D_\vartheta m(\vartheta)[\dot\vartheta]$ as the average, over the segment from $\vartheta$ to $\vartheta+\dot\vartheta$, of $\bigl(D_\vartheta m(\cdot)-D_\vartheta m(\vartheta)\bigr)[\dot\vartheta]$, and obtain
\begin{equation}\label{profiletaylor}
 |m(\vartheta+\dot\vartheta)-m(\vartheta)-D_\vartheta m(\vartheta)[\dot\vartheta]|_{\gamma,B_1}
 \le C|\dot\vartheta|^{3/2-\gamma}.
\end{equation}
Since $\gamma<1/2$, the exponent $3/2-\gamma$ is larger than one, and \eqref{profiletaylor} together with the lower bound for the differential bounds the difference of the pairs below by $c|\dot\vartheta|/2$ for small $\dot\vartheta$. By Step~1 the parameter difference is small, so this gives $|\dot\vartheta|\le C\tau$. This controls the displacement and rotation of the edge, hence its Hausdorff distance on the unit ball. This argument also shows that the difference of two nearby normalized profiles divided by the size of their parameter difference is bounded in $C^{0,1/2}$ on every fixed ball.
\end{proof}

\begin{lemma}[Location and amplitude of an approximating profile]\label{locate}
We fix $K\ge1$. Let $u\in\mathcal C(\delta,\eta)$ as in Definition~\ref{flat}: at the original centre, $\delta$ bounds $\|\nabla\varphi\|_{L^\infty(Q_2)}$ and $\eta$ bounds the $L^\infty(Q_1)$ distance of $\varphi/\|\varphi\|_{L^\infty(Q_1)}$ from $c_0P_0$ after rotation. We choose $q\in\G\cap B'_{1/2}$ and $0<r\le1/16$, and use the coordinates centred at $q$. Let $m=\ell+P_{c,\boldsymbol e,p}$, where $\ell^+$ and $\ell^-$ are affine. We choose their constants so that $m^\pm(0)=\varphi^{(q)}(0^\pm)$. Suppose that at this centre and radius the relative error of $m$ satisfies
\begin{equation}\label{loc:error}
 \frac{r^{\gamma-3/2}}{a(q,r)}\,|\varphi^{(q)}-m|_{\gamma,B_r}\le\tau,
 \qquad a(q,r)=\frac{h_q(r)}{r^{3/2}},
\end{equation}
where the seminorm is the sum of the two one-sided H\"older seminorms in Definition~\ref{excess}.

If $\delta,\eta,\tau$ are sufficiently small, the plane $E=\{x'\in\Pi:(x'-p)\cdot \boldsymbol e=0\}$ meets $B'_{r/K}$ and $C^{-1}a(q,r)\le c\le Ca(q,r)$. Moreover,
\begin{equation}\label{loc:aff}
 \frac{\max_\pm|\nabla\ell^\pm|}{a(q,r)r^{1/2}}
 +\frac{\sup_{B'_r}|\ell^+(x',0)-\ell^-(x',0)|}{a(q,r)r^{3/2}}
 \longrightarrow 0\qquad\text{as }\delta+\eta+\tau\to0,
\end{equation}
uniformly in $q,r,m$. If the left side of \eqref{loc:aff} is at most $L\tau$ for a fixed $L$, then $\dist(0,E)\le C_L\tau^{2/3}r$.
\end{lemma}
\begin{proof}
The proof has two parts. We first prove the qualitative assertions on location, amplitude and affine terms by contradiction and compactness; the main point is that the rescaled edges approach the origin. Then we deduce the quantitative bound on the offset from Lemma~\ref{regimes}.

\smallskip\noindent\emph{Step 1) Normalization and limit.} We argue by contradiction. If one of the assertions fails, there are minimizers $u_j\in\mathcal C(\delta_j,\eta_j)$, points $q_j\in\G(u_j)\cap B'_{1/2}$, radii $0<r_j\le1/16$, and pairs $m_j=\ell_j+P_{c_j,\boldsymbol e_j,p_j}$ satisfying \eqref{loc:error} with $\tau=\tau_j$, such that $\delta_j+\eta_j+\tau_j\to0$ and the asserted conclusion fails along the sequence. The radii need not tend to zero. We set $h_j=h_{q_j}(r_j)$ and
\[
 v_j(x)=\frac{\varphi^{(q_j)}(r_jx)}{h_j},\qquad
 \bar m_j(x)=\frac{m_j(r_jx)}{h_j},\qquad
 \bar\ell_j(x)=\frac{\ell_j(r_jx)}{h_j}.
\]
Since $h_j=a(q_j,r_j)r_j^{3/2}$, \eqref{loc:error} reads $|v_j-\bar m_j|_{\gamma,B_1}\le\tau_j$. The constants were chosen so that $(v_j-\bar m_j)(0^\pm)=0$. Hence
\begin{equation}\label{loc:uniform}
 |v_j(x)-\bar m_j(x)|\le\tau_j|x|^\gamma\qquad(x\in\overline{B_1^\pm}).
\end{equation}
By Proposition~\ref{moving}, a subsequence of $v_j$ converges locally uniformly on the two closed sides to $P_*=P_{c_*,\boldsymbol e_*,0}$ with $c_*>0$. Formula~\eqref{loc:uniform} gives the same limit for $\bar m_j$, including both traces on $\Pi$.

\smallskip\noindent\emph{Step 2) The rescaled edges approach the origin.}
We argue by contradiction, and suppose that a fixed disk $B'_\varrho$, $0<\varrho<1/2$, misses the planes $E_j/r_j$ along a subsequence. On $B'_\varrho$ the argument $(r_j x'-p_j)\cdot \boldsymbol e_j$ then has one sign, and after passing to a further subsequence this sign is the same for all $j$.

If the sign is negative, the two traces of the profile agree on $B'_\varrho$. Thus the trace difference of $\bar m_j$ on $B'_\varrho$ is the affine function $\bar\ell_j^+-\bar\ell_j^-$, and uniform convergence would make the limiting trace difference affine on $B'_\varrho$. But by Definition~\ref{profile} it is $c_*(x'\cdot \boldsymbol e_*)_+^{3/2}$, and $B'_\varrho$ contains points on both sides of $x'\cdot \boldsymbol e_*=0$.

If the sign is positive, the upper profile has zero $t$-derivative on $B'_\varrho$, so $\partial_t \bar m_j^+=\partial_t\bar\ell_j^+$ is constant there. To pass this condition to the limit we use harmonicity. For any smooth test $\zeta$ supported in $B_\varrho$ and even in $t$, Green's formula gives
\[
 \int_{B_\varrho^+} \bar m_j^+\,\Delta\zeta
   =(\partial_t \bar\ell_j^+)\int_{B'_\varrho}\zeta .
\]
Choosing first a test with $\int_{B'_\varrho}\zeta=1$ shows that the constants $\partial_t\bar\ell_j^+$ converge. Taking any such even test then shows that $\partial_t P_*^+$ is constant on $B'_\varrho$ in the weak sense. Yet the explicit formula in Definition~\ref{profile} gives
\[
 \partial_t P_*^+(x',0)=-\frac{3w^- c_*}{2\Lambda}(-x'\cdot \boldsymbol e_*)_+^{1/2}.
\]
This excludes the positive sign as well. We have proved $\dist(0,E_j)/r_j\to0$, which implies the claimed intersection with $B'_{r_j/K}$ for each fixed $K$.

\smallskip\noindent\emph{Step 3) Amplitude and affine terms.}
We now apply Lemma~\ref{parameters} to $P_*$ and $\bar m_j$ on $B_{1/2}$; both profile edges meet $B'_{1/4}$ for large $j$. To check its error hypothesis, we choose $\gamma<\beta<1$. Lemma~\ref{holder} and the height bound in Proposition~\ref{moving} give a uniform $C^{0,\beta}$ bound for $v_j$ on each closed half of $B_{1/2}$. Interpolation with uniform convergence gives $|v_j-P_*|_{\gamma,B_{1/2}}\to0$. Together with $|\bar m_j-v_j|_{\gamma,B_1}\le\tau_j$, this gives the required seminorm convergence. Lemma~\ref{parameters} now yields
\[
 \frac{c_j}{a(q_j,r_j)}\longrightarrow c_*,
 \qquad \max_\pm |\nabla \bar\ell_j^\pm|\longrightarrow0 .
\]
The normalization $h_j$ fixes the weighted spherical norm of $P_*$ at one, so $c_*$ is independent of its direction. Moreover $\bar m_j(0^\pm)=0$, and the profile part of $\bar m_j$ at zero is bounded by $C(c_j/a(q_j,r_j))(\dist(0,E_j)/r_j)^{3/2}$. Therefore $\bar\ell_j^\pm(0)\to0$. Together with the slope bound, this gives \eqref{loc:aff} and contradicts the choice of the sequence.

\smallskip\noindent\emph{Step 4) The quantitative bound on the offset.}
We rescale by $r$, so as to apply Lemma~\ref{regimes} on the unit ball. Let
\[
 \widetilde\varphi(x)=\frac{\varphi^{(q)}(rx)}r,\qquad
 \widetilde m(x)=\frac{m(rx)}r,\qquad
 \widetilde\eps=\|\widetilde\varphi\|_{L^\infty(Q_1)}\asymp h_q(r)/r.
\]
Matching at zero and the error bound \eqref{loc:error} give
\[
 \|\widetilde\varphi-\widetilde m\|_{L^\infty(B_1)}
 \le \tau h_q(r)/r .
\]
The assumed bound $L\tau$ in \eqref{loc:aff} gives, with $\widetilde\ell(x)=\ell(rx)/r$,
\[
 \max_\pm|\nabla\widetilde\ell^\pm|
  +\sup_{B'_1}|[\widetilde\ell]|\le L\tau h_q(r)/r.
\]
The first part of the proof with $K=4$ puts $E/r$ in the range of Lemma~\ref{regimes}, and the amplitude of the profile after division by $\widetilde\eps$ is bounded above and below. As $0$ corresponds to a point of $\G$, that lemma gives $\dist(0,E)/r\le C_L\tau^{2/3}$.
\end{proof}

\begin{lemma}\label{moveerror}
Let $q,q'\in\G\cap B'_{1/2}$ with $|q-q'|\le r\le1/32$, and $0<s\le r$. In coordinates centred tangentially at $q'$ but oriented at $q$,
\[
 \inf_{m\in\M}|\varphi^{(q)}(q'+\cdot)-m|_{\gamma,B_s}
 \le C\inf_{m'\in\M}|\varphi^{(q')}-m'|_{\gamma,B_{2s}}
       +C|\theta_{q'q}|a(q',2s)s^{3/2-\gamma}.
\]
For small excess a comparison pair on the left can be chosen with the same edge coordinates as $m'$ and amplitude $\langle\theta_{q'q}\rangle c_{m'}$.
\end{lemma}
\begin{proof}
We transport a nearly optimal comparison pair $m'$ in the coordinates at $q'$ to the coordinates at $q$ by means of \eqref{transport}, with $\theta=\theta_{q'q}$, and estimate the resulting error. A rotation moves each level surface horizontally as well as vertically; the horizontal displacement is small enough to be estimated directly on the profile. We split the map of \eqref{transport} into its linear part and a correction:
\[
 \widehat Y=\widehat Y_0+\widehat Y_1,\qquad
 \widehat Y_0(z',t)=(M_\theta z'+\theta t,t),\qquad
 \widehat Y_1=\bigl(\theta\varphi^{(q')}\circ\widehat Y,0\bigr).
\]
Lemma~\ref{holder} and \eqref{doubling} give
\[
 \|\widehat Y_1\|_\infty+s^\gamma[\widehat Y_1]_{C^{0,\gamma}}\le C|\theta|a(q',2s)s^{3/2}.
\]
If $m'=\ell'+P'$ is nearly optimal with small relative error, we write $a_s=a(q',2s)$. Lemma~\ref{locate} gives $c_{m'}\le Ca_s$, edge distance $O(s)$ and $|\nabla\ell'|\le Ca_s s^{1/2}$. We use the affine part
$\varphi^{(q)}(q')+\theta\cdot z'+(\langle\theta\rangle-1)t+\langle\theta\rangle\,\ell'\circ\widehat Y_0$
and the profile $\langle\theta\rangle P'$ in the first coordinates. By \eqref{transport}, the new error, divided by $\langle\theta\rangle$, is the sum of the four terms
\[
 (\varphi^{(q')}-m')\circ\widehat Y,\quad
 \nabla\ell'\cdot\widehat Y_1,\quad P'\circ(\widehat Y_0+\widehat Y_1)-P'\circ\widehat Y_0,\quad P'\circ\widehat Y_0-P'.
\]
We estimate them in turn. Let $\mathcal D=|\varphi^{(q')}-m'|_{\gamma,B_{2s}}$. Since $\widehat Y(B_s)\subset B_{2s}$ and $\operatorname{Lip}\widehat Y\le2$, the first error has seminorm at most $2^\gamma\mathcal D$. The affine error satisfies
\[
 |\nabla\ell'\cdot\widehat Y_1|_{\gamma,B_s}
 \le C a_s s^{1/2}|\widehat Y_1|_{\gamma,B_s}
 \le C a_s s^{1/2}|\theta|a_s s^{3/2-\gamma}.
\]
For the third term we write $P'(\widehat Y_0+\widehat Y_1)-P'(\widehat Y_0)$ as $\widehat Y_1$ times the average of $\nabla P'$ on the segment between $\widehat Y_0$ and $\widehat Y_0+\widehat Y_1$. Here $\|\nabla P'\|_\infty\le Cc_{m'}s^{1/2}$ and $|\nabla P'|_\gamma\le Cc_{m'}s^{1/2-\gamma}$ on the ball. The product estimate bounds this error by $Cc_{m'}|\theta|a_s s^{2-\gamma}$. In the last term the horizontal argument $\xi$ of $\Phi$ changes by
\[
 \Delta\xi=z'\cdot(M_\theta-I)\boldsymbol e+(\theta\cdot \boldsymbol e)t,\qquad
 \|\Delta\xi\|_\infty\le C|\theta|s,\quad
 [\Delta\xi]_\gamma\le C|\theta|s^{1-\gamma}.
\]
Writing $\Phi(\xi+\Delta\xi,t)-\Phi(\xi,t)$ as $\Delta\xi$ times the average of $\partial_1\Phi(\cdot,t)$ on the segment between $\xi$ and $\xi+\Delta\xi$ gives the bound $Cc_{m'}|\theta|s^{3/2-\gamma}$. Indeed $\partial_1\Phi$ is a multiple of $U_{1/2}$ on each side. Using $c_{m'}\le Ca_s$ and $a_s s^{1/2}\le C\delta$, the sum of the four errors has seminorm at most $C\mathcal D+C|\theta|a_s s^{3/2-\gamma}$.

It remains to treat the case in which no comparison pair has small relative error. If $\mathcal D$ is larger than a fixed small multiple of $a_s s^{3/2-\gamma}$, Lemma~\ref{holder} bounds the error with the tangent affine function by $Ca_s s^{3/2-\gamma}\le C'\mathcal D$. This bound also holds for the infimum over $\M$, since profiles with amplitude tending to zero approximate the affine function.
\end{proof}

\section{What follows from decay of the excess}\label{sec:geometry}
In this section we assume the decay of the excess, which will be proved in Section~\ref{sec:decay}, and we deduce Theorem~\ref{geometry} and Corollary~\ref{gap}. The idea is to compare nearly optimal comparison pairs at consecutive dyadic radii, and at nearby centres, by means of Lemma~\ref{parameters}: the decay of the excess makes the parameter increments summable.

\begin{proof}[Proof of Theorem~\ref{geometry}]
The proof has four steps. In Step~1 we construct the limiting profile at a fixed centre and prove \eqref{expansion}. In Step~2 we compare the parameters at two nearby centres. In Step~3 we show that the projection of $\G$ is a graph, and that $\G=\B$ there. In Step~4 we prove that this graph is of class $C^{1,\alpha}$.

\smallskip\noindent\emph{Step 1) The limiting profile at a fixed centre.}
We compare planes, directions and amplitudes at consecutive radii. Let $m_r=\ell_r+P_{c_r,\boldsymbol e_r,p_r}$ be nearly optimal and let $p_r$ be the projection of the centre onto its edge in the fixed tangent coordinates. By the excess bound and \eqref{doubling},
\[
 |m_r-m_{r/2}|_{\gamma,B_{r/2}}
 \le C\,C_{\mathcal E} a(q,r)r^{3/2-\gamma+\alpha}.
\]
Lemma~\ref{locate} puts both edges in the inner half of the common ball, and it gives $c_r\asymp a(q,r)$. Lemma~\ref{parameters} therefore yields
\[
 |\log(c_{r/2}/c_r)|+|\boldsymbol e_{r/2}-\boldsymbol e_r|
    +r^{-1}|p_{r/2}-p_r|\le C\,C_{\mathcal E}r^\alpha.
\]
Along the dyadic radii $r=2^{-j}r_0$ these increments form a geometric series, so the direction and logarithm increments sum to at most $C\,C_{\mathcal E}r^\alpha/(1-2^{-\alpha})$. Hence $\boldsymbol e_r\to \boldsymbol e(q)$ and $c_r\to c(q)>0$ along dyadic radii. The offsets tend to zero by Lemma~\ref{locate}, and summing their increments gives $|p_r|\le C\,C_{\mathcal E}r^{1+\alpha}$. A comparison with the nearest dyadic radius gives the same estimates at intermediate radii. In particular $a(q,r)\asymp c(q)$, and
\[
 a_*:=\sup_{q,\,r\le r_0}a(q,r)<\infty
\]
by the bound $a(q,r_0)\le C\delta r_0^{-1/2}$ and the summable amplitude increments.

Next we show that the affine parts of $m_r$ vanish in the limit. By Lemma~\ref{parameters}, the increments of the affine slopes satisfy
\[
 \max_\pm|\nabla\ell^\pm_r-\nabla\ell^\pm_{r/2}|
 \le C\,C_{\mathcal E} c(q)r^{1/2+\alpha}.
\]
Hence the slopes converge, and their limit is zero. Indeed, the variation of the profile on $B_r$ is $O(c(q)r^{3/2})$, and the residual variation is at most $C\,C_{\mathcal E}c(q)r^{3/2+\alpha}$. Dividing differences from the centre by $r$ identifies the limiting affine slopes with $\nabla\varphi^{(q)}(0^\pm)=0$. Thus $|\nabla\ell^\pm_r|\le C\,C_{\mathcal E}c(q)r^{1/2+\alpha}$. Matching the values at zero bounds the constants of $\ell_r$ by $Cc(q)|p_r|^{3/2}$. On $B_r$ the parameter estimates give
\[
 \|P_{c_r,\boldsymbol e_r,p_r}-P_{c(q),\boldsymbol e(q),0}\|_\infty
 \le Cc(q)r^{3/2}\bigl(|c_r/c(q)-1|+|\boldsymbol e_r-\boldsymbol e(q)|+|p_r|/r\bigr)
 \le C\,C_{\mathcal E}c(q)r^{3/2+\alpha}.
\]
We now write $\varphi^{(q)}-c(q)\Phi(x'\cdot\boldsymbol e(q),t)$ as the sum of three terms: the residual $\varphi^{(q)}-m_r$, the affine part $\ell_r$, and the difference of the two profiles. Adding the three estimates at $r=|x|$ gives \eqref{expansion}. The affine jump at zero is bounded by $Cc(q)(C_{\mathcal E}r^{1+\alpha})^{3/2}$.

\smallskip\noindent\emph{Step 2) Comparison of two centres.}
Let $q'\in\G$ with $d_{qq'}=|q-q'|\le r_0/16$. We choose a comparison pair at radius $8d_{qq'}$ about $q'$. Lemma~\ref{moveerror}, applied with $s=4d_{qq'}$, gives a comparison pair in the coordinates at $q$. After division by $a(q',2s)s^{3/2-\gamma}$, the additional error due to this change of coordinates is at most $C|\theta_{q'q}|\le C a_*d_{qq'}^{1/2}$, by Proposition~\ref{moving}. On $B_{3d_{qq'}}(q)$ this pair and the pair chosen at radius $4d_{qq'}$ about $q$ thus approximate the same deviation with relative error at most $C(C_{\mathcal E}+a_*)d_{qq'}^\alpha$. The planes $E$ of both profiles meet the inner half of this ball. Applying Lemma~\ref{parameters} and then the estimates at a fixed centre yields, with $C_{\mathcal E}'=C(C_{\mathcal E}+a_*)$,
\begin{align}
 |\log c(q')-\log c(q)|+|\boldsymbol e^\sharp(q')-\boldsymbol e^\sharp(q)|&\le C_{\mathcal E}'d_{qq'}^\alpha,\label{direction}\\
 |\boldsymbol e^\sharp(q)\cdot(q'-q)|&\le C_{\mathcal E}'d_{qq'}^{1+\alpha}.\label{plane}
\end{align}
When comparing $\boldsymbol e^\sharp(q)$ and $\boldsymbol e^\sharp(q')$ in the original coordinates, the rotation between the two frames contributes $O(|\theta_{q'q}|)$. For \eqref{plane} the tangential coordinate of $q'$ is within $O(C_{\mathcal E}'d_{qq'}^{1+\alpha})$ of the limiting edge at $q$, and $\boldsymbol e^\sharp(q)$ has zero component along the common normal to the two graphs at $q$. These comparisons may first be made at sufficiently small $d_{qq'}$; larger comparable radii follow by the bounded parameter estimates on shrinking the working neighbourhood.

\smallskip\noindent\emph{Step 3) The projection of $\G$ is a graph.}
We project in the frame at $q_0$ onto $\Pi$, and show that each line parallel to $\boldsymbol e_0=\boldsymbol e(q_0)$ meets the projection of $\G$ in exactly one point near $q_0$. Uniqueness follows from \eqref{plane} and existence from Lemma~\ref{regimes}. For $q\in\G$ we write $q=(z,f_+(z))$ and $\boldsymbol e^\sharp(q)=(\boldsymbol v,\nabla f_+(z)\cdot\boldsymbol v)$. For two points $q=(z,f_+(z))$ and $q'=(z',f_+(z'))$ of $\G$, Taylor's formula for $f_+$ and \eqref{plane} give
\[
 |\boldsymbol n(z)\cdot(z'-z)|\le C|z'-z|^{1+\alpha},\qquad
 \boldsymbol n(z)=(I+\nabla f_+(z)\nabla f_+(z)^T)\boldsymbol v.
\]
The vector field $\boldsymbol n$ is $\alpha$-H\"older, by \eqref{direction} and (H.1), since $\alpha\le\alpha_0$, and $\boldsymbol n(z)\cdot\boldsymbol e_0\ge1/2$ near zero. If two projected points lie on the same line parallel to $\boldsymbol e_0$, then $z'-z=\xi\boldsymbol e_0$ and the last estimate gives
\[
 |\xi|/2\le C|\xi|^{1+\alpha}.
\]
In a sufficiently small neighbourhood this forces $\xi=0$.

For existence, we fix a small radius $r$ at $q_0$ and consider segments $z=y+\xi \boldsymbol e_0$, $|\xi|\le c r$, with $y$ in an inner disk of the edge plane. The comparison at radius $r$ has errors bounded by $C\,C_{\mathcal E}r^\alpha$ in the normalization of Lemma~\ref{regimes}, and its edge makes an angle $O(C_{\mathcal E}r^\alpha)$ with $\boldsymbol e_0^\perp$ and lies at distance $O(C_{\mathcal E}r^{1+\alpha})$ from zero. For $r$ small the endpoints lie on opposite sides at distance at least $cr/2$ from the comparison edge. The strip in Lemma~\ref{regimes} has width at most $Cr(C_{\mathcal E}r^\alpha)^{2/3}$, so the two endpoints lie respectively in contact and separation. Between them there is a relative boundary point of the separated set, which belongs to $\B\subset\G$. Uniqueness shows that each line meets $\G$ exactly at this point, and hence that $\G=\B$ in the graph neighbourhood.

\smallskip\noindent\emph{Step 4) Regularity of the graph.}
We write the projection of $\G$ as $z=y+\psi(y)\boldsymbol e_0$, with $y$ in the edge plane, and we denote by $\boldsymbol n_\parallel$ the component of $\boldsymbol n$ parallel to the edge plane. Inserting $z'-z=y'-y+(\psi(y')-\psi(y))\boldsymbol e_0$ in the estimate of Step~3 gives
\[
 \left|
   \psi(y')-\psi(y)+\frac{\boldsymbol n_\parallel(z)\cdot(y'-y)}{\boldsymbol n(z)\cdot \boldsymbol e_0}
 \right|\le 2C|z'-z|^{1+\alpha}.
\]
On a disk of sufficiently small diameter the right-hand side is at most $\frac14(|y'-y|+|\psi(y')-\psi(y)|)$. Absorbing the last term gives a Lipschitz bound for $\psi$, and substituting this bound back gives
\[
 D\psi(y)=-\frac{\boldsymbol n_\parallel(z)}{\boldsymbol n(z)\cdot \boldsymbol e_0},
 \qquad
 |\psi(y')-\psi(y)-D\psi(y)\cdot(y'-y)|\le C'|y'-y|^{1+\alpha}.
\]
The derivative is $\alpha$-H\"older. Lifting the graph by $f_+$ gives the asserted physical submanifold.
\end{proof}

\begin{proof}[Proof of Corollary~\ref{gap}]
We first compute the gap in the frame at the nearest point $q$, where the expansion \eqref{expansion} applies directly, and then convert it to the frame at $q_0$.

\smallskip\noindent\emph{Step 1) The gap in the frame at $q$.} We write $\bar x^+-q=(Y',Y_n)$ in the frame at $q$. Minimality of $|\bar x^+-q|=\rho$ and the expansion \eqref{expansion} give
\[
 (\bar x^+-q)\perp T_q\B,\qquad |Y_n|\le Cc(q)|Y'|^{3/2},
 \qquad \rho^2=|Y'|^2+Y_n^2.
\]
Thus $Y'$ is perpendicular to the edge and $|Y'|=\rho(1+O(\rho))$. It points towards separation by Lemma~\ref{regimes} at radius $8\rho$, since it lies outside the exceptional strip and $\bar x^+$ is a single-phase point. Let $f^{(q)}_\pm$ be the heights of the two sheets in the frame at $q$. By \eqref{expansion},
\[
 f^{(q)}_+(Y')-f^{(q)}_-(Y')=c(q)\rho^{3/2}(1+O(\rho^\alpha)).
\]
\smallskip\noindent\emph{Step 2) The gap in the frame at $q_0$.}
The gap $[\varphi](x')=f_+(x')-f_-(x')$ in the frame at $q_0$ is the length of a vertical segment of that frame. We denote by $\xi$ and $\langle\theta_{qq_0}\rangle^{-1}$ the horizontal and normal components, in the frame at $q$, of the vertical unit vector of the frame at $q_0$, with $\langle\theta\rangle=\sqrt{1+|\theta|^2}$ as in Section~\ref{sec:centres}. The lower point of the vertical segment then has $q$-coordinates $(Y'-[\varphi]\xi,\,f^{(q)}_+(Y')-[\varphi]/\langle\theta_{qq_0}\rangle)$, and it lies on the lower sheet. Thus
\[
 \frac{[\varphi](x')}{\langle\theta_{qq_0}\rangle}=f^{(q)}_+(Y')-f^{(q)}_-(Y')
             +f^{(q)}_-(Y')-f^{(q)}_-(Y'-[\varphi](x')\xi).
\]
The local slope bounds first give $[\varphi](x')\asymp f^{(q)}_+(Y')-f^{(q)}_-(Y')$. Both arguments of $f^{(q)}_-$ are then within $C\rho$ of zero. Since $\nabla f^{(q)}_-(0)=0$, (H.1) gives
\[
 |f^{(q)}_-(Y')-f^{(q)}_-(Y'-[\varphi](x')\xi)|\le C\rho^{\alpha_0}[\varphi](x')|\xi|.
\]
As $\alpha\le\alpha_0$, these relations give $[\varphi](x')=\langle\theta_{qq_0}\rangle c(q)\rho^{3/2}(1+O(\rho^\alpha))$, which is the assertion, since $c^\sharp(q)=\langle\theta_{qq_0}\rangle c(q)$.

\smallskip\noindent\emph{Step 3) Optimality.} Finally \eqref{expansion} on the line $x'=s \boldsymbol e(q_0)$ gives, for $s>0$,
\[
 f_+(s \boldsymbol e(q_0))=\frac{w^-}{\Lambda}c(q_0)s^{3/2}+O(s^{3/2+\alpha}),
 \qquad
 f_-(s \boldsymbol e(q_0))=-\frac{w^+}{\Lambda}c(q_0)s^{3/2}+O(s^{3/2+\alpha}).
\]
A $C^{1,\beta}$ sheet with the same horizontal tangent would satisfy $|f_\pm(s\boldsymbol e(q_0))|\le Cs^{1+\beta}$, which is incompatible with the nonzero coefficient when $\beta>1/2$.
\end{proof}

\section{Decay of the excess}\label{sec:decay}

We prove Theorem~\ref{decay} by contradiction. We negate the existence of a uniform bound for $(d(q)/r)^\alpha \mathcal E(q,r)$ when $\delta$ and $\eta$ are sufficiently small. The selected centre and radius then give a normalized remainder. We shall prove that its limit $W$ has the form
\[
 W=L+D_{\vartheta}P_{\vartheta_*}[\dot\vartheta],
\]
where $L$ is an affine pair and $\vartheta$ describes the amplitude, direction and offset of a profile. Varying the parameters by the same increment at the scale of the error will give a comparison with an error smaller than the infimum defining the excess. The proof uses the Campanato measure of approximation \cite{Ca}, Simon's rescaling and classification method \cite{S}, and the choice of centres and radii of \cite[Theorem~2.11]{FTT}. Allowing the edge to move means that the derivative with respect to its offset belongs to the family that must be included in the limiting classification.

The section is organized as follows. In Subsection~\ref{ssec:choice} we choose the centres and radii and define the normalized remainders $W_k$. Lemma~\ref{drift} shows that the comparison pairs at all nearby centres and radii have nearly the same parameters. Lemma~\ref{cross} gives an energy bound for the difference $Z_k$ between $v_k$ and the profile, and the vanishing of the jump of the limit on the contact side. Proposition~\ref{polarized} derives the boundary conditions of the limit on the separated side from a domain variation. Lemma~\ref{secondcompact} upgrades the weak convergence to convergence in the seminorm of the excess, and Lemma~\ref{slit} classifies the limits. The conclusion compares the limit with the derivatives of the profiles with respect to their parameters.

\subsection{Choice of centres and radii}\label{ssec:choice}
We first observe that $\mathcal E(q,r)$ is bounded, and its supremum on the indicated balls tends to zero as $\delta,\eta\to0$ in Definition~\ref{flat}. Indeed normalize $\varphi^{(q)}(2r\cdot)$ by $h_q(2r)$. Its $L^2$ norm on the unit ball is bounded by \eqref{Hbound} and \eqref{doubling}, with fixed-radius comparison when needed. Lemma~\ref{holder} bounds its $C^{0,\beta}$ seminorm on each smaller closed half-ball for any $\gamma<\beta<1$. Proposition~\ref{moving} and interpolation then give convergence to profiles in $C^{0,\gamma}$, uniformly in the choice of centre and scale.

Suppose Theorem~\ref{decay} fails. Then we can choose minimizers $u_k\in\mathcal C(\delta_k,\eta_k)$ with $\delta_k,\eta_k\to0$ and radii $\rho_k\downarrow0$ for which
\[
 \Upsilon_k=\sup_{q,r}\left(\frac{d(q)}{r+\rho_k}\right)^\alpha \mathcal E(q,r)\longrightarrow\infty .
\]
The parameter $\rho_k$ makes the supremum finite, since $\mathcal E$ and $d$ are bounded; it allows us to choose a centre and a radius at which the supremum is almost attained. We choose $(q_k,r_k)$ attaining at least half the supremum and put $\varsigma_k=\mathcal E(q_k,r_k)$, $a_k=a(q_k,r_k)$, $b_k=a_kr_k^{1/2}$. The convergence of the unweighted excess implies $\varsigma_k\to0$. The choice of $(q_k,r_k)$ gives
\begin{equation}\label{select}
 \varsigma_k\ge \tfrac12 \Upsilon_k\left(\frac{r_k+\rho_k}{d(q_k)}\right)^\alpha
              \ge c \Upsilon_kr_k^\alpha,\qquad
 \frac{r_k+\rho_k}{d(q_k)}
       \le \left(\frac{2\varsigma_k}{\Upsilon_k}\right)^{1/\alpha}\longrightarrow0.
\end{equation}
Equation~\eqref{doubling} and the gradient bound at a fixed radius give $a_k\le C\delta_k r_k^{-\vartheta_k}$. Hence, for fixed $R$,
\begin{equation}\label{small}
 a(q_k,Rr_k)(Rr_k)^{1/2}/\varsigma_k\to0 .
\end{equation}
This is where $\alpha<1/2$ is needed: the numerator divided by the lower bound in \eqref{select} is at most $C_R\delta_k r_k^{1/2-\alpha-\vartheta_k}/\Upsilon_k$. The quantity $b_k$ is the size of the gradient of the rescaled profile, and \eqref{small} says that it is small compared with the excess: the nonlinear terms of the density will be negligible in the limit.

We work henceforth in the coordinates at $q_k$, with lengths divided by $r_k$. We divide $\varphi^{(q_k)}(r_kx)$ and its chosen comparison pair by $a_kr_k^{3/2}$ and denote them by $v_k$ and $m_k$. We set
\[
 W_k=(v_k-m_k)/\varsigma_k,\qquad W_k(0^\pm)=0.
\]
The letter $W_k$ denotes the normalized remainder; its limit will be denoted by $W$. By definition
\begin{equation}\label{unit}
 |W_k|_{\gamma,B_1}\le2,\qquad
 \inf_{m\in\M}|v_k-m|_{\gamma,B_1}=\varsigma_k .
\end{equation}
We also need comparison pairs at other centres and radii. We write $\Gamma_{0,k}$ for the rescaled image of $\G$. We fix $R$ and let $y\in\Gamma_{0,k}\cap B_R$ correspond to the physical centre $y_*$. For $s\le R$, let $m_{y,s}$ be the comparison at physical radius $2sr_k$, transferred to the common frame by Lemma~\ref{moveerror}. We write $c_{y,s}$ and $E_{y,s}$ for its amplitude and edge. We have $d(y_*)\ge d(q_k)/2$ for large $k$. The selection bound and the transfer estimate give
\[
 \mathcal E(y_*,2sr_k)\le C\varsigma_k
     \left(\frac{2sr_k+\rho_k}{r_k+\rho_k}\right)^\alpha,
 \qquad |\theta_{y_*q_k}|=o(\varsigma_k)
\]
uniformly for $y\in B_R$, the second estimate following from Proposition~\ref{moving} and \eqref{small}. Comparing the heights first at a common radius comparable to $Rr_k$ and then using \eqref{doubling} gives
\[
 \frac{a(y_*,2sr_k)}{a_k}\le C_R\max\{s^{-\vartheta_k},s^{\vartheta_k}\}.
\]
Since the ratio involving $\rho_k$ is at most $C\max(1,s)$, these estimates give
\begin{equation}\label{other}
 |v_k-m_{y,s}|_{\gamma,B_s(y)}
 \le C_R\varsigma_k s^{3/2-\gamma}
       \max\{s^{-\vartheta_k},s^{\alpha+\vartheta_k}\}.
\end{equation}
Before comparing the amplitudes, the error divided by $c_{y,s}s^{3/2-\gamma}$ is bounded by $C_R\varsigma_k$ for all $s\le R$. Lemma~\ref{locate} therefore puts $E_{y,s}$ within $2s/K$ of $y$ for any fixed $K\ge16$, once $k$ is large enough.

\subsection{How the comparison pairs vary}
\begin{lemma}\label{drift}
We write $E_k,c_k,\boldsymbol e_k,\ell_k$ for the parameters of $m_k$. On each fixed $B_R$, for large $k$,
\begin{align*}
 |\log(c_{y,s}/c_k)|+|\boldsymbol e_{y,s}-\boldsymbol e_k|&\le C_R\varsigma_k(1+|\log s|),\\
 \dist(y,E_{y,s})&\le C_R\varsigma_k s,\qquad \dist(y,E_k)\le C_R\varsigma_k,\\
 |\nabla\ell_k^\pm|+|\nabla\ell_{y,s}^\pm|+|\nabla v_k(y^\pm)|&\le C_R\varsigma_k .
\end{align*}
Every point of $E_k\cap B'_{R/2}$ is within $C_R\varsigma_k$ of $\Gamma_{0,k}$.
\end{lemma}
\begin{proof}
We compare the comparison pairs at consecutive dyadic radii about $y$ by Lemma~\ref{parameters}, sum the increments, and connect the largest radius with $m_k$. The last assertion follows from Lemma~\ref{regimes}.

\smallskip\noindent\emph{Step 1) Amplitudes, directions and distances.} Let $s_j=2^{-j}4R$ and let $p_j$ be the orthogonal projection of $y$ onto $E_{y,s_j}$. On the common ball the error bound \eqref{other}, followed by Lemma~\ref{parameters}, gives
\[
 \begin{aligned}
 |\log(c_{y,s_{j+1}}/c_{y,s_j})|+|\boldsymbol e_{y,s_{j+1}}-\boldsymbol e_{y,s_j}|
 &\le C_R\varsigma_k,\\
 |p_{j+1}-p_j|&\le C_R\varsigma_k s_j,\\
 \max_\pm|\nabla\ell_{y,s_{j+1}}^\pm-\nabla\ell_{y,s_j}^\pm|
 &\le C_R\varsigma_k c_{y,s_j}s_j^{1/2}.
 \end{aligned}
\]
At radius $4R$, comparison on $B_{3R}(0)$ and finitely many comparisons at zero connect the parameters with those of $m_k$. This bounds the initial differences by $C_R\varsigma_k$. Summing the first line for $s_j\ge s$ gives $C_R\varsigma_k(1+|\log s|)$. From Lemma~\ref{locate}, $|p_j-y|\le 2s_j/K$, so
\[
 |p_j-y|\le\sum_{i=j}^\infty|p_{i+1}-p_i|\le 2C_R\varsigma_k s_j .
\]
This and the comparison at $4R$ give the two distance estimates. The same bounds hold between dyadic radii by comparison on the smaller ball.

\smallskip\noindent\emph{Step 2) Affine slopes.} The first line above implies $c_{y,s_j}\le C_R s_j^{-C_R\varsigma_k}$ when $s_j\le1$. Therefore the affine slope increments are summable, with total size at most $C_R\varsigma_k$ for large $k$. Their limit is $\nabla v_k(y^\pm)$ because the profile and residual variations divided by $s_j$ are bounded respectively by $C_Rs_j^{1/2-C_R\varsigma_k}$ and $C_R\varsigma_k s_j^{1/2-\vartheta_k}$, both tending to zero. At $y=0$ the derivative vanishes. The comparisons at the initial scale and the summable slope differences now give the remaining three slope bounds.

\smallskip\noindent\emph{Step 3) Points of $E_k$ are close to $\Gamma_{0,k}$.} We use the comparison pair on $B_{4R}(0)$. After rescaling this ball to unit radius, its affine slopes are $O_R(\varsigma_k)$, and its affine jump at zero is the negative of its profile jump, of size $O_R(\varsigma_k^{3/2})$ by the bound on the distance from the centre to the edge. Its orientation and position differ from those of $E_k$ by $O_R(\varsigma_k)$ on this fixed ball. Lemma~\ref{regimes} therefore puts opposite ends of a transverse segment of length $R/8$ through each $p\in E_k\cap B'_{R/2}$ in contact and separation. Between them the segment contains a branch point, and by the first assertion of Lemma~\ref{regimes} this point is within $C_R\varsigma_k$ of $E_k$. The segment is normal to $E_k$, so this is also its distance from $p$.
\end{proof}

\subsection{An energy estimate for the difference from a profile}\label{ssec:energy}
The excess is measured by $W_k=(v_k-m_k)/\varsigma_k$ with $m_k=P_k+\ell_k$. For the energy estimate we compare $v_k$ with $P_k$, since $[v_k]\ge0$ and $[P_k]\ge0$ allow the interpolation used below. Let
\[
 Z_k=\frac{v_k-P_k}{\varsigma_k}=W_k+L_k,\qquad
 L_k=\frac{\ell_k}{\varsigma_k}.
\]
The affine functions $L_k^\pm$ have bounded coefficients. Indeed their slopes are bounded by Lemma~\ref{drift}, and $m_k(0^\pm)=0$ gives $|\ell_k(0^\pm)|=|P_k(0^\pm)|\le C\dist(0,E_k)^{3/2}\le C\varsigma_k^{3/2}$. After passing to a subsequence, $L_k\to L$ on bounded sets on each side, $L^\pm(0)=0$, and $P_k\to P=c_\infty P_0$ in $C^1$ on compact subsets of each closed half-space, after a tangential rotation. Here $c_\infty>0$ by Lemma~\ref{locate}.

We first bound the values on a fixed ball. We keep track of the radius in this estimate because the same bound will later determine the allowable growth of the limit. Let $R=2^J$, $J\ge0$, and take $t=2^j$ for $0\le j\le J$. At the single centre $q_k$, \eqref{select} gives $\mathcal E(q_k,tr_k)\le2\varsigma_k t^\alpha$ and \eqref{doubling} gives $a(q_k,tr_k)/a_k\le Ct^{\vartheta_k}$. For $k$ sufficiently large depending on $R$, all radii are admissible and all these errors satisfy the smallness condition of Lemma~\ref{locate}. Applying Lemma~\ref{parameters} between $t$ and $2t$ gives
\[
 |\Delta c|+c_t|\Delta \boldsymbol e|+t^{-1}c_t|\Delta p|+
 t^{-1/2}|\Delta\nabla\ell|\le C\varsigma_k t^{\alpha+\vartheta_k},
\]
where $\Delta$ denotes the increment of each parameter between the radii $t$ and $2t$. Here offsets are measured from zero. On $B_R$, $|\partial_1\Phi|\le C\sqrt R$ for every intervening profile. Integrating its parameter derivatives, and matching total values at zero, bounds a consecutive difference by $C\varsigma_k t^{\alpha+\vartheta_k}R^{3/2}$. The dyadic sum is bounded by $C_\alpha\varsigma_k R^{3/2+\alpha+\vartheta_k}$ because $\alpha>0$. The final residual has the same bound. In particular $Z_k$ is locally bounded on the two closed sides, independently of $k$.

\begin{lemma}\label{cross}
Let $0\le\chi\le1$ be a smooth cutoff supported in a fixed ball. On $\Pi$ the two weighted normal derivatives $w^\pm\partial_tP_k^\pm$ agree. We write $\mu_{P_k}=-2w^\pm\partial_tP_k^\pm$ for the multiplier associated with the constraint on the traces of $P_k$. For all sufficiently large $k$,
\begin{align}
 \sum_\pm\int w^\pm\chi^2|\nabla Z_k^\pm|^2+
 \varsigma_k^{-2}\int_\Pi\chi^2\mu_{P_k}[v_k]
 &\le C\sum_\pm\int w^\pm (Z_k^\pm)^2|\nabla\chi|^2
 +C\frac{b_k^2}{\varsigma_k^2}\sum_\pm\int w^\pm\chi^2|\nabla P_k^\pm|^4 .\label{energyZ}
\end{align}
Consequently a subsequence of $Z_k$ converges weakly in $H^1$ on each smaller closed half-ball to a pair $Z$. Its traces agree on $C_0=\{t=0,\ x_{n-1}<0\}$.
\end{lemma}
\begin{proof}
The proof compares the flux of $v_k$ with the flux of $P_k$. The boundary term for $P_k$ has a sign and will control the jump of the remainder on the contact side.

\smallskip\noindent\emph{Step 1) The energy inequality.}
We suppress the index $k$, and write $\varsigma Z=v-P$ and $F_b(p)=F(bp)/b^2$, so that $v$ minimizes the energy with density $F_b$. For $s\in[0,1]$ we set $v_s=v-s\chi^2\varsigma Z$. Then
\[
 [v_s]=(1-s\chi^2)[v]+s\chi^2[P]\ge0.
\]
Also $1+b\partial_t v_s\ge \frac12\operatorname*{ess\,inf}(1+b\partial_t v)>0$ when $sb\varsigma\|\partial_t(\chi^2Z)\|_\infty$ is at most half that infimum. The first variation at $s=0^+$ gives
\[
 \sum_\pm\int w^\pm DF_b(\nabla v^\pm)\cdot\nabla(\chi^2Z^\pm)\le0.
\]
For the profile, integration by parts on the two sides gives
\[
 \sum_\pm\int 2w^\pm\nabla P^\pm\cdot\nabla(\chi^2Z^\pm)
 =\varsigma^{-1}\int_\Pi\chi^2\mu_P[v],
\]
since $\mu_P[P]=0$. We split the difference of the two fluxes into a part that is monotone in $\nabla Z$ and a part due to the nonlinearity of $F_b$:
\[
 \boldsymbol A=DF_b(\nabla v)-DF_b(\nabla P),\qquad
 \boldsymbol B=DF_b(\nabla P)-2\nabla P,\qquad
 \mathcal I=\int_\Pi\chi^2\mu_P[v]\ge0 .
\]
Subtraction gives $\sum_\pm\int w^\pm(\boldsymbol A^\pm+\boldsymbol B^\pm)\cdot\nabla(\chi^2Z^\pm)+\varsigma^{-1}\mathcal I\le0$. On the segment between $b\nabla P$ and $b\nabla v$, uniform convexity and boundedness of the Hessian give
\[
 \boldsymbol A\cdot\nabla Z\ge c\varsigma|\nabla Z|^2,\qquad
 |\boldsymbol A|\le C\varsigma|\nabla Z|,\qquad
 |\boldsymbol B|\le Cb|\nabla P|^2.
\]
Expanding $\nabla(\chi^2Z)=\chi^2\nabla Z+2\chi Z\nabla\chi$, using Young's inequality and dividing by $\varsigma$, we obtain
\[
 \frac c2\sum_\pm\int w^\pm\chi^2|\nabla Z^\pm|^2+\varsigma^{-2}\mathcal I
 \le C\sum_\pm\int w^\pm (Z^\pm)^2|\nabla\chi|^2+C\frac{b^2}{\varsigma^2}\sum_\pm\int w^\pm\chi^2|\nabla P^\pm|^4 ,
\]
which is \eqref{energyZ}.

\smallskip\noindent\emph{Step 2) Compactness and the trace on $C_0$.} The right side is bounded on every fixed ball by the value estimate and \eqref{small}. Weak compactness on each side follows. On a compact disk in $C_0$, the traces of $P_k$ agree and $\mu_{P_k}$ has a positive lower bound for large $k$. Taking $\chi=1$ there in \eqref{energyZ} gives $\int [Z_k]=\varsigma_k^{-1}\int[v_k]\le C\varsigma_k$ on the disk. Since the jumps there are nonnegative, they tend to zero in $L^1$. To identify the limiting trace, we integrate the jumps against a smooth function supported on this disk. Strong $L^1$ convergence gives zero. Weak $H^1$ convergence on the two half-balls gives the integral of $[Z]$ against the same function. The disk was arbitrary, so $[Z]=0$ on $C_0$.
\end{proof}

\subsection{The domain variation of the remainder}\label{ssec:domainvar}
We now determine what happens on the other portion of the plane, $N_0=\{t=0,\ x_{n-1}>0\}$. A change of independent variables tangent to $\Pi$ is admissible even where the location of the contact set is unknown. We apply the same change of variables to the minimizing pair $v_k$ and to the profile $P_k$. Subtracting their first variations and dividing by the size of the error gives an identity for the limiting remainder. On $N_0$ this identity determines the normal derivative of the difference of its two reflected components.

For a vector field $\boldsymbol X=(X_1,\ldots,X_n)$, we write $D\boldsymbol X$ for its Jacobian matrix, with entries $(D\boldsymbol X)_{ij}=\partial_jX_i$; under the change of variables $x\mapsto x+s\boldsymbol X(x)$ the derivative matrix is $I+sD\boldsymbol X(x)$. The colon denotes the scalar product of two matrices, obtained by multiplying corresponding entries and summing: $A:B=\sum_{i,j=1}^nA_{ij}B_{ij}$.

\begin{proposition}\label{polarized}
For every smooth compactly supported vector field $\boldsymbol X$ with $X_n=0$ on $\Pi$, the weak limit in Lemma~\ref{cross} satisfies
\begin{equation}\label{mixedstress}
 \sum_\pm\int w^\pm\big((\nabla P^\pm\cdot\nabla Z^\pm)I-\nabla P^\pm\otimes\nabla Z^\pm
              -\nabla Z^\pm\otimes\nabla P^\pm\big):D\boldsymbol X=0 .
\end{equation}
We reflect the two components of $Z$ as in Section~\ref{ssec:quadratic} and put $S_Z=w^+Z^++w^-Z^-(\cdot,-t)$, $T_Z=Z^+-Z^-(\cdot,-t)$ for $t>0$. Both are harmonic in the upper half-space, and in the weak sense
\[
 \partial_t S_Z=0\quad\hbox{on }\Pi,\qquad
 T_Z=0\quad\hbox{on }C_0,\qquad \partial_t T_Z=0\quad\hbox{on }N_0 .
\]
\end{proposition}
\begin{figure}[!ht]
\centering\setlength{\unitlength}{1bp}
\begin{picture}(345,79)
\put(0,0){\pdfliteral{
q 0.94 0.96 0.97 rg 17 31 m 328 31 l 328 72 l 17 72 l h f Q
q 0.03 0.33 0.49 RG 2 w [] 0 d 17 31 m 172 31 l S Q
q 0.6 0.24 0.12 RG 1.7 w [4 2] 0 d 172 31 m 328 31 l S Q
q 0.08 0.13 0.17 rg 174 31 m 174 32.10457 173.10457 33 172 33 c 170.89543 33 170 32.10457 170 31 c 170 29.89543 170.89543 29 172 29 c 173.10457 29 174 29.89543 174 31 c h f Q
}}
\diagramlabel{173}{57}{$t>0$}
\diagramlabel{88}{13}{$C_0:\ T_Z=0$}
\diagramlabel{254}{13}{$N_0:\ \partial_t T_Z=0$}
\end{picture}
\caption{The reflected difference $T_Z$ in a section perpendicular to the boundary of $C_0$. Its trace vanishes on the contact side. The domain variation identity gives the zero normal derivative on the separated side.}\label{fig:mixed}
\end{figure}
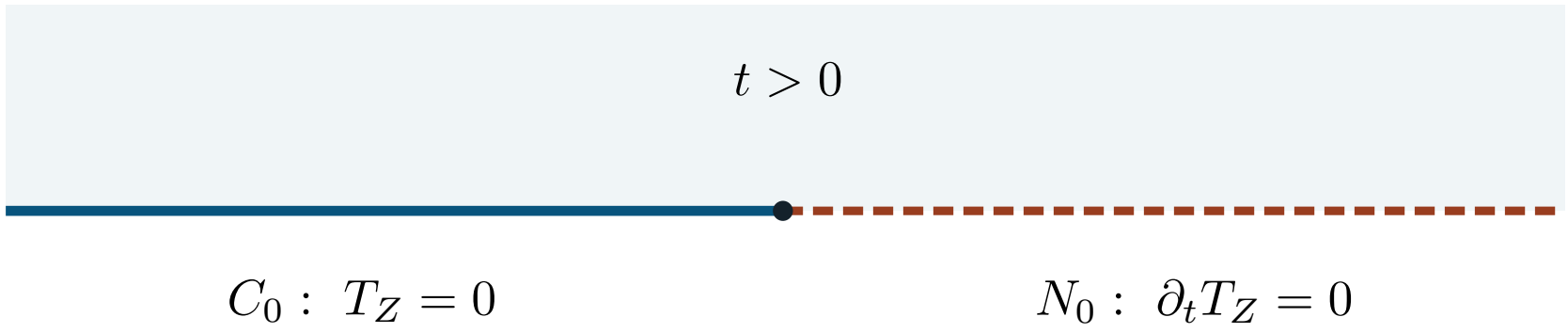

\begin{proof}
We use two kinds of variations. Changing the independent variables in both minimization problems gives an identity involving the known profile $P$ and the unknown remainder $Z$. Varying the values of the functions with equal traces gives a second identity. We shall use the first to determine the boundary condition for the difference of the reflected components and the second to determine it for their weighted sum.

\smallskip\noindent\emph{Step 1) The domain variation and \eqref{mixedstress}.}
For a density $\mathcal F$, let us write $\mathcal T_{\mathcal F}(p)=\mathcal F(p)I-p\otimes D\mathcal F(p)$ for the associated stress. Let $v$ be a pair that minimizes $\sum_\pm\int w^\pm\mathcal F(\nabla v^\pm)$ among the pairs admissible for the corresponding problem. We set $\Psi_s(x)=x+s\boldsymbol X(x)$ and transport $v$ by $v_s=v\circ\Psi_s^{-1}$. The assumptions on $\boldsymbol X$ ensure that $\Psi_s$ preserves both half-spaces for small $|s|$ and acts identically on the two trace arguments. In the new integral the gradient and Jacobian are
\[
 \nabla v_s(\Psi_s(x))=(I+sD\boldsymbol X(x))^{-T}\nabla v(x),
 \qquad
 \det D\Psi_s(x)=1+s\,\operatorname{div}\boldsymbol X(x)+O(s^2).
\]
Both signs of $s$ are admissible, so the derivative of the energy at $s=0$ vanishes:
\[
 0=\sum_\pm\int w^\pm\bigl(\mathcal F(\nabla v^\pm)\operatorname{div}\boldsymbol X
          -D\mathcal F(\nabla v^\pm)\cdot D\boldsymbol X^T\nabla v^\pm\bigr)
   =\sum_\pm\int w^\pm\mathcal T_\mathcal F(\nabla v^\pm):D\boldsymbol X .
\]
We apply this identity to $(v_k,F_{b_k})$ and $(P_k,|\cdot|^2)$ and subtract. The identity holds for $P_k$ because profiles are local minimizers of the quadratic problem: their reflected components are $S=0$ and a positive multiple of $U_{3/2}$, which solves the Signorini problem (Section~\ref{ssec:quadratic}). For the quadratic density the stress is $\mathcal T(p)=|p|^2I-2p\otimes p$. Its expansion at $\nabla P_k$ is exact:
\begin{equation}\label{stressexpansion}
 \frac{\mathcal T(\nabla v_k)-\mathcal T(\nabla P_k)}{\varsigma_k}
 =D\mathcal T(\nabla P_k)[\nabla Z_k]+\varsigma_k\mathcal T(\nabla Z_k).
\end{equation}
The last term tends to zero locally in $L^1$ by \eqref{energyZ}. It remains to show that the difference between the stress of $F_{b_k}$ and the quadratic stress, divided by $\varsigma_k$, tends to zero. For the nonlinear stress the error is bounded by $Cb_k|\nabla v_k|^3$. Where $|\nabla v_k|\le2|\nabla P_k|$, division by $\varsigma_k$ gives a local $O_R(b_k/\varsigma_k)$ bound. On the remaining set $|\nabla v_k|\le2\varsigma_k|\nabla Z_k|$ and $b_k|\nabla v_k|$ is uniformly bounded. The divided error is therefore at most $C\varsigma_k|\nabla Z_k|^2$ there. Passing to the limit in \eqref{stressexpansion} and dividing by two proves \eqref{mixedstress}.

\smallskip\noindent\emph{Step 2) Variations of the values, and the conditions for $S_Z$ and on $C_0$.} For a smooth compactly supported test $\xi$ with $[\xi]=0$, both $v_k+s\xi$ and $P_k+s\xi$ preserve their jumps for either sign of $s$. For $v_k+s\xi$ we also keep $1+b_k\partial_t(v_k+s\xi)>0$ by choosing $|s|$ small. The two first variations give
\[
 \sum_\pm\int w^\pm\bigl(2\nabla Z_k^\pm+
   \varsigma_k^{-1}(DF_{b_k}(\nabla v_k^\pm)-2\nabla v_k^\pm)\bigr)\cdot\nabla\xi^\pm=0.
\]
The absolute value of the second term is bounded by
\[
 C(b_k/\varsigma_k)\int_{\operatorname{supp}\xi}|\nabla v_k|^2|\nabla\xi|
 \longrightarrow0
\]
by \eqref{energyZ} and \eqref{small}. Hence
\[
 \sum_\pm\int w^\pm\nabla Z^\pm\cdot\nabla\xi^\pm=0\qquad\text{if }[\xi]=0 .
\]
Taking $\xi$ supported in either open half-space yields harmonicity there. Taking $\xi^+(x',t)=\xi^-(x',-t)=\zeta(x',t)$ for $t>0$ yields $\int_{t>0}\nabla S_Z\cdot\nabla\zeta=0$ for arbitrary tests up to the plane. This is the Neumann condition for $S_Z$. The trace identity $T_Z=0$ on $C_0$ follows from Lemma~\ref{cross}.

\smallskip\noindent\emph{Step 3) The condition on $N_0$.} To derive the boundary condition on $N_0$ from \eqref{mixedstress}, we take $\boldsymbol X$ supported over a disk compactly contained in $N_0$. Here $P$ is smooth up to the plane on both sides and $\partial_tP^\pm=0$. Let $\mathcal T_{\rm mix}^\pm$ denote the matrix in parentheses in \eqref{mixedstress} on the side $\pm$. The row divergence of $\mathcal T_{\rm mix}^\pm$ in either open half-space is $-(\Delta Z)\nabla P-(\Delta P)\nabla Z=0$. The outward normals on the two sides of the plane have opposite signs. Since $\boldsymbol X$ is tangential there, Green's formula consequently gives
\[
 w^+\langle \partial_t Z^+,\boldsymbol X'\cdot\nabla'P^+\rangle
 -w^-\langle \partial_t Z^-,\boldsymbol X'\cdot\nabla'P^-\rangle=0 .
\]
Both derivatives use the original increasing $t$ direction. The brackets are the weak Neumann trace paired with a smooth boundary function. For a direct justification at this regularity, we replace $Z^\pm(x',t)$ on a slightly smaller half-ball by $Z^\pm(x',t\pm h)$. These functions are smooth and harmonic up to $t=0$ and converge in $H^1$ on the half-ball. We apply Green's formula on each side with the original $P^\pm$. The boundary term involving $\partial_tP^\pm$ vanishes for every $h$, and the normal traces of the translated functions converge against smooth boundary tests by the weak Green formula. The volume terms converge to the left side of \eqref{mixedstress}.

On this disk $w^+\nabla'P^+=-w^-\nabla'P^-=(3w^+w^-c_\infty/(2\Lambda))\sqrt{x_{n-1}}\,\boldsymbol e_{n-1}$. We write $\varpi_0(x')$ for the coefficient of $\boldsymbol e_{n-1}$ in this identity. The two boundary terms above now add, since the tangential gradients of the profile have opposite signs after weighting. Given any smooth test function $\zeta$ supported on the disk, we choose $\boldsymbol X'=(\zeta/\varpi_0)\boldsymbol e_{n-1}$ there and extend it smoothly with compact support. This is possible because $\varpi_0>0$ on the disk. The resulting identity is $\langle\partial_t Z^++\partial_t Z^-,\zeta\rangle=0$. To read it in the reflected coordinates, we differentiate $T_Z(x',t)=Z^+(x',t)-Z^-(x',-t)$. The two minus signs cancel, so the sum of the original derivatives is exactly $\partial_tT_Z$ on the upper side. This proves $\partial_tT_Z=0$ on $N_0$. Finally, the two open portions $C_0$ and $N_0$ of the plane meet along $E_0$. As in Step~3 of the proof of Lemma~\ref{lem:tangentialeq}, a logarithmic cutoff about this codimension-two plane has Dirichlet integral tending to zero on compact sets. Since $Z$ has finite local energy, cutoff and density extend the mixed weak formulation to tests of zero trace on $C_0$ whose support meets the edge.
\end{proof}

The affine pairs $L_k$ converge to $L$, so $W_k=Z_k-L_k$ converges weakly to $W=Z-L$. The reflected variables of $W$ are harmonic and satisfy
\begin{equation}\label{limit}
 \partial_t S_W=k_S\ \text{on }\Pi,\qquad
 T_W=\mathcal J\ \text{on }C_0,\qquad \partial_tT_W=k_T\ \text{on }N_0 ,
\end{equation}
where $k_S=-\partial_t S_L$, $k_T=-\partial_t T_L$, and $\mathcal J=-[L]$ on $\Pi$. The value estimate gives, for fixed dyadic $R$,
\[
 \|W\|_{L^\infty(B_R)}
 \le\liminf_{k\to\infty}\|W_k\|_{L^\infty(B_R)}
 \le C R^{3/2+\alpha},
\]
using local strong $L^2$ convergence and $R^{\vartheta_k}\to1$. Thus $|W(x)|\le C(1+|x|)^{3/2+\alpha}$.

\subsection{Convergence in the seminorm of the excess}
\begin{lemma}\label{secondcompact}
On each fixed closed half-ball $W_k$ is uniformly $C^{0,1/2}$ and, after extraction, converges to $W$ in $C^{0,\gamma}$ for every $0<\gamma<1/2$.
\end{lemma}
\begin{proof}
The weak limit and its boundary conditions are now known. To use the lower bound in \eqref{unit} we still need control of differences of values at arbitrarily close points. Near the moving contact boundary we obtain this control by summing changes of profiles. Farther away we estimate derivatives on a ball with fixed boundary conditions.

We fix $R\ge1$, increasing it by a fixed factor when working near its boundary, and we consider two points $x,\widetilde x$ on the same closed side, at distance $\varrho=|x-\widetilde x|$. Let $\rho=\dist(x,\Gamma_{0,k})$. We distinguish three regimes: $\rho\le4\varrho$ (Step~2), $\rho\ge K_R\varsigma_k$ with $\varrho\le\rho/4$ (Step~3), and $\rho<K_R\varsigma_k$ with $\varrho\le\rho/4$ (Step~4), where $K_R$ is a large constant. Step~1 contains an estimate for the comparison pairs used in Step~2.

\smallskip\noindent\emph{Step 1) Comparison pairs at different radii.} For $y\in\Gamma_{0,k}\cap B_R$ we claim
\begin{equation}\label{half}
 |m_{y,s}-m_k|_{1/2,B_{s/2}(y)}\le C_R\varsigma_k\qquad (s\le R).
\end{equation}
We compare consecutive comparison pairs in the dyadic sequence in Lemma~\ref{drift}. After normalizing lengths by $s_j$ and amplitudes by $c_{y,s_j}s_j^{3/2}$, their parameter difference is at most $C_R\varsigma_k$. The final assertion of Lemma~\ref{parameters} bounds the $1/2$-Hölder seminorm of the profile difference by $C_R\varsigma_k$ in these units. Multiplying by the amplitude factor and dividing by the square root of the length factor gives $C_R\varsigma_k c_{y,s_j}s_j$. The series $\sum_j c_{y,s_j}s_j$ is bounded independently of $k$ for large $k$. We restrict the seminorms to the final ball before summing, and include the last comparison with $s$ when $s$ is between dyadic radii. For the finitely many comparisons at larger radii the same seminorm on the fixed ball is at most $C_R\varsigma_k$, since the profiles and their parameter derivatives are defined there. The affine slopes are controlled by Lemma~\ref{drift}. This proves \eqref{half}.

\smallskip\noindent\emph{Step 2) Points close to $\Gamma_{0,k}$.} If $\rho\le4\varrho$, we choose a nearest point $y\in\Gamma_{0,k}$ and take $s=16\varrho$. Both points belong to $B_{s/2}(y)$, and
\[
 \begin{aligned}
 |W_k(x)-W_k(\widetilde x)|
 &\le \varsigma_k^{-1}|v_k-m_{y,s}|_{\gamma,B_s(y)}\varrho^\gamma\\
 &\quad +\varsigma_k^{-1}|m_{y,s}-m_k|_{1/2,B_{s/2}(y)}\varrho^{1/2}\\
 &\le C_R(\varrho^{3/2-\vartheta_k}+\varrho^{1/2})\qquad(\varrho\le1)
 \end{aligned}
\]
by \eqref{other} and \eqref{half}. For $\rho>0$, any two points in the same half of $B_\rho(x)$ also lie in $B_{2\rho}(y)$. Using the same estimate with $s=4\rho$ and their mutual distance at most $2\rho$ gives
\begin{equation}\label{osc}
 \osc_{B_\rho(x)^\pm} W_k\le C_R \rho^{1/2}.
\end{equation}
The estimates can be taken on the fixed enlarged ball $B_{32R}$ since $0\in\Gamma_{0,k}$ and $\rho\le R$ on $B_R$.

\smallskip\noindent\emph{Step 3) Points far from $\Gamma_{0,k}$: $\rho\ge K_R\varsigma_k$.}
We first determine the type of the section of the ball $B_{\rho/2}(x)$ with $\Pi$, and then use the equations satisfied by $Z_k$ there. The two inclusions in Lemma~\ref{drift} give $|\dist(x,E_k)-\rho|\le C_R\varsigma_k$. Thus $B_{\rho/2}(x)$ stays away from $E_k$ and contains no point of $\Gamma_{0,k}$. On its intersection with $\Pi$ the solution has the same contact or separation condition as the profile $P_k$ of $m_k$. Indeed the two portions of a larger disk outside the strip of width $C_R\varsigma_k$ about $E_k$ are convex and contain no boundary of the separated set. On the normal line through the projection of the origin onto $E_k$, we take the two points at distance $R/8$ from $E_k$. Lemma~\ref{regimes}, applied at $q_k$ on the larger ball, shows that one point belongs to the contact set and the other to the separated set. Since each portion is connected and contains no boundary point of the separated set, the same conclusion holds throughout that portion.

On this ball we use $Z_k=W_k+\ell_k/\varsigma_k=(v_k-P_k)/\varsigma_k$. Adding this affine pair removes both its trace jump and its contribution to the conormal data in contact. Its slopes are uniformly bounded. The rescaled flux of the exact density is
\[
 DF(b_k p)/b_k=2p+f_k(p),\qquad
 |f_k(p)|\le C b_k|p|^2,\quad |Df_k(p)|\le Cb_k|p|
\]
for the gradients in question. Subtraction of the profile equation gives
\[\sum_\pm\int w^\pm(2\nabla Z_k^\pm+f_k(\nabla v_k^\pm)/\varsigma_k)\cdot\nabla\xi^\pm=0.\]
Let $R_\Pi=\operatorname{diag}(1,\ldots,1,-1)$ be the reflection across $\Pi$, and write $\boldsymbol g^\pm=f_k(\nabla v_k^\pm)/\varsigma_k$, $Z^{\rm r}(x)=Z_k^-(R_\Pi x)$ and $\boldsymbol g^{\rm r}(x)=R_\Pi \boldsymbol g^-(R_\Pi x)$. In separation we may test on either side independently. In the upper half-ball this gives, in the weak sense,
\[
 (2\nabla Z_k^++\boldsymbol g^+)\cdot \boldsymbol e_n=(2\nabla Z^{\rm r}+\boldsymbol g^{\rm r})\cdot \boldsymbol e_n=0\quad\text{on }\Pi .
\]
On a contact disk let $S=w^+Z_k^++w^-Z^{\rm r}$ and $T=Z_k^+-Z^{\rm r}$. Using equal reflected tests for the sum and zero-trace tests for the difference gives
\[
 \begin{aligned}
 \operatorname{div}(2\nabla S+w^+\boldsymbol g^++w^-\boldsymbol g^{\rm r})&=0,
 & (2\nabla S+w^+\boldsymbol g^++w^-\boldsymbol g^{\rm r})\cdot \boldsymbol e_n&=0\quad\text{on }\Pi,\\
 \operatorname{div}(2\nabla T+\boldsymbol g^+-\boldsymbol g^{\rm r})&=0,
 &T&=0\quad\text{on }\Pi .
 \end{aligned}
\]
The last boundary condition follows from $[Z_k]=0$.
To estimate the right-hand sides $\boldsymbol g^\pm$, we choose $3/4\le\beta'<1$. Lemma~\ref{holder} bounds $[v_k]_{\beta'}$ on larger fixed half-balls by $C_R$. Lemma~\ref{single}, with any fixed $0<\beta<1$, gives on a slightly smaller ball
\[
 \|\nabla v_k\|_\infty+\rho^\beta[\nabla v_k]_\beta\le C_R \rho^{\beta'-1}.
\]
In contact one can use a common constant at a point of the interface, since the traces agree. In separation constants may be chosen separately. The corresponding scaled norm of $f_k(\nabla v_k)/\varsigma_k$ is at most $C_R(b_k/\varsigma_k)\rho^{2\beta'-2}$. The flat boundary estimates for Poisson's equation with a Hölder continuous field in divergence form \cite{GT}, together with \eqref{osc}, now give
\begin{equation}\label{schauder}
 \|\nabla W_k\|_\infty+\rho^\beta[\nabla W_k]_\beta
 \le C_R\{\rho^{-1/2}+1+(b_k/\varsigma_k)\rho^{2\beta'-2}\}
\end{equation}
on $B_{\rho/4}(x)$ on each side, reducing the numerical radius if necessary. Since $2\beta'-2\ge-1/2$ and $b_k/\varsigma_k\to0$, this gives the $1/2$-Hölder estimate at distances $\varrho\le\rho/4$.

\smallskip\noindent\emph{Step 4) Points at intermediate distance: $\rho<K_R\varsigma_k$.} On $B_\rho(x)$ the distance to $E_k$ is at most $C_R\varsigma_k$. The profile gradient is bounded there by $C_R\sqrt{\varsigma_k}$, and the affine slopes by $C_R\varsigma_k$. Thus
\[
 \osc_{B_\rho(x)^\pm}v_k
 \le \osc_{B_\rho(x)^\pm}m_k+\varsigma_k\osc_{B_\rho(x)^\pm}W_k
 \le C_R\bigl(\rho\sqrt{\varsigma_k}+\varsigma_k\sqrt\rho\bigr).
\]
In contact one can subtract the common trace value at the interface, and in separation one may subtract different constants. Lemma~\ref{single} gives on the smaller ball
\[
 |\nabla v_k|\le C_R(\sqrt{\varsigma_k}+\varsigma_k \rho^{-1/2}),
 \qquad |\nabla W_k|\le C_R(\varsigma_k^{-1/2}+\rho^{-1/2}).
\]
For $\varrho\le\rho/4$, multiplying by $\varrho$ yields $|W_k(x)-W_k(\widetilde x)|\le C_R\varrho^{1/2}$, since $\rho<K_R\varsigma_k$.

\smallskip\noindent\emph{Step 5) Conclusion.} Steps~2--4 prove the local $1/2$-H\"older bound. The values at $0^\pm$ are zero, so a subsequence converges uniformly on compact sets on each side. Its limit is the weak limit $W$. Finally, by interpolation between the uniform convergence and the H\"older bound,
\[
 [W_k-W]_\gamma
 \le C\|W_k-W\|_\infty^{1-2\gamma}[W_k-W]_{1/2}^{2\gamma}
 \longrightarrow0
\]
on each fixed closed half-ball.
\end{proof}

\subsection{Classification of the limits}\label{ssec:class}
To classify the solutions of the mixed problem, first subtract the affine boundary data in \eqref{limit}. The resulting function has zero normal derivative on $N_0$, so its even reflection is harmonic across $N_0$. On $C_0$ it has zero trace. The closed half-hyperplane
\[
 \mathcal S=\overline{C_0}=\{t=0,\ x_{n-1}\le0\}
\]
is called the \emph{slit}. The reflected problem is posed in $\R^n\setminus \mathcal S$, with zero trace on both faces of $\mathcal S$. The boundary of $\mathcal S$ relative to $\Pi$ is the edge $E_0=\{t=x_{n-1}=0\}$. In dimension two the slit is the negative real half-axis, including the origin.

\begin{lemma}\label{slit}
Suppose $T$ is even in $t$, continuous, locally $H^1$, harmonic off $\mathcal S$ and zero on $\mathcal S$. If $|T(x)|\le C(1+|x|)^{3/2+\alpha}$ with $0<\alpha<1$, then $T$ is a linear combination of
\[
 U_{1/2}(x_{n-1},|t|),\quad
 x_iU_{1/2}(x_{n-1},|t|)\ (i\le n-2),\quad
 U_{3/2}(x_{n-1},|t|).
\]
\end{lemma}
\begin{proof}
The slit is invariant under translation along its edge. We first use this to show that the solution is affine in the variables $x''=(x_1,\ldots,x_{n-2})$. The remaining calculation takes place in a cut plane.

\smallskip\noindent\emph{Step 1) Estimates and a lower growth bound.} For any solution $\mathcal W$ of the same homogeneous boundary problem, its positive and negative parts are subharmonic. The mean value inequality and Caccioppoli with test $\chi^2\mathcal W$ give
\[
 \sup_{B_R}|\mathcal W|\le CR^{-n/2}\|\mathcal W\|_{L^2(B_{2R})},\qquad
 \|\nabla \mathcal W\|_{L^2(B_R)}\le CR^{-1}\|\mathcal W\|_{L^2(B_{2R})}.
\]
A nonzero such solution cannot grow more slowly than $R^{1/2}$ at infinity. Indeed the first Dirichlet eigenfunction on the sphere cut by $\mathcal S$ is the restriction of $U_{1/2}$, since it is positive there. Its eigenvalue corresponds to homogeneity $1/2$. Expanding in the Dirichlet eigenfunctions on the cut sphere gives radial powers $r^\kappa$ with $\kappa(\kappa+n-2)$ the eigenvalue. Local finite energy excludes the negative radial powers. Orthogonality on spheres then gives the lower growth bound for any nonzero coefficient. Equivalently one may use Almgren monotonicity on this cone.

\smallskip\noindent\emph{Step 2) Dependence on the variables along the edge.}
For a vector $y\in E_0$ let $\Delta_y\mathcal W(x)=\mathcal W(x+y)-\mathcal W(x)$; since the slit is invariant under translations by $y$, $\Delta_yT$ solves the same problem. For $|y|\le R$ the fundamental theorem of calculus and Caccioppoli give
\[
 \|\Delta_y T\|_{L^2(B_{2R})}
 \le |y|\|\nabla T\|_{L^2(B_{3R})}
 \le C|y|R^{-1}\|T\|_{L^2(B_{6R})}.
\]
By the supremum bound above, $\sup_{B_R}|\Delta_yT|\le C|y|R^{-1}\sup_{B_{6R}}|T|$. Applying the estimate twice, for $y,y'\in E_0$,
\[
 \sup_{B_R}|\Delta_{y'}\Delta_yT|
 \le C|y||y'|R^{-2}\sup_{B_{36R}}|T|
 \le C_{y,y'}R^{\alpha-1/2}\qquad (R\ge\max(1,|y|,|y'|)).
\]
If one such second difference were nonzero, its growth at infinity would be at least of order $R^{1/2}$ by Step~1. This contradicts $\alpha-1/2<1/2$. Consequently all second differences along the edge vanish. Continuity gives
\[
 T(x'',x_{n-1},t)=T_0(x_{n-1},t)+\sum_{i=1}^{n-2}x_i T_i(x_{n-1},t).
\]
Here $T_0$ has growth at most $(1+R)^{3/2+\alpha}$ and each $T_i$ has growth at most $(1+R)^{1/2+\alpha}$ by the first-difference estimate.

\smallskip\noindent\emph{Step 3) The planar problem.} For each planar coefficient, we set $z=x_{n-1}+it=\upsilon^2$ with $\operatorname{Re}\upsilon>0$. The pullback is harmonic in the right half-plane and vanishes on the imaginary axis. Odd reflection in that axis gives an entire harmonic function. The point $\upsilon=0$ is removable by continuity. The even symmetry in $t$ gives even symmetry in $\operatorname{Im}\upsilon$. Polynomial growth thus leaves only the terms $\operatorname{Re}\upsilon^j$ with odd $j$. For $T_i$ the degree is bounded by $1+2\alpha<3$, and for $T_0$ by $3+2\alpha<5$. Since $\operatorname{Re}\upsilon^j=\operatorname{Re}z^{j/2}$ on the slit domain, the terms are precisely those in the statement. In dimension two there are no $x''$ variables and only this planar calculation is needed.
\end{proof}

\begin{proof}[Conclusion of the proof of Theorem~\ref{decay}]
We first identify $W$, and then compare it with the parameter derivatives of the profiles.

\smallskip\noindent\emph{Step 1) Identification of $W$.} We use \eqref{limit}. The function $S_W-k_St$ extends evenly to an entire harmonic function. It is affine because its growth exponent is $3/2+\alpha<2$. The even reflection of $T_W-\mathcal J(x')-k_Tt$ satisfies Lemma~\ref{slit}, so it is a linear combination of $U_{1/2}$, $x_iU_{1/2}$ and $U_{3/2}$. These terms correspond respectively to differentiating the $T$ component of the profile in the offset, orientation and amplitude parameters. In tangential coordinates with $\boldsymbol e=\boldsymbol e_{n-1}$, the offset and orientation derivatives of the argument are $-1$ and $x_i$, and $\partial_1 U_{3/2}=\frac32 U_{1/2}$. Reconstructing the pair by $U=(S+w^-T)/\Lambda$ and $V=(S-w^+T)/\Lambda$ therefore writes $W$ as an affine pair plus a parameter derivative.

\smallskip\noindent\emph{Step 2) A better comparison pair.} We now use the lower bound in \eqref{unit}. We fix any sum $\mathcal A=L_*+D_\vartheta P_{\vartheta_*}[\dot\vartheta]$ of this type and set $\mathcal A_k=L_*+D_\vartheta P_{\vartheta_k}[\dot\vartheta]$ in convergent local parameter coordinates. We define the admissible comparison
\[
 m'_k=\ell_k+\varsigma_k L_*+P_{\vartheta_k+\varsigma_k\dot\vartheta}.
\]
By \eqref{profiletaylor},
\[
 |m'_k-m_k-\varsigma_k \mathcal A_k|_{\gamma,B_1}
 \le C_{\mathcal A}\varsigma_k^{3/2-\gamma}.
\]
Since $|v_k-m'_k|_{\gamma,B_1}\ge\varsigma_k$, the triangle inequality gives
\[
 |W_k-\mathcal A_k|_{\gamma,B_1}\ge 1-C_{\mathcal A}\varsigma_k^{1/2-\gamma}.
\]
Lemma~\ref{secondcompact} gives $W_k\to W$ in this seminorm, and the parameter differential is continuous in the same seminorm, so $|W-\mathcal A|_{\gamma,B_1}\ge1$. The classification above allows $\mathcal A=W$, which gives $0\ge1$. The sequence chosen under the negation of the decay estimate cannot exist.
\end{proof}

\section{Proof of the main result and the frequency criterion}\label{sec:mainproof}
We first deduce Theorem~\ref{main} from Theorems~\ref{decay} and~\ref{geometry}. Then we prove a quantitative form of Corollary~\ref{criterion}, in which the frequency at a single radius gives a neighbourhood of regular branch points, and we deduce Corollary~\ref{criterion} from it.

\begin{proof}[Proof of Theorem~\ref{main}]
To apply Theorem~\ref{geometry} with the same radius at every centre, we observe that $d(q)\ge1/4$ on $B'_{1/4}$. Theorem~\ref{decay} therefore gives
\[
 \mathcal E(q,r)\le C\bigl(r/d(q)\bigr)^\alpha
 \le C4^\alpha r^\alpha,\qquad
 q\in\G\cap B'_{1/4},\quad 0<r\le1/32 .
\]
We choose $r_0\le1/32$ so that $C4^\alpha r_0^\alpha$ meets the smallness requirement of Theorem~\ref{geometry}. That theorem identifies the local branch set and gives the expansion \eqref{expansion}. Corollary~\ref{gap} gives the opening in the original coordinates and its sharpness for the two sheets. The argument in Section~\ref{sec:endpoint} gives the endpoint regularity of the branching set and of $\boldsymbol e^\sharp$.
\end{proof}

\begin{proposition}[Quantitative form of Corollary~\ref{criterion}]\label{quantcriterion}
Let $u$ be a local minimizer and choose $\alpha$ as in Theorem~\ref{main}. We fix $0<\eta_*<1/2$. There are constants $\delta_*,\tau_*>0$, depending only on $\eta_*,n,\lambda_\pm,\alpha$ and the bounds in (H), with the following property. Let $q\in\G$ and let $r_0$ be a radius for which the coordinates at $q$ and the quantities below are defined. If $H_q(r_0)>0$ and
\[
 \omega_q(2r_0)+\sigma_q(2r_0)\le\delta_*,\qquad
 N_q(r_0)\le3/2+\eta_*,
\]
then $N_q(0+)=3/2$ and the conclusions of Theorem~\ref{main} hold in $B_{\tau_*r_0}(q)$. Conversely, if $N_q(0+)=3/2$, the hypotheses hold for all sufficiently small $r_0$.
\end{proposition}

\begin{proof}
The proof has three steps. We first show that the frequency stays between $3/2$ and a number smaller than $2$, so that $N_q(0+)=3/2$. Then we show by compactness that the deviation is close to a profile at some radius comparable to $r_0$, so that Definition~\ref{flat} holds there. Finally Theorem~\ref{main} applies at that radius.

\smallskip\noindent\emph{Step 1) The frequency.} Proposition~\ref{freq}(b) applies with $1+N_q(r_0)\le3$ once $\delta_*$ is sufficiently small. We also choose $\delta_*$ so that $C\delta_*<(1/2-\eta_*)/2$ in \eqref{Nbound}. Then $N_q(0+)\le3/2+\eta_*+C\delta_*<2$, and Corollary~\ref{blow} gives $N_q(0+)=3/2$. At every smaller radius the frequency lies between $3/2-C\delta_*$ and $3/2+\eta_*+C\delta_*<2$.

\smallskip\noindent\emph{Step 2) Closeness to a profile at a comparable radius.} We prove the existence of $\tau>0$ such that the approximation of Definition~\ref{flat} holds at some $\rho\in[\tau r_0,r_0/2]$. We argue by contradiction, and suppose that this conclusion were false for arbitrarily small choices of $\delta_*$. Then there would be centres $q_j$ and radii $r_j$ satisfying the frequency hypothesis and
\[
 \omega_{q_j}(2r_j)+\sigma_{q_j}(2r_j)\le1/j
\]
for which the required approximation fails at every $\rho\in[r_j/j,r_j/2]$. We define
\[
 s_j=r_j/2,\qquad v_j(x)=\frac{\varphi^{(q_j)}(s_jx)}{h_{q_j}(s_j)}.
\]
The height estimate and Lemmas~\ref{compact} and \ref{holder} give strong local $H^1$ convergence and locally uniform convergence on each closed side of $B_2$. The limit $v$ is a quadratic minimizer with $\sum_\pm\int_{\partial^\pm B_1}w^\pm(v^\pm)^2=1$. The rescaling identity and \eqref{Hbound} give positive height at each radius $0<s<1$ and
\[
 N_v(s)=\lim_j N_{q_j}(s_js)\in[3/2,\,3/2+\eta_*].
\]
The quadratic frequency is nondecreasing. Hence its limit at zero is in the same interval. The blow-up argument of Corollary~\ref{blow}, using the exact quadratic identities, gives a nonzero homogeneous quadratic minimizer at some sequence of scales $s\downarrow0$. Proposition~\ref{class} identifies it as a degree $3/2$ profile. By Lemma~\ref{holder} this convergence is uniform on the two closed halves of $\overline Q_1$.

Let $\mathcal E_{\rm flat}(f)$ denote the infimum over tangential rotations of the $L^\infty(Q_1)$ distance between $f/\|f\|_{L^\infty(Q_1)}$ and $c_0P_0$. We choose a fixed admissible scale $s\in(0,1/2)$ from the blow-up sequence, small enough that $\mathcal E_{\rm flat}(v(s\,\cdot))<\bar\eta/2$. Then
\[
 \mathcal E_{\rm flat}(v_j(s\,\cdot))<\bar\eta
\]
for all large $j$. At the physical scale $\rho_j=ss_j$, the gradient bound on $Q_2$ is at most $1/j$ and $\rho_j\in[r_j/j,r_j/2]$ for large $j$. Both requirements of Definition~\ref{flat} hold, contradicting the choice of the sequence.

\smallskip\noindent\emph{Step 3) Conclusion.} Applying Theorem~\ref{main} at the resulting radius $\rho\ge\tau r_0$ gives the asserted neighbourhood, with $\tau_*$ equal to $\tau$ times the fixed relative size of the neighbourhood in Theorem~\ref{main}. Conversely, if $N_q(0+)=3/2$, the frequency bound holds at all sufficiently small radii because $\eta_*>0$, and (H.2) gives $\omega_q(2r)+\sigma_q(2r)\to0$.
\end{proof}

\begin{proof}[Proof of Corollary~\ref{criterion}]
We fix $q\in\mathcal R$. Its frequency is $3/2$ by Proposition~\ref{freq} and Corollary~\ref{blow}. We choose $r_0$ so small that $N_q(r_0)<3/2+\eta_*$ and that the smallness condition on $\omega_p+\sigma_p$ holds uniformly for nearby $p\in\G$. This uniform choice follows from (H.2), since both gradients of the deviation vanish at each such centre. At fixed $r_0$ the heights and energies depend continuously on the centre. In continuously chosen orthonormal frames the inverse functions and their first derivatives converge on each closed half-ball by (H.2). Thus $H_p(r_0)>0$ and $N_p(r_0)<3/2+\eta_*$ for all such $p$ close to $q$. Proposition~\ref{quantcriterion} gives $N_p(0+)=3/2$ there. Hence $\mathcal R$ agrees locally with $\G$, which Theorem~\ref{main} identifies in this neighbourhood with the $C^{1,\alpha}$ branching set.
\end{proof}

\section{The tangent plane to the regular branching set}\label{sec:endpoint}

We now prove the $C^{1,1/2}$ assertion in Corollary~\ref{criterion}. In dimension two the regular branch points are isolated, and there is nothing to prove. We therefore assume $n\ge3$.

Let us first reduce the statement to an estimate for the direction $\boldsymbol e^\sharp$ of Theorem~\ref{main}. At each $q\in\mathcal R$ the tangent space to the branching set is the orthogonal complement of two unit vectors: the common upward normal $\boldsymbol\nu(q)$ to the two sheets, and the vector $\boldsymbol e^\sharp(q)$, which lies in their common tangent plane and is perpendicular to $T_q\mathcal R$. Thus
\[
 T_q\mathcal R=\{\boldsymbol\nu(q),\boldsymbol e^\sharp(q)\}^{\perp}.
\]
Remark~\ref{rem:optimal} shows that $\boldsymbol\nu$ is $1/2$-H\"older along $\mathcal R$. It therefore suffices to prove that, for $p,q\in\mathcal R$ sufficiently close to each other,
\begin{equation}\label{endpointgoal}
 |\boldsymbol e^\sharp(p)-\boldsymbol e^\sharp(q)|\le C|p-q|^{1/2}.
\end{equation}
Theorem~\ref{geometry} gives this estimate only with an exponent $\alpha<1/2$. The restriction comes from the proof of Theorem~\ref{decay}, which requires $3/2+\alpha<2$: at quadratic growth the limiting remainder may contain a harmonic polynomial of degree two, which is not a derivative of a profile with respect to its parameters. To reach the exponent $1/2$ we use a different argument, based on derivatives of the deviation along the branching set.

Before giving the proof, we explain heuristically why \eqref{endpointgoal} holds. The leading term $c(q)\Phi(x'\cdot \boldsymbol e(q),t)$ in \eqref{expansion} depends on $x'$ only through $x'\cdot \boldsymbol e(q)$, so it is constant along the directions of $\Pi$ orthogonal to $\boldsymbol e(q)$, which are the directions tangent to $\mathcal R$ at $q$. Hence, if $\boldsymbol\tau$ is a unit vector tangent to $\mathcal R$ at $q$, then $\boldsymbol\tau\cdot \boldsymbol e(q)=0$, and the derivative of the leading term in the direction $\boldsymbol\tau$ vanishes:
\[
 \partial_{\boldsymbol\tau}\bigl(c(q)\Phi(x'\cdot \boldsymbol e(q),t)\bigr)
 =c(q)\,(\boldsymbol\tau\cdot \boldsymbol e(q))\,\partial_1\Phi(x'\cdot \boldsymbol e(q),t)=0 .
\]
Therefore $\partial_{\boldsymbol\tau}\varphi^{(q)}$ coincides with the derivative along $\boldsymbol\tau$ of the remainder $\varphi^{(q)}-c(q)\Phi(x'\cdot \boldsymbol e(q),t)$ in \eqref{expansion}. We shall prove that this derivative grows at most linearly: its root mean square on half-balls of radius $r$ about $q$ is $O(r)$. By contrast, to leading order the derivative in the direction $\boldsymbol e(q)$ is a nonzero multiple of $U_{1/2}$ on each side, by Definition~\ref{profile}, hence of size $r^{1/2}$ at the same scale. Now let $p\in\mathcal R$ be at distance $d$ from $q$, and look at $\boldsymbol\tau$ in the coordinates at $p$. If $\boldsymbol e^\sharp(p)$ and $\boldsymbol e^\sharp(q)$ differ, then $\boldsymbol\tau$ has a component of size comparable with $|\boldsymbol e^\sharp(p)-\boldsymbol e^\sharp(q)|$ along $\boldsymbol e(p)$. On half-balls of radius comparable with $d$ about $p$, the derivative $\partial_{\boldsymbol\tau}\varphi^{(p)}$ then contains this component multiplied by a function of size $d^{1/2}$. Since $\partial_{\boldsymbol\tau}\varphi^{(p)}$ is $O(d)$ there, the component should be $O(d^{1/2})$, which is \eqref{endpointgoal}.

The proof of \eqref{endpointgoal} makes this argument rigorous. It is divided into three steps, carried out in the three subsections of this section.
\begin{enumerate}
\item In Subsection~\ref{ssec:tangentialeq} we show that the tangential derivatives of the two components of the deviation satisfy a linear variational equation, with equal traces on the contact set (Lemma~\ref{lem:tangentialeq}). This is the only point where the minimality of $u$ is used, and the difficulty is that the minimality is expressed by a constrained problem.
\item In Subsection~\ref{ssec:growth} we compare these derivatives with solutions of the same problem with constant coefficients, and prove that their root mean square on half-balls of radius $r$ is at most $Cr$.
\item In Subsection~\ref{ssec:directions} we use this estimate at two nearby points of $\mathcal R$, as explained above, to prove \eqref{endpointgoal}.
\end{enumerate}

\smallskip\noindent\emph{Setting and notation.}
We fix a relatively compact neighbourhood $\mathcal N$ of a point of $\mathcal R$, small enough that $\mathcal R=\B=\G$ in $\mathcal N$; such a neighbourhood exists by Corollary~\ref{criterion}. All balls below are contained in a slightly larger neighbourhood with the same property. Let us fix $q\in\mathcal R\cap\mathcal N$; we use the coordinates at $q$. By the graph construction in the proof of Theorem~\ref{geometry}, the projection of $\mathcal R$ onto $\Pi$ is a $C^{1,\alpha}$ graph of dimension $n-2$. It divides $\Pi$ near the origin into the contact set, on one side, and the separated set, on the other. We denote by $\mathcal K$ the projected closed contact set, so that its relative boundary $\partial\mathcal K$ in $\Pi$ is the projection of $\mathcal R$.

As in Sections~\ref{sec:fixed} and~\ref{sec:order}, we write $\varphi^\pm$ for the restrictions of $\varphi^{(q)}$ to the two half-balls $B^\pm$, and $w^\pm=\lambda_\pm^2$ for the corresponding weights. By Proposition~\ref{exact}, the pair $(\varphi^+,\varphi^-)$ minimizes
\begin{equation}\label{endpointenergy}
 \sum_\pm\int_{B^\pm}w^\pm F(\nabla\varphi^\pm),\qquad F(p)=\frac{|p|^2}{1+p_n},
\end{equation}
among the pairs that coincide with it near $\partial B$, satisfy the constraint $[\varphi]=\varphi^+-\varphi^-\ge0$ on $\Pi$, and satisfy $1+\partial_t\varphi^\pm>0$, which is the condition that the inverse be Lipschitz on each side.

We shall use the following regularity of $\varphi^\pm$. By Remark~\ref{rem:optimal}, the two sheets are $C^{1,1/2}$ in $\mathcal N$, with uniform bounds. Each restriction $u^\pm$ is harmonic in its phase and vanishes on the corresponding sheet. Boundary Schauder estimates therefore give $u^\pm\in C^{1,1/2}$ up to the sheet, with uniform bounds, and (H.2) gives $\partial_nu^\pm\ge c_{\rm H}>0$. The height $X^{(q)}(x',t)$ is obtained by solving $u(x',X^{(q)})=\lambda_\pm t$ for the vertical variable, so the implicit function theorem gives $\varphi^\pm\in C^{1,1/2}(\overline{B^\pm})$, again with bounds independent of $q\in\mathcal R\cap\mathcal N$. Since $q\in\G$, formula~\eqref{grad} gives $\nabla\varphi^\pm(0)=0$. Consequently
\begin{equation}\label{endpointgradient}
 |\nabla\varphi^\pm(x)|\le C|x|^{1/2}\qquad\text{for }x\in\overline{B^\pm}\text{ and }|x|\text{ small}.
\end{equation}
Finally, $D^2F(0)=2I$. After shrinking $\mathcal N$, we may assume that the gradients $\nabla\varphi^\pm$ are so small that
\begin{equation}\label{endpointconvex}
 c\,I\le D^2F(p)\le C\,I
\end{equation}
on the segment joining any two of their values.

\subsection{Differentiation parallel to the fixed plane}\label{ssec:tangentialeq}

Let us fix a unit vector $\boldsymbol\tau\in T_q\mathcal R\subset\Pi$ and set
\[
 \Theta^\pm=\partial_{\boldsymbol\tau}\varphi^\pm,\qquad \Theta=(\Theta^+,\Theta^-).
\]
We want to show that $\Theta$ solves a linear problem, obtained by differentiating along $\boldsymbol\tau$ the Euler--Lagrange equation of \eqref{endpointenergy}. This equation, however, holds only for variations of both signs, and the constraint $[\varphi]\ge0$ allows them only in two situations: over a disk of contact, for tests with equal traces, and over a disk of separation, for arbitrary tests. Away from $\partial\mathcal K$ we are therefore in the situation of Lemma~\ref{single}, and its argument applies without changes. The new point is that we need the linear equation also for tests whose support meets $\partial\mathcal K$, where the contact set changes. The tests are the pairs in
\[
 \mathcal Z=\bigl\{\zeta=(\zeta^+,\zeta^-):\ \zeta^\pm\in H^1(B^\pm_{r_1}),\ \operatorname{supp}\zeta^\pm\Subset B_{r_1},\ \zeta^+=\zeta^- \text{ on }\mathcal K\bigr\},
\]
where $r_1>0$ is a fixed radius for which the chart at $q$ is defined, and the equality on $\mathcal K$ is understood in the trace sense.

\begin{lemma}\label{lem:tangentialeq}
The functions $\Theta^\pm$ belong to $H^1(B^\pm_r)$ for every $r<r_1$, their traces agree on $\mathcal K$, and
\begin{equation}\label{endpointweak}
 \sum_{\pm}\int_{B^\pm} A^\pm\nabla\Theta^\pm\cdot\nabla\zeta^\pm=0
 \quad\text{for every }\zeta\in\mathcal Z,
 \qquad A^\pm=w^\pm D^2F(\nabla\varphi^\pm).
\end{equation}
\end{lemma}

\begin{proof}
The proof has three steps. First we bound the tangential difference quotients of $\varphi$ in $H^1$, by comparing $\varphi$ with its translates. Then we differentiate the Euler--Lagrange equation away from $\partial\mathcal K$. Finally we extend the identity to tests whose support meets $\partial\mathcal K$, using that this set has zero $H^1$ capacity.

\smallskip\noindent\emph{Step 1) An $H^1$ bound for tangential difference quotients.}
For $h\in\R$ small, we set
\[
 \varphi^\pm_h(x)=\varphi^\pm(x+h\boldsymbol\tau),\qquad
 \Delta_h\varphi^\pm=\frac{\varphi^\pm_h-\varphi^\pm}{h},
\]
in analogy with the difference quotients $\Delta_h^i$ in the proof of Lemma~\ref{single}. Here $h$ is the step of the difference quotient; since the heights $h_q(r)$ of Section~\ref{sec:order} play no role in this section, there is no conflict with that notation. The translated pair $(\varphi^+_h,\varphi^-_h)$ minimizes \eqref{endpointenergy} among the same class of competitors, in the translated ball. Indeed, the translation by $h\boldsymbol\tau$ maps each half-space $\{\pm t>0\}$ and the plane $\Pi$ onto themselves, because $\boldsymbol\tau\in\Pi$. The weights $w^\pm$ are constant and the density $F$ does not depend on $x$, so the energy is invariant. Finally, the constraint $[\cdot]\ge0$ on $\Pi$ and the conditions $1+\partial_t(\cdot)^\pm>0$ are pointwise conditions, and they are preserved by the translation.

We now compare $\varphi$ and $\varphi_h$ with two interpolations between them. We fix a smooth cutoff $\chi$ with compact support in $B_{r_1/2}$, $0\le\chi\le1$, and we take $|h|<r_1/4$. For $0\le s\le1$ consider the pairs
\[
 \varphi+s\chi^2(\varphi_h-\varphi),\qquad
 \varphi_h+s\chi^2(\varphi-\varphi_h).
\]
Both are admissible for $s$ small. The difference of the traces of the first pair is
\[
 (1-s\chi^2)[\varphi]+s\chi^2[\varphi_h]\ge0
 \qquad\text{on }\Pi,
\]
a convex combination of two nonnegative functions, and the same computation applies to the second pair with $\varphi$ and $\varphi_h$ interchanged. The conditions $1+\partial_t(\cdot)^\pm>0$ hold with a positive lower bound at $s=0$, and the perturbations are Lipschitz, so they persist for $s$ small. Minimality of $\varphi$ and of $\varphi_h$ gives that the derivatives of the energy at $s=0^+$ are nonnegative:
\[
 \sum_\pm\int_{B^\pm} w^\pm DF(\nabla\varphi^\pm)\cdot\nabla\bigl(\chi^2(\varphi^\pm_h-\varphi^\pm)\bigr)\ge0,
 \qquad
 -\sum_\pm\int_{B^\pm} w^\pm DF(\nabla\varphi^\pm_h)\cdot\nabla\bigl(\chi^2(\varphi^\pm_h-\varphi^\pm)\bigr)\ge0 .
\]
We add the two inequalities and divide by $h^2$. As in Section~\ref{sec:fixed}, let $\boldsymbol J^\pm=w^\pm DF(\nabla\varphi^\pm)$ denote the flux on each side, and let $\Delta_h\boldsymbol J^\pm$ be its difference quotient. We obtain $\sum_\pm\int_{B^\pm}\Delta_h\boldsymbol J^\pm\cdot\nabla(\chi^2\Delta_h\varphi^\pm)\le0$. We expand $\nabla(\chi^2\Delta_h\varphi^\pm)=\chi^2\nabla\Delta_h\varphi^\pm+2\chi\,\Delta_h\varphi^\pm\nabla\chi$ and keep the first term on the left:
\begin{equation}\label{dqinequality}
 \sum_\pm\int_{B^\pm}\chi^2\, \Delta_h\boldsymbol J^\pm\cdot\nabla \Delta_h\varphi^\pm
 \le -2\sum_\pm\int_{B^\pm}\chi\, \Delta_h\varphi^\pm\, \Delta_h\boldsymbol J^\pm\cdot\nabla\chi .
\end{equation}
By the mean value theorem,
\[
 \Delta_h\boldsymbol J^\pm=A_h^\pm\nabla\Delta_h\varphi^\pm,\qquad A_h^\pm=w^\pm\,\overline{D^2F}{}^\pm_h ,
\]
where $\overline{D^2F}{}^\pm_h$ denotes the average of $D^2F$ on the segment joining $\nabla\varphi^\pm$ and $\nabla\varphi^\pm_h$; the matrices $A_h^\pm$ play the role of the matrices with the same name in the proof of Lemma~\ref{single}. Thus \eqref{endpointconvex} gives
\[
 \Delta_h\boldsymbol J^\pm\cdot\nabla \Delta_h\varphi^\pm\ge c|\nabla \Delta_h\varphi^\pm|^2,\qquad
 |\Delta_h\boldsymbol J^\pm|\le C|\nabla \Delta_h\varphi^\pm| .
\]
We use these bounds in \eqref{dqinequality} and absorb the gradient on the right by Young's inequality:
\begin{equation}\label{dqbound}
 \sum_\pm\int_{B^\pm}w^\pm\chi^2|\nabla\Delta_h\varphi^\pm|^2
 \le C\sum_\pm\int_{B^\pm} w^\pm|\nabla\chi|^2|\Delta_h\varphi^\pm|^2 .
\end{equation}
The right-hand side is bounded independently of $h$, since $|\Delta_h\varphi^\pm|\le\sup|\nabla\varphi^\pm|$. Since $\varphi^\pm$ is $C^1$, the quotients $\Delta_h\varphi^\pm$ converge uniformly to $\Theta^\pm$ as $h\to0$. By \eqref{dqbound} they also converge weakly in $H^1$ on the set where $\chi=1$, and the limit is $\Theta^\pm$. Thus $\Theta^\pm\in H^1(B^\pm_r)$ for every $r<r_1$.

\smallskip\noindent\emph{Step 2) Equal traces and the equation away from $\partial\mathcal K$.}
In the interior of $\mathcal K$ the traces of $\varphi^+$ and $\varphi^-$ coincide. Since $\boldsymbol\tau$ is parallel to $\Pi$, so do their derivatives along $\boldsymbol\tau$, that is, the traces of $\Theta^+$ and $\Theta^-$. The set $\partial\mathcal K$ is a $C^{1,\alpha}$ graph of dimension $n-2$, hence it has zero $(n-1)$-dimensional measure. Therefore $\Theta^+=\Theta^-$ almost everywhere on $\mathcal K$.

To obtain \eqref{endpointweak} we first write the Euler--Lagrange equation of \eqref{endpointenergy}. Let $B'\subset\Pi$ be an open disk that does not meet $\partial\mathcal K$, and let $\zeta$ be a pair of smooth functions on the two closed half-balls, supported in a ball centred on $B'$ whose intersection with $\Pi$ lies in $B'$. If $B'$ lies in the contact set, we require $\zeta^+=\zeta^-$ on $B'$; then $[\varphi+s\zeta]=0$ on $B'$ for both signs of $s$. If $B'$ lies in the separated set, $[\varphi]$ has a positive minimum on the support of $\zeta$, and $[\varphi+s\zeta]>0$ for both signs of $s$ small. In both cases the derivative of the energy at $s=0$ vanishes:
\begin{equation}\label{tangentialEL}
 \sum_\pm\int_{B^\pm} w^\pm DF(\nabla\varphi^\pm)\cdot\nabla\zeta^\pm=0 .
\end{equation}
The same identity holds for smooth tests supported in either open half-ball, since there the constraint plays no role.

We now differentiate \eqref{tangentialEL} along $\boldsymbol\tau$, as in the proof of Lemma~\ref{single}. For $|h|$ small the translated test $\zeta(\cdot-h\boldsymbol\tau)$ satisfies the same conditions, so \eqref{tangentialEL} holds for it. After the change of variables $x\mapsto x+h\boldsymbol\tau$ this gives $\sum_\pm\int_{B^\pm} w^\pm DF(\nabla\varphi^\pm_h)\cdot\nabla\zeta^\pm=0$. We subtract \eqref{tangentialEL}, divide by $h$ and use the identity $\Delta_h\boldsymbol J^\pm=A_h^\pm\nabla\Delta_h\varphi^\pm$ of Step~1:
\[
 \sum_\pm\int_{B^\pm} A_h^\pm\nabla\Delta_h\varphi^\pm\cdot\nabla\zeta^\pm=0 .
\] As $h\to0$, the matrices $A_h^\pm$ converge uniformly to $A^\pm$, because $\nabla\varphi^\pm$ is uniformly continuous, while $\nabla\Delta_h\varphi^\pm$ converges weakly in $L^2$ to $\nabla\Theta^\pm$ by Step~1. Passing to the limit gives \eqref{endpointweak} for these tests.

\smallskip\noindent\emph{Step 3) Removal of $\partial\mathcal K$.}
It remains to extend \eqref{endpointweak} from smooth tests supported away from $\partial\mathcal K$ to the whole space $\mathcal Z$. We do this in two stages.

First, let $\zeta\in\mathcal Z$ have support at positive distance from $\partial\mathcal K$. By a partition of unity we may assume that its support lies in one of the open half-balls, or in a ball centred on a disk of contact, or in a ball centred on a disk of separation. In the first and last cases smooth pairs are dense, with no condition on the traces. In the contact case the function equal to $\zeta^+$ on $B^+$ and to $\zeta^-$ on $B^-$ belongs to $H^1$ of the full ball, because the two traces agree on the disk. Its mollifications, restricted to the two half-balls, are smooth pairs with equal traces on the disk, and they converge to $\zeta$ in $H^1$. Since $A^\pm$ is bounded and $\nabla\Theta^\pm\in L^2$, \eqref{endpointweak} passes to the limit.

Second, we remove the restriction on the support. The set $\partial\mathcal K$ is a $C^1$ submanifold of codimension two in $\R^n$, and such sets have zero $H^1$ capacity. Explicitly, for every integer $k\ge1$ let
\[
 \chi_k(x)=
 \begin{cases}
 0, & \dist(x,\partial\mathcal K)\le4^{-k},\\[2pt]
 \dfrac{\log\bigl(4^k\dist(x,\partial\mathcal K)\bigr)}{\log 2^k}, & 4^{-k}<\dist(x,\partial\mathcal K)<2^{-k},\\[8pt]
 1, & \dist(x,\partial\mathcal K)\ge2^{-k} .
 \end{cases}
\]
On a fixed ball, the points at distance at most $2^{-i}$ from $\partial\mathcal K$ form a set of volume at most $C4^{-i}$, because $\partial\mathcal K$ has codimension two. On the shell where this distance lies between $2^{-i-1}$ and $2^{-i}$, with $k\le i<2k$, we have $|\nabla\chi_k|\le 2^{i+1}/\log2^k$, so the shell contributes at most $C/k^2$ to $\int|\nabla\chi_k|^2$. Since there are $k$ such shells,
\[
 \int_{B_{r_1}}|\nabla\chi_k|^2\le\frac{C}{k}\longrightarrow0\qquad(k\to\infty).
\]
Now let $\zeta\in\mathcal Z$. We first truncate both components at the same levels: for an integer $j\ge1$ we set $\zeta^\pm_{(j)}=\max\{-j,\min\{j,\zeta^\pm\}\}$. Truncation commutes with traces, so $\zeta_{(j)}=(\zeta^+_{(j)},\zeta^-_{(j)})\in\mathcal Z$, and $\zeta_{(j)}\to\zeta$ in $H^1$ as $j\to\infty$. Then we multiply both components by the same function $\chi_k$. The pair $\chi_k\zeta_{(j)}$ still has equal traces on $\mathcal K$, its support is at positive distance from $\partial\mathcal K$, and
\[
 \|\nabla(\chi_k\zeta^\pm_{(j)})-\nabla\zeta^\pm_{(j)}\|_{L^2}
 \le \|(1-\chi_k)\nabla\zeta^\pm_{(j)}\|_{L^2}+j\|\nabla\chi_k\|_{L^2}\longrightarrow0
 \qquad(k\to\infty).
\]
The first term tends to zero by dominated convergence, since $\chi_k\to1$ off $\partial\mathcal K$, which has measure zero; the truncation is what makes the second term small. Applying \eqref{endpointweak} to $\chi_k\zeta_{(j)}$ by the first stage and letting first $k\to\infty$ and then $j\to\infty$ proves \eqref{endpointweak} for $\zeta$.
\end{proof}

All the constants in this subsection depend only on the bounds for $\varphi^\pm$ in $C^{1,1/2}$ and on \eqref{endpointconvex}. They are therefore uniform with respect to $q\in\mathcal R\cap\mathcal N$ and to the unit vector $\boldsymbol\tau\in T_q\mathcal R$.

\subsection{Growth of a derivative along the branching set}\label{ssec:growth}

Lemma~\ref{lem:tangentialeq} tells us that $\Theta$ solves a linear problem with variable coefficients and with equal traces on the contact set. In this subsection we use this problem to show that $\Theta$ grows at most linearly away from $q$. We measure the size of a pair $f=(f^+,f^-)$ on the half-balls of radius $r$ by the weighted root mean square
\[
 \|f\|_r=\Bigl(\sum_\pm\av_{B_r^\pm}w^\pm|f^\pm|^2\Bigr)^{1/2}.
\]
Since the two half-balls have the same volume, $\|f\|_{r/2}\le2^{n/2}\|f\|_r$ for every pair $f$.

\begin{lemma}\label{lem:growth}
There are $r_*>0$ and $C$ such that, for every $q\in\mathcal R\cap\mathcal N$, every unit vector $\boldsymbol\tau\in T_q\mathcal R$ and every $0<r\le r_*$,
\begin{equation}\label{endpointtang}
 \|\Theta\|_r=\|\partial_{\boldsymbol\tau}\varphi^{(q)}\|_r\le Cr .
\end{equation}
\end{lemma}

The estimate \eqref{endpointgradient} gives immediately the weaker bound $\|\Theta\|_r\le Cr^{1/2}$. Let us first describe the strategy by which this bound is improved. On each half-ball of radius $r$ we compare $\Theta$ with the solution $\mathcal H_r$ of the problem with constant coefficients and the same values on the spherical part of the boundary. By \eqref{endpointgradient}, the coefficients of the equation for $\Theta$ differ from constants by $O(r^\alpha)$ on $B_r$, and this makes $\Theta-\mathcal H_r$ smaller than $\Theta$ by the factor $r^\alpha$. The solutions of the problem with constant coefficients are sums of homogeneous pairs. All of them have degree at least one, and hence decay at least linearly, except for two: the constant pairs, of degree $0$, and the multiples of the derivative $\partial_{x_{n-1}}\Phi$ of the profile, of degree $1/2$. We show that the components of $\Theta$ along these two pairs vanish in the limit $r\to0$, because the derivative of the leading term in the direction $\boldsymbol\tau$ is zero. Summing the errors over dyadic radii then improves a bound $\|\Theta\|_r\le Cr^\beta$ to $\|\Theta\|_r\le Cr^{\min\{\beta+\alpha,1\}}$, and finitely many such improvements give \eqref{endpointtang}.

\begin{proof}[Proof of Lemma~\ref{lem:growth}]
We split the proof into six steps. In Step~1 we straighten the boundary of the contact set, so that the problem with constant coefficients is posed on a fixed domain. Step~2 contains the two bounds on $\Theta$ from which the argument starts. Steps~3 and~4 compare $\Theta$ with the solutions of the problem with constant coefficients and describe these solutions. Steps~5 and~6 carry out the improvement of the exponent.

\smallskip\noindent\emph{Step 1) Straightening the boundary of the contact set.}
After a rotation of the tangential coordinates we may assume that $\boldsymbol e(q)=\boldsymbol e_{n-1}$, and we write $x'=(x'',x_{n-1})$ with $x''\in\R^{n-2}$. Then $\boldsymbol\tau$ belongs to the span of $\boldsymbol e_1,\dots,\boldsymbol e_{n-2}$. As in the proof of Theorem~\ref{geometry}, near the origin the projection $\partial\mathcal K$ of $\mathcal R$ is a graph over the plane $\{x_{n-1}=0\}$ of $\Pi$:
\[
 \partial\mathcal K=\{x\in\Pi:\ x_{n-1}=\psi(x'')\},\qquad
 \psi\in C^{1,\alpha},\quad \psi(0)=0,\quad \nabla\psi(0)=0 .
\]
The gradient of $\psi$ vanishes at the origin because the tangent plane to $\partial\mathcal K$ at $0$ is the edge of the profile in \eqref{expansion}, which is orthogonal to $\boldsymbol e(q)$. Since $\boldsymbol e^\sharp(q)$ points towards the side where the two graphs separate, the contact set is $\mathcal K=\{x\in\Pi:\ x_{n-1}\le\psi(x'')\}$ near the origin.

We now straighten $\partial\mathcal K$ by the map
\[
 \Xi(x'',x_{n-1},t)=\bigl(x'',\,x_{n-1}-\psi(x''),\,t\bigr).
\]
It leaves $t$ unchanged, so it maps each half-space $\{\pm t>0\}$ and the plane $\Pi$ onto themselves. It maps $\mathcal K$ onto the closure of the half-plane $C_0=\{t=0,\ x_{n-1}<0\}$ of Lemma~\ref{cross}. Its Jacobian determinant is one, and its differential satisfies $|D\Xi(x)-I|=|\nabla\psi(x'')|\le C|x|^\alpha$. Finally, since $|\psi(x'')|\le C|x''|^{1+\alpha}$, we have $\Xi(B_r)\subset B_{2r}$ and $\Xi^{-1}(B_r)\subset B_{2r}$ for $r$ small. Let us set $\widetilde\Theta^\pm=\Theta^\pm\circ\Xi^{-1}$. The change of variables $y=\Xi(x)$ in \eqref{endpointweak}, with tests $\zeta=\widetilde\zeta\circ\Xi$, gives
\begin{equation}\label{endpointflat}
 \sum_\pm\int_{B^\pm}\widetilde A^\pm\nabla\widetilde\Theta^\pm\cdot\nabla\widetilde\zeta^\pm=0,
 \qquad
 \widetilde A^\pm=\bigl(D\Xi\,A^\pm D\Xi^T\bigr)\circ\Xi^{-1},
\end{equation}
for every pair $\widetilde\zeta$ of compact support with $\widetilde\zeta^+=\widetilde\zeta^-$ on $C_0$. The new matrices are close to the constant matrices $2w^\pm I$. Indeed $A^\pm(0)=w^\pm D^2F(0)=2w^\pm I$, and by \eqref{endpointgradient} we have $|A^\pm(x)-2w^\pm I|\le C|\nabla\varphi^\pm(x)|\le C|x|^{1/2}$. Together with the bound on $D\Xi-I$ and $\alpha<1/2$, this gives
\begin{equation}\label{endpointmatrix}
 \|\widetilde A^\pm-2w^\pm I\|_{L^\infty(B_r^\pm)}\le Cr^\alpha .
\end{equation}
Since $\Xi$ and its inverse map balls of radius $r$ into balls of radius $2r$ and preserve volume, $\|\widetilde\Theta\|_r\le 2^{n/2}\|\Theta\|_{2r}$ and $\|\Theta\|_r\le 2^{n/2}\|\widetilde\Theta\|_{2r}$. Therefore a bound of the form $Cr^\beta$ for one of the two pairs gives a bound of the same form for the other, and it suffices to prove \eqref{endpointtang} for $\widetilde\Theta$.

\smallskip\noindent\emph{Step 2) Two initial bounds.}
The argument starts from two bounds on $\Theta$ at small radii. The first is uniform with respect to $q$ and $\boldsymbol\tau$, the second is not.
\begin{enumerate}
\renewcommand{\labelenumi}{(\roman{enumi})}
\item Since $|\Theta^\pm(x)|\le|\nabla\varphi^\pm(x)|$, the estimate \eqref{endpointgradient} gives $\|\Theta\|_r\le Cr^{1/2}$.
\item For fixed $q$ and $\boldsymbol\tau$, $\|\Theta\|_r=o(r^{1/2})$ as $r\to0$. To see this, let us consider the rescaled deviations $\varphi_r^\pm(x)=r^{-3/2}\varphi^\pm(rx)$. By \eqref{expansion} they converge, uniformly on bounded sets, to the profile $c(q)\Phi(x_{n-1},t)$. Their gradients $\nabla\varphi_r^\pm(x)=r^{-1/2}\nabla\varphi^\pm(rx)$ are bounded by $C|x|^{1/2}$ and are $1/2$-H\"older with constant $C$, by the $C^{1,1/2}$ bound on $\varphi^\pm$. By the Arzel\`a--Ascoli theorem, every sequence $r_k\to0$ has a subsequence along which the gradients converge uniformly on $\overline{B_1^\pm}$, and the limit is necessarily the gradient of the profile. Since the profile does not depend on $x''$ and $\boldsymbol\tau$ belongs to the span of $\boldsymbol e_1,\dots,\boldsymbol e_{n-2}$, its derivative along $\boldsymbol\tau$ vanishes. Hence $r^{-1/2}\Theta^\pm(r\,\cdot)=\partial_{\boldsymbol\tau}\varphi_r^\pm\to0$ uniformly on $\overline{B_1^\pm}$, which is the claim.
\end{enumerate}
By Step~1, both bounds hold also for $\widetilde\Theta$.

\smallskip\noindent\emph{Step 3) Comparison with the problem with constant coefficients.}
In this step we assume that, for some $\beta\in[1/2,1)$ and some constant $C_\beta$,
\begin{equation}\label{endpointhyp}
 \|\widetilde\Theta\|_\varrho\le C_\beta\varrho^\beta\qquad\text{for }0<\varrho\le2r_* ,
\end{equation}
and we estimate the distance of $\widetilde\Theta$ from a solution of the problem with constant coefficients. For $0<r\le r_*$, let $\mathcal H_r=(\mathcal H_r^+,\mathcal H_r^-)$ minimize
\[
 \sum_\pm\int_{B_r^\pm}w^\pm|\nabla\mathcal H^\pm|^2
\]
among the pairs with $\mathcal H^\pm=\widetilde\Theta^\pm$ on the spherical part $\partial B_r\cap\{\pm t>0\}$ of the boundary of $B_r^\pm$, and with $\mathcal H^+=\mathcal H^-$ on $C_0\cap B_r$. The pair $\widetilde\Theta$ itself is admissible, so a minimizer exists by the direct method. It satisfies
\begin{equation}\label{endpointconstant}
 \sum_\pm\int_{B_r^\pm}2w^\pm\nabla\mathcal H_r^\pm\cdot\nabla\zeta^\pm=0
\end{equation}
for every pair $\zeta$ with zero trace on the spherical part of the boundary and with $\zeta^+=\zeta^-$ on $C_0$. In particular we can take $\zeta=\widetilde\Theta-\mathcal H_r$ both in \eqref{endpointconstant} and in \eqref{endpointflat}. Subtracting the two identities, we obtain
\[
 \sum_\pm\int_{B_r^\pm}2w^\pm|\nabla(\widetilde\Theta^\pm-\mathcal H_r^\pm)|^2
 =\sum_\pm\int_{B_r^\pm}\bigl(2w^\pm I-\widetilde A^\pm\bigr)\nabla\widetilde\Theta^\pm\cdot\nabla(\widetilde\Theta^\pm-\mathcal H_r^\pm).
\]
By \eqref{endpointmatrix} and the Cauchy--Schwarz inequality, the energy of the difference is controlled by the energy of $\widetilde\Theta$ with a factor $r^\alpha$:
\[
 \|\nabla(\widetilde\Theta-\mathcal H_r)\|_{L^2(B_r)}\le Cr^\alpha\|\nabla\widetilde\Theta\|_{L^2(B_r)},
\]
where the $L^2$ norm of a pair is the sum of the norms on the two half-balls. To bound the right-hand side we use the Caccioppoli inequality for \eqref{endpointflat}. It is obtained by testing \eqref{endpointflat} with $\chi^2\widetilde\Theta$, where $\chi=1$ on $B_r$, $\chi$ is supported in $B_{2r}$ and $|\nabla\chi|\le C/r$; this test is admissible because the traces of $\widetilde\Theta^\pm$ agree on $C_0$. Together with \eqref{endpointhyp} it gives
\[
 \|\nabla\widetilde\Theta\|_{L^2(B_r)}\le\frac Cr\|\widetilde\Theta\|_{L^2(B_{2r})}
 \le CC_\beta r^{n/2+\beta-1}.
\]
Finally, $\widetilde\Theta^\pm-\mathcal H_r^\pm$ vanishes on the spherical part of the boundary of $B_r^\pm$, so the Poincar\'e inequality bounds its $L^2$ norm by $Cr$ times the $L^2$ norm of its gradient. We combine the last three estimates and divide by $|B_r^\pm|^{1/2}$:
\begin{equation}\label{endpointerror}
 \|\widetilde\Theta-\mathcal H_r\|_r\le CC_\beta r^{\beta+\alpha}.
\end{equation}

\smallskip\noindent\emph{Step 4) Homogeneous solutions of the problem with constant coefficients.}
To understand the behaviour of $\mathcal H_r$ at smaller radii we decompose it into homogeneous pairs. As in the quadratic problem of Section~\ref{sec:order}, we bring the lower component into the upper half-space and take a weighted sum and a difference. For a pair $\mathcal H$ and $t>0$ let
\[
 S(x',t)=w^+\mathcal H^+(x',t)+w^-\mathcal H^-(x',-t),\qquad
 T(x',t)=\mathcal H^+(x',t)-\mathcal H^-(x',-t),
\]
where $\Lambda=w^++w^-$. By the identities of Section~\ref{sec:order}, the energy and the squared norm of $\mathcal H$ split into a part depending only on $S$ and a part depending only on $T$:
\[
 w^+|\nabla\mathcal H^+(x',t)|^2+w^-|\nabla\mathcal H^-(x',-t)|^2=\frac{|\nabla S|^2+w^+w^-|\nabla T|^2}{\Lambda},
\]
and the same identity holds for the squares of the functions. The constraint $\mathcal H^+=\mathcal H^-$ on $C_0$ reads $T=0$ on $C_0$ and involves $T$ alone. Therefore $\mathcal H$ solves the problem with constant coefficients if and only if $S$ and $T$ are harmonic in the upper half-ball, $S$ has zero normal derivative on $\Pi$, and $T$ vanishes on $C_0$ and has zero normal derivative on $N_0=\{t=0,\ x_{n-1}>0\}$, as in Proposition~\ref{polarized}.

We expand $S$ and $T$ in homogeneous solutions. Each of them is the product of $|x|^\kappa$ and of an eigenfunction of the Laplacian on the upper half of the unit sphere, extended as a function of $x/|x|$, with eigenvalue $\kappa(\kappa+n-2)$; moreover $\kappa\ge0$, because negative degrees have infinite energy near the origin. As in Section~\ref{sec:order}, $\kappa$ denotes a degree of homogeneity. For $S$ the boundary condition is of Neumann type on the whole equator; after even reflection, $S$ is harmonic in the ball, and its homogeneous terms are harmonic polynomials. Thus the only degree of $S$ below one is $\kappa=0$, given by the constants. For $T$ the boundary condition is of Dirichlet type on $C_0$ and of Neumann type on $N_0$. The function $U_{1/2}(x_{n-1},t)$ of Definition~\ref{profile} is positive in the upper half-space, vanishes on $C_0$ and has zero normal derivative on $N_0$; it satisfies the weak equation across the edge by the capacity argument in Step~3 of the proof of Lemma~\ref{lem:tangentialeq}. Its restriction to the sphere is therefore the first eigenfunction of the mixed problem, and the first degree is $\kappa=1/2$. The second eigenvalue of the mixed problem is at least the second eigenvalue of the Neumann problem on the half-sphere, by the min--max principle, because imposing zero trace on part of the equator restricts the space of admissible functions. The second Neumann eigenvalue is $n-1$, with eigenfunctions $x_1,\dots,x_{n-1}$, which corresponds to $\kappa=1$. Hence all the other degrees of $T$ are at least one.

We return to pairs by the inverse formulas $\mathcal H^+=(S+w^-T)/\Lambda$ and $\mathcal H^-(x',-t)=(S-w^+T)/\Lambda$. The homogeneous solutions of degree less than one are therefore the multiples of two pairs: the constant pair $\mathcal Q_0$, with $\mathcal Q_0^+=\mathcal Q_0^-=1$ (from $S$ constant, $T=0$), and the pair $\mathcal Q_{1/2}$ with
\[
 \mathcal Q_{1/2}^+(x',t)=w^-U_{1/2}(x_{n-1},t),\qquad
 \mathcal Q_{1/2}^-(x',t)=-w^+U_{1/2}(x_{n-1},-t)
\]
(from $S=0$, $T=\Lambda U_{1/2}$). Since $\partial_zU_{3/2}=\frac32U_{1/2}$, Definition~\ref{profile} shows that $\mathcal Q_{1/2}=\frac{2\Lambda}3\partial_{x_{n-1}}\Phi$: the pair of degree $1/2$ is the derivative of the profile in the direction $\boldsymbol e(q)$. We normalize $\mathcal Q_0$ and $\mathcal Q_{1/2}$ so that $\|\mathcal Q_\kappa\|_1=1$; then $\|\mathcal Q_\kappa\|_\varrho=\varrho^\kappa$.

Homogeneous solutions with different angular eigenfunctions are orthogonal in $L^2$ of every sphere, and by the splitting of the squared norm into an $S$ part and a $T$ part this orthogonality holds also for the weighted norm $\|\cdot\|_\varrho$ of pairs. Two consequences will be used in Step~5. First, the coefficient of $\mathcal Q_\kappa$ in a solution $\mathcal H$ on $B_r$ is bounded by $r^{-\kappa}\|\mathcal H\|_r$. Second, if a solution $\mathcal H$ on $B_r$ has no component along $\mathcal Q_0$ and $\mathcal Q_{1/2}$, then all its degrees are at least one, and
\begin{equation}\label{endpointdecay}
 \|\mathcal H\|_\varrho\le\frac\varrho r\|\mathcal H\|_r\qquad\text{for }0<\varrho\le r .
\end{equation}

\smallskip\noindent\emph{Step 5) Improvement of the exponent.}
We still assume \eqref{endpointhyp}. Let us set $r_j=2^{-j}r_*$ and $\mathcal H_j=\mathcal H_{r_j}$ for $j\ge0$. We first estimate the change from one radius to the next. On $B_{r_{j+1}}$ the difference $\mathcal H_{j+1}-\mathcal H_j$ solves the problem with constant coefficients, and by \eqref{endpointerror}, applied at $r_{j+1}$ and at $r_j$,
\begin{equation}\label{endpointincrement}
 \|\mathcal H_{j+1}-\mathcal H_j\|_{r_{j+1}}
 \le\|\widetilde\Theta-\mathcal H_{j+1}\|_{r_{j+1}}+2^{n/2}\|\widetilde\Theta-\mathcal H_j\|_{r_j}
 \le CC_\beta r_j^{\beta+\alpha}.
\end{equation}

We next show that the components of $\mathcal H_j$ of degree less than one are small. For $\kappa\in\{0,1/2\}$, let $\varpi_{\kappa,j}$ denote the coefficient of $\mathcal Q_\kappa$ in $\mathcal H_j$. By \eqref{endpointincrement} and the first consequence of orthogonality,
\[
 |\varpi_{\kappa,j+1}-\varpi_{\kappa,j}|\le r_{j+1}^{-\kappa}\|\mathcal H_{j+1}-\mathcal H_j\|_{r_{j+1}}\le CC_\beta r_j^{\beta+\alpha-\kappa}.
\]
The exponent $\beta+\alpha-\kappa$ is at least $\alpha>0$, so these increments are summable and $\varpi_{\kappa,j}$ has a limit as $j\to\infty$. The limit is zero. Indeed, by \eqref{endpointerror} and Step~2(ii),
\[
 |\varpi_{\kappa,j}|\le r_j^{-\kappa}\|\mathcal H_j\|_{r_j}
 \le r_j^{-\kappa}\bigl(\|\widetilde\Theta\|_{r_j}+CC_\beta r_j^{\beta+\alpha}\bigr)
 =o\bigl(r_j^{1/2-\kappa}\bigr),
\]
which tends to zero for $\kappa=0$ and for $\kappa=1/2$. This is the only place where Step~2(ii) is used. Since the limit is zero, $\varpi_{\kappa,j}$ is bounded by the sum of the increments that follow it, and
\begin{equation}\label{endpointlow}
 |\varpi_{\kappa,j}|\,\|\mathcal Q_\kappa\|_{r_j}
 \le r_j^\kappa\sum_{i\ge j}CC_\beta r_i^{\beta+\alpha-\kappa}
 \le CC_\beta r_j^{\beta+\alpha}.
\end{equation}

The remaining components of $\mathcal H_j$ have degree at least one. For a solution $\mathcal H$ we denote by $\mathcal H^{\rm high}$ the pair obtained by removing its components along $\mathcal Q_0$ and $\mathcal Q_{1/2}$. On $B_{r_j}$ we write $\mathcal H_j^{\rm high}$ as a telescoping sum:
\[
 \mathcal H_j^{\rm high}=\mathcal H_0^{\rm high}+\sum_{i<j}\bigl(\mathcal H_{i+1}-\mathcal H_i\bigr)^{\rm high}.
\]
By \eqref{endpointdecay} and \eqref{endpointincrement}, each term decays linearly from the radius where it is defined down to $r_j$:
\[
 \|\mathcal H_0^{\rm high}\|_{r_j}\le\frac{r_j}{r_*}\|\mathcal H_0\|_{r_*},\qquad
 \bigl\|\bigl(\mathcal H_{i+1}-\mathcal H_i\bigr)^{\rm high}\bigr\|_{r_j}
 \le\frac{r_j}{r_{i+1}}CC_\beta r_i^{\beta+\alpha}.
\]
We now decompose $\widetilde\Theta=(\widetilde\Theta-\mathcal H_j)+\sum_\kappa\varpi_{\kappa,j}\mathcal Q_\kappa+\mathcal H_j^{\rm high}$ on $B_{r_j}$, and we use \eqref{endpointerror}, \eqref{endpointlow} and the last two bounds. Since $\|\mathcal H_0\|_{r_*}\le\|\widetilde\Theta\|_{r_*}+CC_\beta r_*^{\beta+\alpha}$ is bounded, we obtain
\begin{equation}\label{endpointsum}
 \|\widetilde\Theta\|_{r_j}
 \le C\Bigl(r_j+C_\beta r_j^{\beta+\alpha}+C_\beta r_j\sum_{i<j}r_i^{\beta+\alpha-1}\Bigr).
\end{equation}

\smallskip\noindent\emph{Step 6) Conclusion.}
The behaviour of the sum in \eqref{endpointsum} depends on the sign of $\beta+\alpha-1$. If $\beta+\alpha<1$, the terms $r_i^{\beta+\alpha-1}$ increase geometrically with $i$, the sum is bounded by a multiple of its last term, and \eqref{endpointsum} gives $\|\widetilde\Theta\|_{r_j}\le Cr_j^{\beta+\alpha}$. If $\beta+\alpha>1$, the sum is bounded and \eqref{endpointsum} gives $\|\widetilde\Theta\|_{r_j}\le Cr_j$. The value $\beta+\alpha=1$ can be avoided by replacing $\alpha$ with a smaller positive exponent, for which \eqref{endpointmatrix} still holds. In both cases the bound extends from the radii $r_j$ to all radii $r\le r_*$, since for $r_{j+1}\le r\le r_j$ we have $\|\widetilde\Theta\|_r\le2^{n/2}\|\widetilde\Theta\|_{r_j}$. For $r_*<\varrho\le2r_*$ it follows from Step~2(i), with a larger constant. Therefore \eqref{endpointhyp} holds with $\beta$ replaced by $\beta+\alpha$, or with $\beta$ replaced by $1$.

We now iterate. By Step~2(i), the assumption \eqref{endpointhyp} holds with $\beta=1/2$. Each application of Steps~3--6 either increases $\beta$ by $\alpha$ or gives the linear bound. After finitely many applications we obtain $\|\widetilde\Theta\|_r\le Cr$, and by Step~1 this gives \eqref{endpointtang}.

It remains to check that the constants are uniform. The radius $r_*$, the bound in Step~2(i), the constants in \eqref{endpointmatrix} and in the Caccioppoli and Poincar\'e inequalities depend only on the $C^{1,1/2}$ bounds for $\varphi^\pm$ and on the $C^{1,\alpha}$ bound for $\psi$, which are uniform in $q\in\mathcal R\cap\mathcal N$, and they do not depend on $\boldsymbol\tau$. The bound in Step~2(ii) is not uniform, but it is used only to show that the limits of $\varpi_{\kappa,j}$ vanish, and it does not enter the constants.
\end{proof}

\subsection{Comparison of directions in the original coordinates}\label{ssec:directions}

\begin{figure}[!ht]
\centering\setlength{\unitlength}{1bp}
\begin{picture}(355,133)
\put(0,0){\pdfliteral{
q 0.92 0.95 0.96 rg 131 25 m 239 12 l 324 79 l 216 92 l h f Q
q 0.49 0.52 0.54 RG 0.55 w [] 0 d 131 25 m 239 12 l 324 79 l 216 92 l h S Q
q 0.13 0.17 0.21 RG 1.5 w [] 0 d 20 73 m 59 84 78 79 105 68 c 142 53 176 43 213 47 c 232 49 251 54 273 63 c S Q
q 0.08 0.13 0.17 rg 86 75 m 86 76.10457 85.10457 77 84 77 c 82.89543 77 82 76.10457 82 75 c 82 73.89543 82.89543 73 84 73 c 85.10457 73 86 73.89543 86 75 c h f Q
q 0.08 0.13 0.17 rg 215 47 m 215 48.10457 214.10457 49 213 49 c 211.89543 49 211 48.10457 211 47 c 211 45.89543 211.89543 45 213 45 c 214.10457 45 215 45.89543 215 47 c h f Q
q 0.03 0.33 0.49 RG 1 w [] 0 d 84 75 m 143 54 l S Q
q 0.03 0.33 0.49 rg 143 54 m 139.596028482575 57.66237326177431 l 138.04756900671885 53.31193949627364 l h f Q
q 0.6 0.24 0.12 RG 1 w [] 0 d 213 47 m 218 87 l S Q
q 0.6 0.24 0.12 rg 218 87 m 215.15884280177102 82.8856560942294 l 219.74097539993994 82.31288951945828 l h f Q
q 0.03 0.33 0.49 RG 1 w [] 0 d 213 47 m 272 54 l S Q
q 0.03 0.33 0.49 rg 272 54 m 267.3238850431906 55.77029627766191 l 267.86794283104217 51.18466635148435 l h f Q
q 0.13 0.17 0.21 RG 1 w [] 0 d 213 47 m 200 112 l S Q
q 0.13 0.17 0.21 rg 200 112 m 198.60571140085102 107.19833786046091 l 203.13382876057565 108.10396133240583 l h f Q
}}
\diagramlabel{81}{62}{$q$}
\diagramlabel{218}{37}{$p$}
\diagramlabel{136}{73}{$\boldsymbol\tau$}
\diagramlabel{238}{90}{$\boldsymbol e^\sharp(p)$}
\diagramlabel{285}{43}{$T_p\mathcal R$}
\diagramlabel{195}{124}{$\boldsymbol\nu(p)$}
\diagramlabel{51}{92}{$\mathcal R$}
\end{picture}
\caption{Comparison at two branch points in dimension three. The shaded plane is the common tangent plane to the two sheets at $p$. Within it, $\boldsymbol e^\sharp(p)$ is perpendicular to $T_p\mathcal R$. The proof of \eqref{endpointgoal} estimates the component $\boldsymbol\tau\cdot \boldsymbol e^\sharp(p)$ of a unit vector $\boldsymbol\tau\in T_q\mathcal R$ by $C|p-q|^{1/2}$.}\label{fig:directions}
\end{figure}
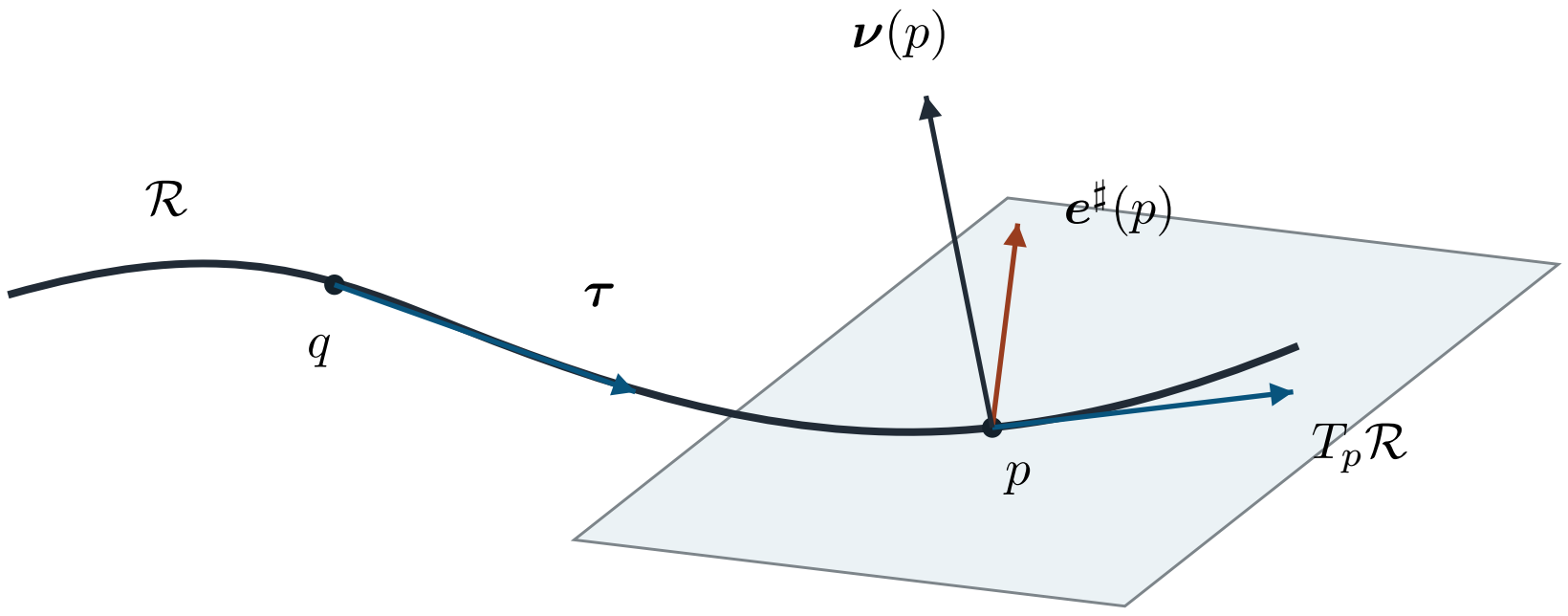

We now carry out the third step of the plan described at the beginning of this section: we apply Lemma~\ref{lem:growth} at two nearby points of $\mathcal R$ and deduce \eqref{endpointgoal}. The heuristic argument given there compares the derivative of the deviation along a fixed vector in the coordinates at two different points. To make it rigorous we need three ingredients: an exact identity relating the two derivatives, which follows from the fact that both charts describe the same level surfaces of $u$; the upper bound of Lemma~\ref{lem:growth}; and a lower bound for the derivative in the direction $\boldsymbol e(p)$. Figure~\ref{fig:directions} shows the vectors involved.

Throughout this subsection we work in the positive phase. For a point $p\in\mathcal R\cap\mathcal N$ we write $\varphi^{(p)}$ for the positive component of the deviation in the coordinates at $p$, and for a function $f$ on the upper half-ball we use the root mean square
\[
 \|f\|_{r,+}=\Bigl(\av_{B_r^+}|f|^2\Bigr)^{1/2}.
\]
Since $\|\Theta^+\|_{r,+}\le(w^+)^{-1/2}\|\Theta\|_r$, Lemma~\ref{lem:growth} gives $\|\partial_{\boldsymbol\tau}\varphi^{(p)}\|_{r,+}\le Cr$ for every unit vector $\boldsymbol\tau\in T_p\mathcal R$ and $r\le r_*$. Let us fix $p,q\in\mathcal R\cap\mathcal N$ with $d_{pq}=|p-q|\le r_*/4$, and a unit vector $\boldsymbol\tau\in T_q\mathcal R$.

\begin{proof}[Proof of \eqref{endpointgoal}]
We split the proof into four steps. Steps~1--3 prove that
\begin{equation}\label{endpointcomponent}
 |\boldsymbol\tau\cdot \boldsymbol e^\sharp(p)|\le C d_{pq}^{1/2}\qquad\text{for every unit vector }\boldsymbol\tau\in T_q\mathcal R ,
\end{equation}
which is the rigorous form of the heuristic argument. Step~4 deduces \eqref{endpointgoal} from \eqref{endpointcomponent} and from the $1/2$-H\"older continuity of $\boldsymbol\nu$.

\smallskip\noindent\emph{Step 1) An exact identity between the two charts.}
We decompose $\boldsymbol\tau$ and $\boldsymbol\nu(q)$ into their components along $\boldsymbol\nu(p)$ and orthogonal to it:
\[
 \boldsymbol\tau=\boldsymbol\tau'+(\boldsymbol\tau\cdot\boldsymbol\nu(p))\,\boldsymbol\nu(p),\qquad
 \boldsymbol\nu(q)=\boldsymbol\nu(q)'+(\boldsymbol\nu(q)\cdot\boldsymbol\nu(p))\,\boldsymbol\nu(p),
\]
so that $\boldsymbol\tau'$ and $\boldsymbol\nu(q)'$ are horizontal vectors in the coordinates at $p$. Let us fix a level $t>0$. In the coordinates at $q$, the level surface $\{u=\lambda_+t\}$ is the graph of $\varphi^{(q)}(\cdot,t)$ over the horizontal plane at $q$, so that its points are $q+y'+(t+\varphi^{(q)}(y',t))\boldsymbol\nu(q)$. Differentiating along $\boldsymbol\tau$ shows that the vector
\[
 \boldsymbol\tau+g\,\boldsymbol\nu(q),\qquad g=\partial_{\boldsymbol\tau}\varphi^{(q)}(y',t),
\]
is tangent to this surface at the point with horizontal coordinate $y'$. In the coordinates at $p$ the same surface is the graph of $\varphi^{(p)}(\cdot,t)$, with the same level $t$, because $t=u/\lambda_+$ in both charts. A vector is tangent to this graph if and only if its component along $\boldsymbol\nu(p)$ equals the derivative of $\varphi^{(p)}(\cdot,t)$ along its horizontal component. Applied to $\boldsymbol\tau+g\boldsymbol\nu(q)$, whose horizontal component is $\boldsymbol\tau'+g\boldsymbol\nu(q)'$ and whose normal component is $\boldsymbol\tau\cdot\boldsymbol\nu(p)+g\,\boldsymbol\nu(q)\cdot\boldsymbol\nu(p)$, this gives
\begin{equation}\label{endpointidentity}
 \partial_{\boldsymbol\tau'}\varphi^{(p)}-\boldsymbol\tau\cdot\boldsymbol\nu(p)
 =g\,\bigl(\boldsymbol\nu(q)\cdot\boldsymbol\nu(p)-\nabla'\varphi^{(p)}\cdot\boldsymbol\nu(q)'\bigr),
\end{equation}
where $\partial_{\boldsymbol\tau'}$ is the derivative along the (not necessarily unit) vector $\boldsymbol\tau'$, and $\varphi^{(p)}$ and $\nabla'\varphi^{(p)}$ are evaluated at the point $z'$ of the coordinates at $p$ that corresponds to the same physical point. The map $(y',t)\mapsto(z',t)$ preserves $t$, and by the discussion following \eqref{transport} it is bi-Lipschitz with constant at most two, because the slopes are small.

\smallskip\noindent\emph{Step 2) Upper bound.}
We now estimate \eqref{endpointidentity} on the half-ball of radius $d_{pq}/4$ about $p$. The factor in parentheses on the right-hand side is bounded by two. The origin of the coordinates at $p$ corresponds to a point at distance $d_{pq}$ from $q$, so, by the bi-Lipschitz bound, the half-ball $B^+_{d_{pq}/4}$ in the coordinates at $p$ is contained in the image of the half-ball $B^+_{4d_{pq}}$ in the coordinates at $q$. Changing variables and applying Lemma~\ref{lem:growth} at $q$ with radius $4d_{pq}\le r_*$, we obtain
\[
 \bigl\|\partial_{\boldsymbol\tau'}\varphi^{(p)}-\boldsymbol\tau\cdot\boldsymbol\nu(p)\bigr\|_{d_{pq}/4,+}
 \le C\|\partial_{\boldsymbol\tau}\varphi^{(q)}\|_{4d_{pq},+}\le Cd_{pq}.
\]
Next we split the left-hand side according to the decomposition of the horizontal plane at $p$ into $T_p\mathcal R$ and the line spanned by $\boldsymbol e^\sharp(p)$:
\[
 \boldsymbol\tau'=(\boldsymbol\tau\cdot \boldsymbol e^\sharp(p))\,\boldsymbol e^\sharp(p)+\boldsymbol\tau_p,\qquad \boldsymbol\tau_p\in T_p\mathcal R .
\]
In the coordinates at $p$, the vector $\boldsymbol e^\sharp(p)$ is the horizontal unit vector $\boldsymbol e(p)$, so $\partial_{\boldsymbol\tau'}\varphi^{(p)}=(\boldsymbol\tau\cdot \boldsymbol e^\sharp(p))\,\partial_{e(p)}\varphi^{(p)}+\partial_{\boldsymbol\tau_p}\varphi^{(p)}$.
Since $|\boldsymbol\tau_p|\le1$, Lemma~\ref{lem:growth} at $p$ bounds $\|\partial_{\boldsymbol\tau_p}\varphi^{(p)}\|_{d_{pq}/4,+}$ by $Cd_{pq}$. Hence
\begin{equation}\label{twoframesupper}
 \bigl\|(\boldsymbol\tau\cdot \boldsymbol e^\sharp(p))\,\partial_{e(p)}\varphi^{(p)}-\boldsymbol\tau\cdot\boldsymbol\nu(p)\bigr\|_{d_{pq}/4,+}\le Cd_{pq}.
\end{equation}

\smallskip\noindent\emph{Step 3) Lower bound.}
The function estimated in \eqref{twoframesupper} contains the constant $\boldsymbol\tau\cdot\boldsymbol\nu(p)$, so we need a lower bound for the distance of $\partial_{e(p)}\varphi^{(p)}$ from constants. We claim that there are $c>0$ and $r_\sharp>0$, independent of $p\in\mathcal R\cap\mathcal N$, such that
\begin{equation}\label{endpointlower}
 \inf_{k\in\R}\|\partial_{e(p)}\varphi^{(p)}-k\|_{r,+}\ge c\,r^{1/2}\qquad\text{for }0<r\le r_\sharp .
\end{equation}
To prove the claim we argue by contradiction, and suppose that there are points $p_j\in\mathcal R\cap\mathcal N$, radii $r_j\to0$ and constants $k_j$ with $r_j^{-1/2}\|\partial_{e(p_j)}\varphi^{(p_j)}-k_j\|_{r_j,+}\to0$. We rotate the coordinates at $p_j$ so that $\boldsymbol e(p_j)=\boldsymbol e_{n-1}$ and consider the rescaled deviations $r_j^{-3/2}\varphi^{(p_j)}(r_jx)$, as in Step~2(ii) of the proof of Lemma~\ref{lem:growth}. By \eqref{expansion}, whose constants are uniform on $\mathcal R\cap\mathcal N$, and by the uniform $C^{1,1/2}$ bounds, their gradients converge along a subsequence, uniformly on $\overline{B_1^+}$, to the gradient of $c_\infty\Phi(x_{n-1},t)$. Here $c_\infty>0$ is a limit of the amplitudes $c(p_j)$, which are bounded away from zero on $\mathcal R\cap\mathcal N$ by their continuity. In particular, $r_j^{-1/2}\partial_{e(p_j)}\varphi^{(p_j)}(r_j\,\cdot)$ converges uniformly on $\overline{B_1^+}$ to
\[
 c_\infty\,\partial_{x_{n-1}}\Phi(x_{n-1},t)=\frac{3w^-c_\infty}{2\Lambda}\,U_{1/2}(x_{n-1},t),
\]
Since these rescaled derivatives are bounded on $B_1^+$, the rescaled constants $r_j^{-1/2}k_j$ are bounded too, and they converge along a further subsequence. The limit of $r_j^{-1/2}\|\partial_{e(p_j)}\varphi^{(p_j)}-k_j\|_{r_j,+}$ is therefore the root mean square on $B_1^+$ of the difference between a positive multiple of $U_{1/2}$ and a constant. This is not zero, because $U_{1/2}$ is not constant on $B_1^+$, and we have reached a contradiction.

We now combine the two bounds. After shrinking $\mathcal N$ we may assume $d_{pq}/4\le r_\sharp$. If $\boldsymbol\tau\cdot \boldsymbol e^\sharp(p)\ne0$, we apply \eqref{endpointlower} with $r=d_{pq}/4$ and $k=(\boldsymbol\tau\cdot\boldsymbol\nu(p))/(\boldsymbol\tau\cdot \boldsymbol e^\sharp(p))$, and then \eqref{twoframesupper}:
\[
 c\,(d_{pq}/4)^{1/2}\,|\boldsymbol\tau\cdot \boldsymbol e^\sharp(p)|
 \le\bigl\|(\boldsymbol\tau\cdot \boldsymbol e^\sharp(p))\,\partial_{e(p)}\varphi^{(p)}-\boldsymbol\tau\cdot\boldsymbol\nu(p)\bigr\|_{d_{pq}/4,+}
 \le Cd_{pq}.
\]
This proves \eqref{endpointcomponent}.

\smallskip\noindent\emph{Step 4) Conclusion.}
Let us write $\operatorname{pr}_q$ for the orthogonal projection of $\R^n$ onto $T_q\mathcal R$. Taking the supremum of \eqref{endpointcomponent} over unit vectors $\boldsymbol\tau\in T_q\mathcal R$ gives
\[
 |\operatorname{pr}_q \boldsymbol e^\sharp(p)|\le Cd_{pq}^{1/2}.
\]
The component of $\boldsymbol e^\sharp(p)$ along $\boldsymbol\nu(q)$ is small as well. Indeed $\boldsymbol e^\sharp(p)$ is orthogonal to $\boldsymbol\nu(p)$, and $\boldsymbol\nu$ is $1/2$-H\"older by the remark following Corollary~\ref{gap}, so
\[
 |\boldsymbol e^\sharp(p)\cdot\boldsymbol\nu(q)|=|\boldsymbol e^\sharp(p)\cdot(\boldsymbol\nu(q)-\boldsymbol\nu(p))|\le Cd_{pq}^{1/2}.
\]
The space $\R^n$ is the orthogonal sum of $T_q\mathcal R$ and of the lines spanned by $\boldsymbol\nu(q)$ and $\boldsymbol e^\sharp(q)$. Since $\boldsymbol e^\sharp(p)$ is a unit vector, the last two estimates give
\[
 1-\bigl(\boldsymbol e^\sharp(p)\cdot \boldsymbol e^\sharp(q)\bigr)^2
 =|\operatorname{pr}_q \boldsymbol e^\sharp(p)|^2+|\boldsymbol e^\sharp(p)\cdot\boldsymbol\nu(q)|^2\le Cd_{pq}.
\]
By Theorem~\ref{geometry}, $\boldsymbol e^\sharp$ is continuous along $\mathcal R$, so $\boldsymbol e^\sharp(p)\cdot \boldsymbol e^\sharp(q)>0$ when $d_{pq}$ is small, and therefore $1-\boldsymbol e^\sharp(p)\cdot \boldsymbol e^\sharp(q)\le Cd_{pq}$. Finally,
\[
 |\boldsymbol e^\sharp(p)-\boldsymbol e^\sharp(q)|^2=2\bigl(1-\boldsymbol e^\sharp(p)\cdot \boldsymbol e^\sharp(q)\bigr)\le Cd_{pq},
\]
which is \eqref{endpointgoal}.
\end{proof}

It remains to translate \eqref{endpointgoal} into the regularity of $\mathcal R$. Since $T_q\mathcal R$ is the orthogonal complement of $\boldsymbol\nu(q)$ and $\boldsymbol e^\sharp(q)$, its orthogonal projection is
\[
 \operatorname{pr}_q=I-\boldsymbol\nu(q)\otimes\boldsymbol\nu(q)-\boldsymbol e^\sharp(q)\otimes \boldsymbol e^\sharp(q),
\]
and the $1/2$-H\"older continuity of $\boldsymbol\nu$ and \eqref{endpointgoal} give $\|\operatorname{pr}_p-\operatorname{pr}_q\|\le C|p-q|^{1/2}$. Let us fix $q_0\in\mathcal R\cap\mathcal N$ and write $\mathcal R$ near $q_0$ as the graph of a $C^1$ map $\mathcal G$ from a neighbourhood of $0$ in $T_{q_0}\mathcal R$ to its orthogonal complement, so that $q=q_0+y+\mathcal G(y)$. For $q$ close to $q_0$, the projection $\operatorname{pr}_{q_0}$ maps $T_q\mathcal R$ isomorphically onto $T_{q_0}\mathcal R$, and the differential of $\mathcal G$ is
\[
 D\mathcal G(y)=(I-\operatorname{pr}_{q_0})\circ\bigl(\operatorname{pr}_{q_0}|_{T_q\mathcal R}\bigr)^{-1}.
\]
This is a smooth function of $\operatorname{pr}_q$ near $\operatorname{pr}_{q_0}$. Since $\mathcal G$ is Lipschitz, $|q-q'|\le C|y-y'|$, and therefore $\|D\mathcal G(y)-D\mathcal G(y')\|\le C|y-y'|^{1/2}$. Thus $\mathcal R$ is a $C^{1,1/2}$ submanifold near every point of $\mathcal R\cap\mathcal N$, and $\boldsymbol e^\sharp$ is $1/2$-H\"older along it. This completes the proof of the $C^{1,1/2}$ assertion in Corollary~\ref{criterion}.

\section{Further questions}\label{sec:questions}
The restriction $\alpha<1/2$ in Theorem~\ref{decay} enters in \eqref{small}. The endpoint exponent $1/2$ for the branching set is reached in Section~\ref{sec:endpoint} by a different argument, based on tangential derivatives. We now explain heuristically what a higher-order expansion of the deviation would involve. At scale $r$, a leading term of size $ar^{3/2}$ has gradient of size $ar^{1/2}$, so the first nonlinear flux correction has size $a^2r$. If this flux is balanced by the gradient of a second term, the expected size of that term is $a^2r^2$. At the same order the even harmonic component $S$ can contain a polynomial of degree two. A higher-order approximation would thus have to account for both contributions. Higher regularity for related slit and Signorini problems is studied in \cite{DSS,KPS}.

When the weights vary, replacing them by their values at the point under consideration leaves an error in Proposition~\ref{exact} of the order of their oscillation. For weights of class $C^{0,\beta}$ this suggests a threshold at degree $1+\beta$, and raises the question whether Theorem~\ref{main} still holds for $\beta>1/2$. Related two-dimensional phenomena are discussed in \cite{FSV}. A different question concerns points of frequency at least two even for constant weights. The first nonzero term of $S$ can then determine the measured frequency while contributing nothing to the gap. One possible approach is to subtract the expansion of $S$ and seek a frequency formula and a unique continuation theorem for $T$. These would be natural starting points for a stratification by order of contact, as in the thin obstacle problem \cite{GP}.
\appendix
\section{Notation}\label{sec:notation}
The following table lists the main symbols, with the place where each of them is first defined. Symbols used only inside a single proof are not listed.

{\small
\begin{longtable}{p{0.19\textwidth}p{0.52\textwidth}p{0.18\textwidth}}
\hline
Symbol & Meaning & Defined in\\
\hline
\endfirsthead
\hline
Symbol & Meaning & Defined in\\
\hline
\endhead
\hline
\endfoot
\multicolumn{3}{l}{\emph{The minimizer and the branching set}}\\
$J(u;\mathcal U)$ & two-phase Bernoulli energy on the open set $\mathcal U$ & \S\ref{sec:intro}\\
$\lambda_\pm$ & Bernoulli constants of the two phases & \S\ref{sec:intro}\\
$\Omega^\pm$, $F^\pm$, $u^\pm$ & phases, their boundaries, and the restrictions of $u$ & \S\ref{sec:intro}\\
$f_\pm$, $\alpha_0$ & heights of the two free boundaries (sheets), and their H\"older exponent & (H.1)\\
$c_{\rm H}$ & lower bound for $\partial_nu^\pm$ & (H.2)\\
$\mu(q)$ & common value of $|\nabla u^\pm(q)|^2-\lambda_\pm^2$ at a two-phase point & Def.~\ref{twophase}\\
$\G$ & two-phase points with $\mu(q)=0$ & Def.~\ref{twophase}\\
$\B$ & branch points & Def.~\ref{twophase}\\
$\mathcal R$ & points of $\G$ with frequency $N_q(0+)<2$ & Cor.~\ref{criterion}\\
\multicolumn{3}{l}{\emph{Hodograph coordinates}}\\
$t$, $X^{(q)}$ & level parameter and height of the level surface & Def.~\ref{hodograph}\\
$\varphi^{(q)}$, $\varphi$ & hodograph deviation at $q$ & Def.~\ref{hodograph}\\
$\Pi$, $Q_r$, $Q_r^\pm$, $B'_r$ & fixed plane, cylinders and their halves, disks in $\Pi$ & \S\ref{ssec:branching}\\
$[v]$ & difference of the two traces of a pair $v$ on $\Pi$ & \S\ref{ssec:branching}\\
$v^\pm$, $\varphi^\pm$ & components of a pair on the two half-spaces & \S\ref{ssec:branching}\\
$B^\pm$, $\partial^\pm B$ & halves of a ball and of its boundary sphere & \S\ref{ssec:branching}\\
$w^\pm$, $w$, $\Lambda$ & weights $\lambda_\pm^2$, the weight function, and $w^++w^-$ & \S\ref{ssec:branching}\\
$\mathcal U_\varphi$ & region between the levels $t=\pm r$ in a cylinder of definition & \S\ref{sec:fixed}\\
$F$, $K$ & density of the energy in hodograph variables, and its nonquadratic part & Prop.~\ref{exact}, Prop.~\ref{freq}\\
$\boldsymbol J^\pm$, $J^\pm_n$ & flux $w^\pm DF(\nabla\varphi^\pm)$ and its normal component & \S\ref{sec:fixed}\\
$\mu$ & multiplier of the constraint on $\Pi$ & \eqref{bc}\\
$\chi$ & cutoff functions & \S\ref{sec:fixed}\\
$\hat{\boldsymbol x}$, $\partial_r$ & radial unit vector and radial derivative & \S\ref{sec:fixed}\\
\multicolumn{3}{l}{\emph{Profiles and comparison pairs}}\\
$U_\kappa$ & $\operatorname{Re}(z+it)^\kappa$, homogeneous of degree $\kappa$ & Def.~\ref{profile}\\
$\Phi$, $P_{c,\boldsymbol e,p}$ & profile of degree $3/2$ and its translates, rotations and multiples & Def.~\ref{profile}\\
$E$, $E_0$, $P_0$ & edge of a profile, and the standard profile with its edge & Def.~\ref{profile}\\
$c_0$, $\eps$, $\mathcal C(\delta,\eta)$ & normalization, size of the deviation, flat class & Def.~\ref{flat}\\
$c(q)$, $\boldsymbol e(q)$, $\boldsymbol e^\sharp(q)$ & amplitude and direction of the limiting profile & Thm.~\ref{main}\\
$a(q,r)$ & amplitude measured at radius $r$ & \S\ref{ssec:approx}\\
$|v|_{\gamma,B}$, $\gamma$ & sum of the one-sided H\"older seminorms, and its exponent & \S\ref{ssec:approx}\\
$\M$, $m=\ell+P_{c,\boldsymbol e,p}$ & comparison pairs, with affine part $\ell$ & Def.~\ref{excess}\\
$\mathcal E(q,r)$ & excess & Def.~\ref{excess}\\
$d(q)$ & distance from $q$ to $\partial B'_{1/2}$ & Thm.~\ref{decay}\\
$C_{\mathcal E}$ & constant in the decay of the excess & Thm.~\ref{geometry}\\
$\theta_{qq_0}$, $c^\sharp(q)$ & slope at $q$ in the coordinates at $q_0$, and amplitude of the gap & Cor.~\ref{gap}\\
$\boldsymbol\nu(q)$ & common upward unit normal to the sheets & Remark in \S\ref{ssec:approx}\\
\multicolumn{3}{l}{\emph{Frequency and quadratic problem}}\\
$D$, $H$, $h$, $N$ & Dirichlet energy, height, normalized height, frequency & Def.~\ref{frequency}\\
$\omega$, $\sigma$ & modulus of the gradient and its logarithmic integral & Def.~\ref{frequency}\\
$\mathcal P$, $\mathcal X$ & boundary integrals in the frequency formula & Proof of Prop.~\ref{freq}\\
$S$, $T$ & weighted sum and difference of the reflected components & \S\ref{ssec:quadratic}\\
$\kappa$ & degree of homogeneity & \S\ref{sec:order}\\
$\ell$ (constant pair) & pair of constants, admissible if $\ell^+-\ell^-\ge k$ & \S\ref{ssec:local}\\
$\mathcal O_k$ & mean square distance from admissible constant pairs & Proof of Lemma~\ref{holder}\\
$\Theta_i^\pm$, $A^\pm$ & tangential derivatives and the matrices of their equation & Proof of Lemma~\ref{single}\\
$R_\Pi$ & reflection across $\Pi$ & Proof of Lemma~\ref{single}\\
\multicolumn{3}{l}{\emph{Change of centre and parameters}}\\
$\langle\theta\rangle$, $M_\theta$ & $(1+|\theta|^2)^{1/2}$ and $(I+\theta\theta^T)^{1/2}$ & \S\ref{ssec:coords}\\
$\widehat Y$ & map between the coordinates at two points & \eqref{transport}\\
$\vartheta_j$ & exponents in the doubling estimate & \eqref{doubling}\\
$\vartheta$, $\dot\vartheta$, $D_\vartheta m$ & parameters of comparison pairs, increments, differential & Proof of Lemma~\ref{parameters}\\
\multicolumn{3}{l}{\emph{Decay of the excess}}\\
$\Upsilon_k$, $\varsigma_k$, $a_k$, $b_k$ & weighted supremum of the excess, selected excess, amplitude, gradient scale & \S\ref{ssec:choice}\\
$v_k$, $m_k$, $W_k$ & rescaled deviation, comparison pair, normalized remainder & \S\ref{ssec:choice}\\
$\Gamma_{0,k}$, $m_{y,s}$ & rescaled set $\G$, comparison pairs at other centres & \S\ref{ssec:choice}\\
$Z_k$, $L_k$, $P_k$ & difference from the profile, affine part, profile part & \S\ref{ssec:energy}\\
$F_b$ & rescaled density $F(bp)/b^2$ & Proof of Lemma~\ref{cross}\\
$C_0$, $N_0$ & contact and separated half-planes of $P_0$ & Lemma~\ref{cross}, \S\ref{ssec:domainvar}\\
$S_Z$, $T_Z$, $W$ & reflected variables of the limit, and the limiting remainder & Prop.~\ref{polarized}\\
$\mathcal S$ & slit $\overline{C_0}$ & \S\ref{ssec:class}\\
\multicolumn{3}{l}{\emph{The tangent plane to the regular branching set}}\\
$\mathcal N$, $\mathcal K$ & neighbourhood of a point of $\mathcal R$, projected contact set & \S\ref{sec:endpoint}\\
$\boldsymbol\tau$, $\Theta^\pm$ & unit tangent vector to $\mathcal R$, and tangential derivatives & \S\ref{ssec:tangentialeq}\\
$\mathcal Z$ & admissible tests with equal traces on $\mathcal K$ & \S\ref{ssec:tangentialeq}\\
$\|\cdot\|_r$, $\|\cdot\|_{r,+}$ & weighted root mean square of a pair, and of one function & \S\ref{ssec:growth}, \S\ref{ssec:directions}\\
$\mathcal H_r$, $\mathcal Q_\kappa$ & solution of the problem with constant coefficients, homogeneous pairs & Proof of Lemma~\ref{lem:growth}\\
$d_{pq}$, $\operatorname{pr}_q$ & distance of two points of $\mathcal R$, projection onto $T_q\mathcal R$ & \S\ref{ssec:directions}\\
\end{longtable}
}

\end{document}